\documentclass[11pt,letterpaper]{amsart}
\usepackage{lmodern,amssymb,mathtools,enumitem,array,microtype}
\usepackage[hidelinks,bookmarksnumbered]{hyperref}
\hypersetup{pdftitle={Supercuspidal representations and types for connected reductive groups}}
\allowdisplaybreaks[1]
\setlist{leftmargin=*,itemsep=2pt,topsep=4pt}
\newtheorem{thm}{Theorem}[section]
\newtheorem{lem}[thm]{Lemma}
\newtheorem{prop}[thm]{Proposition}
\newtheorem{cor}[thm]{Corollary}
\theoremstyle{definition}
\newtheorem*{defn}{Definition}
\newcommand{\C}{\mathbb C}
\newcommand{\Z}{\mathbb Z}
\newcommand{\R}{\mathbb R}
\newcommand{\vp}{\varpi}
\newcommand{\GL}{\mathrm{GL}}
\newcommand{\im}{\operatorname{im}}
\newcommand{\Stab}{\operatorname{Stab}}
\newcommand{\Hom}{\operatorname{Hom}}
\newcommand{\Ind}{\operatorname{Ind}}
\newcommand{\Irr}{\operatorname{Irr}}
\newcommand{\dist}{\operatorname{dist}}
\newcommand{\Span}{\operatorname{span}}
\newcommand{\cI}{\mathrm{c\text{-}Ind}}

\newcommand{\id}{\operatorname{id}}
\newcommand{\cD}{\mathcal D}

\newcommand{\E}{\mathcal E}
\newcommand{\spt}{\mathfrak s}
\newcommand{\Supp}{\operatorname{supp}}
\newcommand{\aM}{\mathfrak a_M^G}
\numberwithin{equation}{section}

\title[]{Types for reductive $p$-adic groups}

\author[Sian Nie]{Sian Nie}
\address{Academy of Mathematics and Systems Science, Chinese Academy of Sciences, Beijing 100190, China}

\address{School of Mathematical Sciences, University of Chinese Academy of Sciences, Chinese Academy of Sciences, Beijing 100049, China}
\email{niesian@amss.ac.cn}

\begin{document}
\begin{abstract}
Let $G$ be the group of rational points of a connected reductive
group over a non-archimedean local field. In this paper, we introduce the notion of cuspidal pairs, and show that compact induction establishes a bijection between conjugacy classes of cuspidal pairs and isomorphism classes of irreducible complex supercuspidal representations of $G$. We then construct a compact open type for each
Bernstein component and a cover that works for every parabolic
with the prescribed Levi subgroup. 
\end{abstract}
\maketitle
\tableofcontents

\section{Introduction}\label{intro}
Let $k$ be a non-archimedean local field of residue characteristic
$p$, let $\mathbf G$ be a connected reductive $k$-group and put
$G=\mathbf G(k)$. All representations are smooth and complex.
We study two questions. Which representations of point stabilizers
induce irreducible supercuspidal representations of $G$, and how
can one construct a type for the Bernstein component attached to
a supercuspidal representation of a Levi subgroup?

In both questions we need to know which vectors survive passage
to a Jacquet module. We answer this by comparing fixed spaces
along rays in the building. We first use this comparison to
characterize the inducing pairs for supercuspidal representations.
We then apply the characterization inside a Levi subgroup and
use the same comparison to construct types and covers.

\subsection{Cuspidal pairs and exhaustion}\label{intro:pairs}
Let $X=\mathcal B_{\rm red}(\mathbf G,k)$ be the reduced
Bruhat--Tits building. For $x\in X$ write
\[
 F_x=\Stab_G(x),\qquad K_x=\Stab_G(\widetilde x),
\]
where $\widetilde x$ is any lift to the enlarged building. The full
stabilizer $F_x$ is open and compact modulo the center. Its normal
subgroup $K_x$ is compact open and independent of the lift.
We induce from $F_x$ and take compact types on $K_x$. For the
Moy--Prasad filtration we use the notation
\[
 N_x=G_{x,0+},\qquad C_x(s)=G_{x,s}\ (s>0),\qquad
 B_x(s)=G_{x,s+}\ (s\ge0).
\]
These groups are independent of the lift as well.

A direction at $x$ is the germ of a parametrized segment $x+ta$
in an apartment through $x$, for small $t\ge0$. Two directions
are opposite if some common apartment represents them by $a,-a$.
Let $U_a$ be the unipotent radical generated by the relative root
groups with $\alpha(a)>0$ in this apartment. It depends on the
apartment. The groups $F_x\cap U_a$ and $K_x\cap U_a$ coincide.

Write $\Irr H$ for the isomorphism classes of irreducible smooth
representations of a group $H$. A representation of a subgroup
\emph{occurs} in a representation of $G$ if it embeds in its
restriction. Write $Y[\tau]$ for the full isotypic subspace of
type $\tau$ in $Y$.
\begin{defn}
Let $\widetilde\sigma\in\Irr F_x$ and choose an irreducible
constituent $\tau$ of $\widetilde\sigma|_{N_x}$. We call
$(x,\widetilde\sigma)$ a \emph{cuspidal pair} if it satisfies
the following two conditions.
\begin{enumerate}[label=\textnormal{(\roman*)}]
\item \emph{Balance.} At each $s>0$, every direction $a$ with
$\tau^{C_x(s)\cap U_a}\ne0$ has an opposite direction $b$ with
$\tau^{C_x(s)\cap U_b}\ne0$ at the same depth.
\item \emph{Terminality.} In every apartment through $x$ and for
every nonzero $a$ in its translation space,
$\widetilde\sigma^{F_x\cap U_a}=0$.
\end{enumerate}
\end{defn}
The pair is called \emph{balanced} or \emph{terminal} when it
satisfies the corresponding condition. We also use these two
adjectives for $(x,\sigma)$ with $\sigma\in\Irr K_x$, using $K_x$
in place of $F_x$ in the representation and in (ii). We always
test all apartments. In (i) the opposite can vary with $s$.
By Lemma~\ref{frtransport}, in (i) different representatives of
a germ have test groups conjugate under $N_x$. The same
conjugacy holds for the test groups in (ii), since the
conjugating element belongs to $F_x$. The choice of
$\tau$ is immaterial by \S\ref{fixers}.

Two cuspidal pairs are conjugate if an element taking one point
to the other also transports the representation up to isomorphism.
For a representation $\delta$ of $H\subseteq G$ we write
\[
 I_G(\delta)=
 \{g\in G:\Hom_{H\cap{}^gH}({}^g\delta,\delta)\ne0\},
 \qquad {}^g\delta(ghg^{-1})=\delta(h).
\]

\begin{thm}[Exhaustion and conjugacy]\label{exhaustion}
Compact induction
\[
 (x,\widetilde\sigma)\longmapsto
          \cI_{F_x}^G\widetilde\sigma
\]
induces a bijection from $G$-conjugacy classes of cuspidal pairs
to isomorphism classes of irreducible supercuspidal representations
of $G$.

More precisely, every balanced pair $(x,\widetilde\sigma)$
occurring in an irreducible supercuspidal representation $\pi$
is terminal. For a constituent $\tau$ as above put
$\widetilde J_\tau=\Stab_{F_x}[\tau]$ and
$\widetilde L=\widetilde\sigma[\tau]$. Then
\[
 \pi\simeq\cI_{F_x}^G\widetilde\sigma
       \simeq\cI_{\widetilde J_\tau}^{G}\widetilde L,\qquad
 I_G(\widetilde\sigma)=F_x,\qquad
 I_G(\widetilde L)=\widetilde J_\tau.
\]
For every $r\ge0$ there is a finite subset $X_r\subseteq X$,
depending only on $G$ and $r$, with the following property.
If $\pi^{B_y(r)}\ne0$ for some $y\in X$, its inducing pair can be
chosen with $x\in X_r$ and $B_x(r)\subseteq\ker\widetilde\sigma$.
\end{thm}

For a fixed central character we can thus reduce the classification
at bounded depth to tests on finite groups (\S\ref{finite}). Terminality alone characterizes admissibility
of compact induction from the full stabilizer
(Proposition~\ref{sum}).

\subsection{Bernstein types and covers}\label{intro:types}
Let $M=\mathbf M(k)$ be a rational Levi subgroup of $G$ and
$\rho$ an irreducible supercuspidal representation of $M$.
The inertial class $\spt=[M,\rho]_G$ allows $G$-conjugation and
twisting by unramified characters of $M$, that is, smooth
characters trivial on every compact subgroup. Write
$\Supp_{\rm inert}(\pi)$ for the inertial class of the cuspidal
support of $\pi\in\Irr G$. A pair $(J,\lambda)$ with $J$ compact
open and $\lambda\in\Irr J$ is an $\spt$-type if
\begin{equation}\label{detect}
  \Hom_J(\lambda,\pi)\ne0
    \quad\Longleftrightarrow\quad \Supp_{\rm inert}(\pi)=\spt
    \qquad(\pi\in\Irr G).
\end{equation}
For $P=MU$ let $i_P^G,r_P$ denote normalized parabolic induction
and Jacquet restriction. Write $j_P:Y\to Y_U$ for the projection
onto the coinvariants of $U$. It is equivariant for compact
subgroups of $M$ also after normalization.

\begin{thm}[Types and covers]\label{main}
There is an $\spt$-type $(J,\lambda)$ such that, writing
$J_M=J\cap M$ and $\lambda_M=\lambda|_{J_M}$, the following hold.
\begin{enumerate}[label=\textnormal{(\roman*)}]
\item $\lambda_M$ is irreducible and $(J_M,\lambda_M)$ is an
$[M,\rho]_M$-type.
\item For every parabolic $P=MU$ with this Levi and opposite
$\bar P=M\bar U$ one has
\[
  J=(J\cap\bar U)J_M(J\cap U),\qquad
  \lambda(J\cap U)=\lambda(J\cap\bar U)=1 .
\]
The pair is a Bushnell--Kutzko cover of $(J_M,\lambda_M)$.
\item For every smooth $G$-module $Y$ and every such $P$ the
map induced by Jacquet projection is a natural isomorphism
\begin{equation}\label{intro:jac}
 \Hom_J(\lambda,Y)\xrightarrow{\ \sim\ }
 \Hom_{J_M}(\lambda_M,r_PY),\qquad f\longmapsto j_P\circ f .
\end{equation}
\end{enumerate}
\end{thm}

For $M=G$ we may take any irreducible constituent of
$\widetilde\sigma|_{K_x}$ in Theorem~\ref{exhaustion} as the type.
For a proper Levi, the same subgroup $J$ and representation
$\lambda$ work for all parabolics with Levi $M$. The corresponding
compact induction is a projective generator of the block
$\mathcal R^\spt(G)$ by Corollary~\ref{progen}.

\subsection{Earlier work}
Our use of filtrations at varying points of the building goes
back to the work of Howe and Moy \cite{HM} and Moy and Prasad
\cite{MP94,MP} on minimal $K$-types. At depth zero,
Moy and Prasad \cite{MP} and Morris \cite{Mor} described
supercuspidal representations and types in terms of cuspidal
representations of finite reductive quotients.

For $\GL_n(k)$, Bushnell and Kutzko \cite{BK,BKsemi} constructed
all supercuspidal representations and a type for every Bernstein
component. By their theory of covers \cite{BKcover}, a cover in
$G$ of an $[M,\rho]_M$-type is an $[M,\rho]_G$-type.
S\'echerre and Stevens \cite{SS} constructed types
for all components of inner forms of $\GL_n$. For symplectic,
unitary and special orthogonal groups in odd residue characteristic,
Stevens \cite{Ste} proved exhaustion of the supercuspidal
representations, and Miyauchi and Stevens \cite{MiS} constructed
types for all components.

For tamely ramified groups, Yu \cite{Yu} generalized Adler's
construction \cite{Adl} by using a sequence of twisted Levi
subgroups. For irreducibility see Fintzen \cite{FC}. Kim and Yu
\cite{KY} adapted Yu's construction to types. In characteristic
zero, Kim \cite{Kim} proved exhaustion for sufficiently large
residue characteristic. Fintzen \cite{FT} treated both equal and
mixed characteristic. Assuming that $\mathbf G$ splits over a
tamely ramified extension and that $p$ does not divide the order
of its absolute Weyl group, she proved that every irreducible
supercuspidal representation arises from Yu's construction and
every irreducible smooth representation contains a Kim--Yu type.

Reeder and Yu \cite{RY} constructed epipelagic representations
from stable functionals on Moy--Prasad quotients. More recently,
Fintzen and Schwein \cite{FS} extended the construction of tame
supercuspidal representations to arbitrary residue characteristic
when the residue field has at least four elements.
In this paper we work directly with fixed vectors in
representations of $G_{x,0+}$, without any tameness assumption.

\subsection{Ideas of the proofs}
Let $\pi$ be irreducible and supercuspidal. Where in the building
should we look for an inducing pair? We vary $x$ and an irreducible
constituent $\tau$ of $\pi|_{N_x}$, keeping a fixed depth bound.
If balance fails, consider the largest depth at which it fails.
At that depth choose a direction with fixed vectors but no
opposite with fixed vectors. By moving a short distance in this
direction and choosing a new constituent, we can lower the depth
of failure or, at the same depth, reduce the size of the filtration
quotient. We show that the successive minima are attained.
At a minimizing choice $\tau$ must therefore be balanced.

Choose an irreducible representation of $F_x$ in $\pi$ containing
$\tau$. If terminality fails in a direction with parabolic $P=MU$,
we follow a ray in that direction. As $y$ moves along the ray,
the groups $N_y\cap U$ grow to exhaust $U$. A vector maps to zero
in the Jacquet module precisely when its average over one of
these groups vanishes. The key is to average first in the
opposite direction and then in the direction of the ray.
Under the balance assumption we prove that the resulting spaces
are mapped isomorphically to one another by averaging across each
wall. From the failure of terminality we obtain a nonzero vector
in the first such space. Its image in the Jacquet module is
therefore nonzero, contradicting supercuspidality.

From a nonzero intertwiner between cuspidal pairs at distinct
points we would obtain fixed vectors in the direction joining the
points, contrary to terminality. By the double coset formula we
deduce irreducibility of compact induction and uniqueness of the
pair up to conjugacy. The identification with $\pi$ follows by
Frobenius reciprocity. This finishes the proof of Theorem~\ref{exhaustion}.

To deduce Theorem~\ref{main}, we apply Theorem~\ref{exhaustion} in $M$ and take an irreducible
constituent on the compact stabilizer as our Levi type.
We lift it to a compact open subgroup of $G$ by averaging in
opposite directions. By the same comparison along rays we identify
the multiplicity of the lift in $Y$ with that of the Levi type in
$r_PY$. We need the same lift for all $P$ with Levi $M$ since
the choice of $P$ in an embedding
$\pi\hookrightarrow i_P^G(\rho\otimes\chi)$ may depend on the
irreducible representation $\pi$ in the block. Here $\chi$ is
an unramified character of $M$.

By Clifford theory we write the lift as an induction from a
representation trivial on both unipotent factors for every such
$P$. We then verify the Hecke algebra condition for a cover by
transporting the action of a strongly positive element of $Z(M)$
through the Jacquet isomorphism.

The paper is organized as follows. In \S\S\ref{norms}--\ref{directions} we study filtrations along
segments, and in \S\ref{u:section} we find a balanced constituent. In
\S\S\ref{contact}--\ref{averaging}
we study intertwining and opposite averaging. In
\S\S\ref{apartment}--\ref{wall} we lift representations from a Levi
subgroup and compare fixed spaces with Jacquet modules.
We prove exhaustion in \S\ref{cusp} and construct types in
\S\ref{type}. In \S\S\ref{rays}--\ref{descent} we use root group
factorizations to carry out the Clifford theory argument.
Finally, in \S\ref{end} we verify the cover condition and complete
the proof of Theorem~\ref{main}.

\subsection*{Use of generative AI}
The author used ChatGPT
to explore strategies, check mathematical arguments, and assist with the drafting and editing of the
text, including the presentation of proofs. The author takes full responsibility for the final manuscript.

\section{The building and its filtrations}\label{norms}
Normalize the valuation $\nu$ of $k$ by $\nu(\vp)=1$ for a
uniformizer $\vp$. We identify a representation with its underlying
space when taking subspaces. Hermitian products are linear in the
first variable. For a compact subgroup $D$, let $e_D$ be probability
averaging. If $V$ is a subspace of a representation $Y$, write
$V^D=V\cap Y^D$, even if $D$ does not preserve $V$. When $e_D$
preserves $V$ this equals $e_D V$. We use $[g,h]=ghg^{-1}h^{-1}$.

We use admissibility of irreducibles \cite[Theorem~2.5]{BZ}
and the two characterizations of an irreducible supercuspidal
representation by compact support of smooth matrix coefficients
modulo the center and by vanishing of the Jacquet modules for all
proper parabolics \cite{Ren}. For $P=MU$ let $\delta_P$ be the
modulus of $P$. With the notation of \S\ref{intro:types},
\[
 j_P\pi_Y(m)=\delta_P(m)^{1/2}\pi_{r_PY}(m)j_P
                   \qquad(m\in M).
\]

\subsection{The two stabilizers and central characters}\label{fixers}
Let $\mathcal E_G$ be a basis of the group of $k$-rational
algebraic characters of $\mathbf G$. Define
\[
 \nu_G:G\longrightarrow\Z^{\mathcal E_G},\qquad
 g\longmapsto(\nu(\chi(g)))_{\chi\in\mathcal E_G}.
\]
It vanishes on all compact subgroups. The two stabilizers of
\S\ref{intro:pairs} are related by
\[
                        K_x=F_x\cap\ker\nu_G .
\]
The group $F_x$ is open and compact modulo the center.
The group $K_x$ is the stabilizer of any enlarged lift, since
the translation action in the additional directions is determined
by $\nu_G$. In particular $K_x$ is compact open, since the
connected parahoric is compact open of finite index in the
enlarged fixer \cite[\S3.1]{MP}. It is normal in $F_x$. In particular,
\[
            F_x\cap U=K_x\cap U
\]
for every parabolic radical $U$, since rational characters are trivial
on unipotent groups.
Neither stabilizer is required to be a connected parahoric.
In particular $N_x$ is contained in $K_x$.

Let $\mathbf A$ be the maximal $k$-split central torus of $\mathbf G$.
Put $\Gamma_G=X_*(\mathbf A)(\vp)$. Then
\begin{equation}\label{central}
 [F_x:K_x\Gamma_G]<\infty,\qquad
 K_x\cap\Gamma_G=1,\qquad F_x/K_x\hookrightarrow\Z^{\mathcal E_G}.
\end{equation}
Indeed let $\mathbf R=\operatorname{Rad}(\mathbf G)$ be the
maximal central torus. The multiplication
$\mathbf R\times\mathbf G_{\rm der}\to\mathbf G$ is a central
isogeny. We use its effect on rational character spaces, without
assuming surjectivity on $k$-points. Restriction identifies
$X^*_k(\mathbf G)_{\mathbb Q}$ with $X^*_k(\mathbf R)_{\mathbb Q}$,
where the subscript means tensor with $\mathbb Q$. Over a finite
Galois splitting field of $\mathbf R$, the perfect pairing of
characters and cocharacters stays perfect on invariant rational
spaces by averaging. These cocharacters are precisely
$X_*(\mathbf A)_{\mathbb Q}$. Thus $\nu_G$ on $\Gamma_G$ is
injective with finite index image in $\Z^{\mathcal E_G}$.
We deduce \eqref{central}. In particular $\Gamma_G$ is discrete and closed,
since each open fiber of $\nu_G$ meets it in at most one element.
By the elementary divisor theorem and extraction
of roots in $\C^\times$, every character of $\nu_G(F_x)$ or
$\nu_G(\Gamma_G)$ extends to that ambient lattice. By pulling back
along $\nu_G$ we obtain an unramified character of $G$.

The quotient $F_x/\Gamma_G$ is compact by \eqref{central} and
compactness of $K_x$. Using the maximal central torus also covers
positive characteristic, when the connected scheme-theoretic
center may fail to be a torus.

Every irreducible smooth representation of $G$ or of $F_x$ has
a central character. Indeed a cyclic smooth module is at most
countable dimensional by second countability. If $T$ were a
nonscalar endomorphism of a simple module, then for a fixed nonzero
vector $v$ the vectors $(T-z)^{-1}v$, $z\in\C$, would be linearly
independent. Indeed, by clearing denominators in a nontrivial finite
relation we would obtain $P(T)v=0$ for a nonzero polynomial $P$.
This is impossible since each linear factor acts invertibly.
The assertion now follows from Schur's lemma.

In particular, after twisting by a character of $G$ as above,
any $\widetilde\sigma\in\Irr F_x$ factors through the compact group
$F_x/\Gamma_G$. It is therefore finite dimensional, and its
restriction to $K_x$ is semisimple. Such twists preserve every
fixed-vector test, since they are trivial on the compact subgroups
involved. They also preserve the intertwining spaces when applied
on both sides. We will use the twist only on specified
representations. In particular we make no central character
assumption on an arbitrary smooth module $Y$.

For an irreducible representation of either $F_x$ or $K_x$ the
$N_x$-isotypic spaces are permuted transitively by that group.
Indeed, the permutation action follows from normality, and the sum
over each orbit is a subrepresentation. Conjugation by $F_x$ permutes
all apartments through $x$ and preserves the filtrations. Thus
balance is independent of the chosen $N_x$-constituent. By the same
orbit argument for $K_x\lhd F_x$ and the equality of the two
intersections with $U_a$, we have for every constituent $\sigma$ of
$\widetilde\sigma|_{K_x}$
\begin{equation}\label{two-tests}
\begin{aligned}
 (x,\widetilde\sigma)\text{ is balanced}
       &\ \Longleftrightarrow\ (x,\sigma)\text{ is balanced},\\
 (x,\widetilde\sigma)\text{ is terminal}
       &\ \Longleftrightarrow\ (x,\sigma)\text{ is terminal}.
\end{aligned}
\end{equation}
For the second equivalence use that all constituents are conjugate
and that fixed vectors for a compact subgroup of $K_x$ are taken
summand by summand.

If $X$ is a point, $F_x=G$ and the two tests are automatic.
After a twist the group acts through a compact quotient, so every
irreducible is supercuspidal. The balancing theorem below follows
in this case by decomposing the $N_x$-span of a nonzero
$B_x(r)$-fixed vector, using normality of $B_x(r)$ in $N_x$.
The arguments about nonzero directions concern positive reduced
rank.

\subsection{Apartments and relative roots}
Fix a maximal $k$-split torus $\mathbf S$, its apartment $\mathcal A$,
and its full relative root system $\Phi$, possibly nonreduced. The
translation space of $\mathcal A$ and the subsystem vanishing at a
vector $a$ are denoted by
\[
  E=(X_*(\mathbf S)/X_*(\mathbf A))\otimes_\Z\R,\qquad
  \Phi_a=\{\alpha\in\Phi:\alpha(a)=0\}.
\]
Our convention is that $\lambda(\vp)$ acts by translation by the
negative of the image of $\lambda$ in $E$. Fix a $G$-invariant
Euclidean building metric, with norm $\|\cdot\|$ on $E$.
We write $M_a$ for the Levi generated by $Z_G(\mathbf S)$
and the root groups for $\Phi_a$, $U_a$ for the group generated
by the roots with $\alpha(a)>0$, and $P_a=M_aU_a$. These are groups
of rational points. Indeed, the
equalities $\alpha(a)=0$ cut out a rational subspace of $E$. Within it
the strict root inequalities at $a$ define a relatively open cone.
By choosing a rational vector in this cone and clearing denominators,
we obtain a cocharacter defining the same parabolic and Levi. In particular
$P_0=M_0=G$ and $U_0=1$. For a subgroup $H$ we use $H_a=H\cap U_a$,
$H_{\rm L}=H\cap M_a$, and $H_\pm=H_{\pm a}$ when $a$ is understood.

A frame is an apartment with coordinates transported from the reference
one. The change $f$ sends a subgroup $H$ to $ {}^fH=fHf^{-1}$.
In expressions such as $\alpha(x)$ for a point rather than a vector,
we fix affine coordinates with the origin used for the root
valuations. Translating the origin shifts the valuation constants
by the compensating amount, leaving the affine levels unchanged.

\begin{lem}[Building facts]\label{common}
Any two points lie in a common apartment. Apartments containing
a nonempty bounded subset $\Omega$ of an apartment are conjugate
under its pointwise fixer. Any two germs based at $x$ have a common
apartment.
Every bounded set meets a fixed orbit $Gx$ in finitely many points.
\end{lem}
\begin{proof}
The first two assertions are the apartment and fixer properties
of the Bruhat--Tits building \cite[\S\S3.2,7.4]{BT}, \cite{KP}. For the assertion on
germs, take an alcove containing an initial segment of each in its
closure, then an apartment containing both alcoves. The complex is
locally finite, with finitely many cell shapes, and in a bounded region
there are finitely many cells. An element taking $x$ to the
relative interior of a cell maps the cell containing $x$ in its
relative interior onto that cell. Its restriction is determined
by the images of the vertices, with only finitely many choices.
\end{proof}

\subsection{Precise filtration inputs}
For the group filtration, torus convention and depth commutators we use
\cite[\S3.2, p.~103]{MP}. Equivariance for the full fixer
follows from \cite[Proposition~2.2.1(a)]{AD}. For positive-depth
parabolic factorizations see \cite[Theorem~4.2]{MP}. For ordered
products and unramified descent compare
\cite[\S\S6.4.9, 6.4.48]{BT} and
\cite[\S1.16, pp.~8--9, and \S\S1.19--1.21]{Vig}.
For full pointwise fixers we use \cite[\S7.4]{BT} and
\cite[(16) and Proposition~3.2]{MS}. We describe separately the
positive-depth group and the level-zero fixer.
\begin{enumerate}[label=\textnormal{(\alph*)}]
\item $C_x(s),B_x(s)$ are equivariant compact open filtrations, normal
in $F_x$. The strict groups are a basis at the identity as $s$ grows.
For $s>0$,
\begin{equation}\label{comm}
             [N_x,C_x(s)]\subset B_x(s).
\end{equation}
Indeed $N_x=C_x(\delta)$ for small $\delta>0$ and the commutator
adds depths. Equivalently, for strict filtrations take $C_x(s)=
B_x(s-\epsilon)$ and $N_x=B_x(\delta)$ with $0<\epsilon<\min(s,\delta)$
sufficiently small.
\item For $H=C_x(s),B_x(s)$ or $N_x$, each element factors uniquely
with one factor in $H\cap Z_G(\mathbf S)$ and one in each
intersection with a root group on an indivisible ray, in any
fixed root order.
For $F_x\cap U_a$ the corresponding positive-ray product holds
at weak level zero. The same holds for pointwise fixers on an
apartment intersected with $U_a$, imposing the bounds at every point.
\item In a compatible apartment over the maximal unramified extension
$K$ use the affine levels of the root groups, restricted to the
$k$-apartment, and the constant levels of the torus. Thus a possible
jump has form $\ell(x)=c+\alpha(x)$ for a relative root $\alpha$
or for $\alpha=0$. On a bounded part of the apartment only finitely
many such functions meet any given bounded interval. A weak cutoff uses
$\ell(x)\ge s$ and a strict cutoff uses $\ell(x)>s$ on the contributing
generators. On a multipliable ray retain both gradients. More precisely,
in valued-root notation for an indivisible root $\beta$ over $K$,
the positive-depth factor on its ray is
\[
 U_{\beta,s-\beta(x)} U_{2\beta,s-2\beta(x)}
\]
with the second factor omitted if absent. Here $U_{\beta,d}$ is the subgroup of the root group
for $\beta$ on which the root valuation is at least $d$.
For a strict cutoff take both bounds strict. At depth zero the fixer on a ray uses the usual
weak bound $U_{\beta,-\beta(x)}$.
\end{enumerate}

Here are details on conventions and descent. Take a maximal
$K$-split torus defined over $k$ containing $\mathbf S$, with
compatible apartment as in \cite[\S\S3.1--3.2]{MP} and
\cite[\S2.1.3]{AD}. Its centralizer $\mathbf T$ is a torus
since $\mathbf G_K$ is quasi-split. We use the enlarged apartment
upstairs and an affine lift of the reference reduced apartment.
Changing the lift in the central directions leaves all root
values unchanged. Normalize the valuation by
$\nu(\vp)=1$, extending it to the splitting field and rescaling all
depths, affine constants and apartment coordinates consistently.
For positive depth $s$ the torus input is
\[
 T_s=\{t\in T_0:\nu(\chi(t)-1)\ge s
                         \text{ for all }\chi\in X^*(\mathbf T)\},
 \qquad T_0=\mathbf T(K)\cap \mathbf G(K)_{x,0}.
\]
Here $\mathbf G(K)_{x,0}$ is the connected parahoric.
Let $L/K$ be the splitting field of $\mathbf T_K$ and
$e=[L:K]$. This is a totally ramified extension. The valuation
on $L$ in \cite[\S3.2]{MP} is $e\nu$, so their depth parameter
is $es$ when ours is $s$. We use the convention of
\cite[\S2.4]{FM}, including the intersection with the parahoric
in the definition of $T_0$, which is independent of the point in
the apartment \cite[\S3.2, p.~103]{MP}. In particular we need no
identification of $T_0$ with the whole bounded subgroup.

The set $e^{-1}\Z$ contains all possible jumping depths of the
torus. We include the affine levels of every root valuation,
even those at which there is no jump after intersection with $G$.
These lists are locally finite since the root valuations take
values in discrete arithmetic progressions up to finitely many
shifts, and there are only finitely many roots.

\smallskip\noindent\emph{Ordered products at positive depth.}
We spell out the order argument so that the valuation scale
in the torus factor and the order used in descent are explicit.
Over $K$ write $\widetilde C(t)=\mathbf G(K)_{x,t}$ and
$\widetilde B(t)=\mathbf G(K)_{x,t+}$. For $t>0$ let $R_i(t)$
run through $T_t$ and the ray subgroups in (c), one per
indivisible root over $K$. On a multipliable ray the second
factor is central in the root group. By the generator description
in \cite[\S3.2]{MP}, \cite[\S\S2.3--2.4]{FM}, and the calculation
on a multipliable ray below, the $R_i(t)$ generate $\widetilde C(t)$.

Fix $s>0$. We first produce a factorization at depth $s$ in
negative, torus, positive order for any positive system over $K$,
in any order within each sign. Start with all factors equal to
$1$. Visit $s$ and then the distinct candidate levels above $s$
in increasing order. Suppose that the current product agrees
with the desired element modulo $\widetilde C(t)$.
We can correct its factors by right multiplication by elements
of $R_i(t)$ so that it agrees modulo $\widetilde B(t)$. Indeed
\[
 [\widetilde C(s),\widetilde C(t)]
 \ \subseteq\ \widetilde C(s+t)\ \subseteq\ \widetilde B(t)
 \qquad(t\ge s).
\]
Thus we can distribute the correction among the factors in the
chosen order. Between consecutive candidate levels the cuts do
not change.

The groups $\widetilde C(t)$ shrink to $1$ as $t\to\infty$.
For the torus use a basis of its character lattice. For the
root groups use the coordinates of \cite[\S2.2]{FM}. In particular
on a multipliable ray, in the coordinates $(u,w)$ of
\cite[Remark~2.2.1]{FM} we have
$\varphi_\beta=\nu(w)/2\le\nu(u)$ and
$\varphi_{2\beta}(0,w)=\nu(w)$. Hence for any fixed matrix
congruence subgroup in a faithful representation, all generators
at sufficiently large depth lie in that subgroup.

Since $K$ need not be complete, work momentarily in its
completion. The successive factors are Cauchy, as all sufficiently
late corrections and their products lie in any prescribed
congruence subgroup. They converge in the matrix group, and
the error tends to $1$ by the same estimate.
The product of the limits is the prescribed $K$-point. In this
order the factors are the coordinates on the big cell, with
ordered root group coordinates on each unipotent radical.
These coordinates and their inverse are defined over $K$.
Indeed after passing to a separable splitting field this is the
usual root group product, grouping together all absolute roots
on each relative ray. Hence the point is in the big cell over
$K$ and each limiting coordinate is in $K$. The subgroups
$R_i(s)$ are closed in their respective groups of $K$-points
(the root cut on a ray is open there), so the coordinates belong
to $R_i(s)$. Uniqueness follows from the same coordinates.
For a strict cut, including $0+$, use a sufficiently close
larger weak cut simultaneously for all factors.

\smallskip\noindent\emph{Grouping the factors before descent.}
Let $\widetilde H$ denote any of these positive filtration groups.
Choose a vector regular for the relative $k$-roots and a positive
system over $K$ refining its signs. Order the factors by negative,
zero and positive restrictions on the vector. Inside the zero
block use negative, torus, positive order over $K$. The whole
zero block is $\widetilde H\cap Z_{\mathbf G}(\mathbf S)(K)$
by uniqueness in the big cell for the $k$-parabolic. At fixed
depth this block is constant along the $k$-apartment.

On each side put the roots whose restrictions are on the same
$k$-root ray consecutively. By uniqueness of ordered products in
the ambient unipotent radical, each block is the intersection of
$\widetilde H$ with the corresponding $k$-defined root subgroup
over $K$. Thus each block is stable under $\operatorname{Gal}(K/k)$.
As in \cite[\S\S1.19--1.21]{Vig}, apply a Galois element to the
grouped product of a fixed point. By uniqueness each block is
fixed separately. This proves the product assertion in this order
over $k$, since the rational filtration is the intersection
with $G$ by \cite[\S3.2]{MP}. This applies to strict cuts as well,
by taking unions. We take no Galois fixed points of quotients.

Finally, over $k$ the factors can be put in any order. At a positive
jump $t$, their images in $C_x(t)/B_x(t)$ form a direct product.
They commute by \eqref{comm}. A product in the order already
proved belongs to $B_x(t)$ only if each factor belongs to $B_x(t)$,
by uniqueness and the decomposition of $B_x(t)$ in that same
order. Thus in any new order the corrections at depth $t$ exist
and are unique modulo the next cut. They commute modulo $B_x(t)$
with all previously chosen factors by \eqref{comm}. Successive
correction as above proves existence, now in compact groups.
For uniqueness, let $(a_i)$ and $(b_i)$ be tuples with the
same product in the new order. If $d_i=a_i^{-1}b_i\in C_x(t)$
for every $i$, then by \eqref{comm}
\[
  1=\Bigl(\prod_i a_i\Bigr)^{-1}\prod_i b_i
      \equiv\prod_i d_i\pmod{B_x(t)} .
\]
By the direct product assertion every $d_i$ lies in $B_x(t)$.
Starting at the original depth and repeating at each successive
jump, we obtain $d_i=1$ for every $i$.

\smallskip\noindent\emph{The weak fixer on a radical.}
Let $\Omega$ be a point or a segment in the reference apartment.
Choose a positive system refining the direction $a$, and denote its
maximal unipotents by $U^\pm$. By \cite[(16) and Proposition~3.2]{MS}
the full pointwise fixer has the form
$U_\Omega^+U_\Omega^-\mathcal N_\Omega$, where the first two
groups are the ordered products of the factors with the bounds on
$\Omega$ and $\mathcal N_\Omega$ is the pointwise fixer in the
apartment normalizer. Its intersection with $U^+$ is precisely
$U_\Omega^+$. In fact if $u_+u_-n\in U^+$ then $n\in U^-U^+$.
By the opposite Bruhat decomposition its Weyl part is trivial.
By uniqueness in $U^-Z_G(\mathbf S)U^+$ we then have $n=1$
and $u_-=1$. To obtain the intersection with $U_a$, we need only
retain the strictly positive $a$-roots in $U_\Omega^+$, again
by uniqueness. This calculation also applies over $K$.
For rational unipotent elements fixing a reduced point is equivalent
to fixing its enlarged lift, since the central translation is zero.
By the equivariant embedding for the unramified extension we may
therefore impose these bounds upstairs and intersect with the
rational radical. In particular we use the weak bounds at level
zero even if the full point stabilizer has components.
No descent from a wildly ramified splitting field is used.

\smallskip\noindent\emph{The weak cutoff on a multipliable ray.}
One can also check explicitly why the second gradient is needed.
In the quasi-split valued root datum upstairs write $\varphi_\beta$
for the valuation on a multipliable root group. It has
$\varphi_{2\beta}(z)=2\varphi_\beta(z)$ on $U_{2\beta}$.
For $u\in U_{\beta,s-\beta(x)}$, take a representative $u'$ of
$uU_{2\beta}$ of maximal $\varphi_\beta$, using $1$ for the trivial
coset. Such a maximum exists for a nontrivial coset by discreteness
and closedness of $U_{2\beta}$. Otherwise the coset would accumulate
at $1$. A nonidentity $u'$ has an affine-root jump for $\beta$ by
the definition of the reduced jump set $\Gamma_\beta^\prime$ of the valuation \cite[\S2.3]{FM}. For
$z=(u')^{-1}u$ one has
\[
 \varphi_{2\beta}(z)\ge 2(s-\beta(x))\ge s-2\beta(x)
 \qquad(s\ge0).
\]
Here the value at $1$ is $+\infty$. The first inequality follows from
$\varphi_\beta(u')\ge\varphi_\beta(u)$ and the subgroup property
of the $\beta$-cutoff. Thus we may use the full $\beta$-cutoff
in the product of the two ray factors even when affine roots of
gradient $\beta$ arise only from maximal coset valuations.
For strict bounds the first inequality becomes strict.
The second factor can contribute independently at positive depth.

\smallskip\noindent\emph{Two consequences used below.}
If no candidate function for a specified collection of rays takes
value $s$, the weak and strict products there coincide. The converse
is unnecessary, as redundant jumps may be present. Second, if
$\ell(y)-\ell(x)$ is positive for every gradient used by a unipotent
radical, its weak group at $x$ lies in its strict group at $y$
at the same depth. This includes the weak fixer at zero. These
are comparisons of subgroups, with no assertion identifying a
filtration quotient with a Lie algebra quotient.

\section{Factorizations for parabolics and segments}\label{proper:section}
For $a,b\in E$ let $a\star b=a+\epsilon b$ for sufficiently small
$\epsilon>0$. Use it only through the signs of its roots. A root
vanishes on $a\star b$ precisely when it vanishes on both $a,b$.
A tie of $a$ means a root in $\Phi_a$. A refinement preserves every
strict sign of $a$. The vector $a$ is then called a face of the refinement.

We record the parabolic inclusion
\[
                      P_a\cap P_b\subseteq P_{a\star b}.
\]
To see this, use a faithful rational representation of $\mathbf G$. Lift $a,b$ to real cocharacters of $\mathbf S$.
Membership in $P_a$ is equivalent to preserving the descending weight
filtration for $a$. For integral vectors this follows by conjugating by
the cocharacter and taking the limit at zero. For real vectors one may
approximate in the rational flat with the same signs of roots and of
all weight differences, then clear denominators. A matrix entry allowed
by both filtrations has weight difference nonnegative on both vectors
and hence on their positive combination. The inclusion follows.
Also $U_{a\star b}\subseteq P_a$ by the signs of its generating roots.

\begin{lem}[Root group products]\label{gauss}
For $H=C_x(s),B_x(s)$ or $N_x$, and either order of the signs,
\[
 H=H_{-a}(H\cap M_a)H_a.
\]
For these groups and also $H=F_x$, $H_b$ factors in either order by
negative, zero and positive $a$-signs inside $H_b$. In particular
\[
  H_{a\star b}=H_a(H\cap M_a\cap U_b)
             =(H\cap M_a\cap U_b)H_a .
\]
Each of these products is unique. We have
$F_x\cap P_a=(F_x\cap M_a)(F_x\cap U_a)$.
\end{lem}
\begin{proof}
Order the root factors of \S\ref{norms} by their signs. To see the
assertion about intersections, take a positive system refining the
$b$-signs, and factor $H_b$ in the indicated order. The three
resulting products belong to $U_{-a},M_a,U_a$ respectively. By uniqueness
in the big cell, if the element lies in one of these three groups,
the other two factors are trivial. The same proof allows further subdivisions
by signs. For the last assertion take $a\ne0$. The group $P_a$
fixes the ideal endpoint of the ray toward $a$. Indeed a root
element of positive slope fixes a tail of that ray by the root
bounds. One of zero slope fixes a parallel ray in its fixed
half-apartment, and $Z_G(\mathbf S)$ acts by translations.
These elements generate $P_a$. An element of $F_x\cap P_a$
therefore fixes the ray from $x$ pointwise by uniqueness of the
ray from a point to an ideal endpoint. Its negative factor in
Lemma~\ref{segmentfix} below is trivial by big cell uniqueness.
For $a=0$ the assertion is tautological.
\end{proof}

\begin{lem}[Full segment fixer]\label{segmentfix}
For $x,y\in\mathcal A$, $v=y-x\ne0$, one has
\[
 F_x\cap F_y=(F_y\cap U_{-v})(F_x\cap M_v)(F_x\cap U_v),
 \qquad F_x\cap M_v=F_y\cap M_v.
\]
The product is unique. Also
\[
 F_x\cap U_v\subseteq N_y,\quad F_y\cap U_{-v}\subseteq N_x,
 \quad C_x(s)\cap U_v\subseteq B_y(s)\cap U_v\quad(s>0).
\]
\end{lem}
\begin{proof}
On a root factor with gradient $\alpha$ we have
$\ell(y)=\ell(x)+\alpha(v)$. The displayed containments and their
counterparts with the endpoints exchanged follow from the strict
increase in level on positive roots.
The statement holds on both parts of each multipliable ray. Elements
of $M_v$ fix the two ideal endpoints of the line, so those fixing
either point fix the line pointwise.

For $\Omega=[x,y]$, the pointwise fixer is
$U^-_\Omega U^+_\Omega\mathcal N_\Omega$, where $\mathcal N_\Omega$
is the pointwise fixer in the apartment normalizer and the two
unipotent products are for a positive system refining $v$
\cite[Proposition 3.2 and (16)]{MS}. Each element of
$\mathcal N_\Omega$ has Weyl part fixing $v$, hence belongs to $M_v$.
Indeed the stabilizer of $v$ in the finite relative Weyl group is
generated by the reflections in roots vanishing on $v$, each with a
representative in $M_v$. Take strictly negative $v$-roots first,
then negative and positive roots of zero $v$-slope, then strictly
positive ones. The final normalizer factor moves past the last
product since it preserves $U_v$ and fixes $\Omega$. The claimed
factorization follows because the stricter endpoint on negative roots
is $y$ and on positive roots is $x$. The opposite containment follows
from the inclusions just proved. The factors are unique by the
big cell decomposition $U_{-v}M_vU_v$. The proof also applies
to point stabilizers with components.
\end{proof}

\section{Germs and short moves}\label{directions}
At each point $x$ we take a reference apartment through $x$.
When comparing two points we choose a common reference apartment.
Write $(f,a)$ for the germ represented by $f(x+ta)$ for small $t\ge0$,
where $f\in F_x$. Here two segments define the same germ
if their values agree for all sufficiently small $t\ge0$. This
convention keeps track of the speed of a segment.
The group $N_x$ acts trivially on germs. Indeed
its root factors have strictly positive level and its centralizer
factor fixes the apartment. Thus each element fixes a neighborhood of
$x$ in that apartment, and the same holds on any apartment by normality.
The group $F_x$ is transitive on apartments through $x$ by
Lemma~\ref{common}. Thus every germ has a representative of this form.
A change of frame which fixes a germ need not normalize the associated
unipotent radical. We will use the following two lemmas to control
that ambiguity.

\begin{lem}[Lifting a germ stabilizer]\label{frlift}
If $p\in F_x$ preserves the germ $b$, then
\[
 p=l t k',\qquad l\in N_x\cap U_{-b},\quad
 t\in F_x\cap U_b,\quad k'\in F_x\cap M_b .
\]
In particular $p$ preserves the germ of every face of $b$.
\end{lem}
\begin{proof}
Apply Lemma~\ref{segmentfix} with $y=x+\epsilon b$ and move
the Levi factor to the right. For any face $a$ of $b$ one has
$P_b\subseteq P_a$, so $tk'$ fixes the ray of $a$ when $a$ is nonzero.
The remaining factor fixes all germs. For $b=0$ take $k'=p$.
\end{proof}

\begin{lem}[Transport of germs]\label{frtransport}
If $h\in F_x$ takes the germ $c$ to the germ $b$, there exists
$n\in N_x$ such that $ {}^{nh}U_c=U_b$. Every opposite to $(1,a)$
is represented by $(u,-a)$ for some $u\in F_x\cap U_a$.
An arbitrary second germ can be represented by $(um,b)$ with
$u\in F_x\cap U_a$ and $m\in F_x\cap M_a$.
\end{lem}
\begin{proof}
Choose an apartment change $q$ from $h\mathcal A$ to $\mathcal A$
fixing the common short segment of $b$ pointwise. Then $qh$ normalizes
the apartment and sends $c$ to $b$, so $ {}^{qh}U_c=U_b$.
Write $q^{-1}=l t k'$ by Lemma~\ref{frlift}. As $tk'$ normalizes
$U_b$, take $n=l^{-1}$. For the other assertions choose an apartment
containing both germs and a change to it fixing the initial segment of
$a$. Factor this change as in Lemma~\ref{frlift}. Discard its first
factor on germs. In the case of an opposite the Levi factor also fixes
the negative ray.
\end{proof}

In particular suppose $(f,a)$ and $(f',a')$ represent the same
direction. By applying the lemma to $f^{-1}f'$ and using normality
of $N_x$ in $F_x$, we obtain $n\in N_x$ such that
$ {}^{nf'}U_{a'}={}^fU_a$. For any positive filtration subgroup $H$
at $x$, conjugation by $n$ identifies the intersections with $H$.
For $\tau\in\Irr N_x$, the operator $\tau(n)$ therefore identifies their invariant spaces.
This is the independence needed in the definition of balance.

\begin{lem}[Short moves]\label{short}
Fix $x$ and take $y=x+v$ sufficiently close in the apartment. Then
\begin{equation}\label{u:short}
 N_x\subseteq N_y=N_x(F_x\cap U_v),\quad
 F_y\cap U_{\pm v}\subseteq N_y,\quad
 F_x\cap M_v=F_y\cap M_v.
\end{equation}
The two germs $\pm v$ at $y$ are each other's unique opposites.
\end{lem}
\begin{proof}
By local finiteness every strict comparison of a level with zero at $x$
persists at $y$. Thus $N_x\subseteq N_y$. The negative and Levi
factors of $N_y$ are in $N_x$. More explicitly, on a positive
$v$-slope ray the condition $\ell(y)>0$ is equivalent to
$\ell(x)\ge0$, and on a negative one it is equivalent to
$\ell(x)>0$. These equivalences hold for every contributing
gradient on the ray. Thus
\[
 N_y\cap U_v=F_x\cap U_v,\qquad
 N_y\cap U_{-v}=N_x\cap U_{-v}.
\]
The first assertion in \eqref{u:short} follows from the product
decomposition for $N_y$. For the second, no level with nonzero
$v$-slope can equal zero at $y$. The Levi equality follows from
Lemma~\ref{segmentfix} for $v\ne0$ and is tautological for $v=0$.
By Lemma~\ref{frtransport} at $y$, any opposite of $(1,v)$
is represented by $(u,-v)$ with $u\in F_y\cap U_v$.
Since $u\in N_y$, this is the germ $(1,-v)$. The same argument
applies with the signs reversed.
\end{proof}

We will subdivide compact subsets of the apartment so that $F_y$
is constant on each relatively open cell. Indeed the full fixer
is a product of the root fixers and the point stabilizer in the
apartment normalizer. Include the affine walls at level zero and
the fixed sets of all elements of the affine normalizer image
meeting the compact region in fixed points. There are finitely many
such elements since the translation group is a lattice and the
linear part is finite. Each fixed set can be cut out by finitely
many affine hyperplanes. This refinement handles elements permuting
the vertices of a facet.

\section{Balancing a positive congruence type}\label{u:section}

\subsection{The survival test}
Let $x\in X$. We call $\tau\in\Irr N_x$ a \emph{positive type} at $x$.
It occurs in $\pi$ if $\Hom_{N_x}(\tau,\pi)\ne0$. Given a filtration
subgroup $H=C_x(s)$ for $s>0$ or $H=B_x(s)$ for $s\ge0$, put
\[
 \Sigma_H(\tau)=\{(f,a): f\in F_x,\ a\in E,\quad
                           \tau^{{}^f H_a}\ne0\}.
\]
We say that the germ represented by $(f,a)$ \emph{survives} at $H$
if $(f,a)\in\Sigma_H(\tau)$. This is well defined. By
Lemma~\ref{frtransport}, the unipotent radicals associated to two
representatives of the same germ are conjugate by an element of $N_x$.
The same holds after intersection with $H$ since $H$ is normal in $F_x$.
Conjugation by an element of $N_x$ preserves the dimension of the
fixed space in $\tau$. We may take any given frame $f$ as our
reference frame by replacing $\tau$ by the representation
$n\mapsto\tau(fnf^{-1})$. This change does not require $f$ to
stabilize the class of $\tau$.

In each frame, survival depends only on the signs of the relative
roots and passes to faces, since passing to a face can only decrease
the unipotent radical. We use the arrangement of \emph{all} the
relative roots, including roots whose affine walls miss $x$.
We say that $\Sigma_H(\tau)$ has \emph{opposition} if each
surviving germ has a surviving opposite. We call $\Sigma_H(\tau)$
\emph{convex} if, in each frame, $a\star b$ survives whenever
$a,b$ survive. Since survival depends only on signs and passes to
faces, this is equivalent to closure under nonnegative linear
combinations in each frame. In fact, starting at $a$, follow $a+t b$ as $t$
increases. There are finitely many changes of sign. At a change
the direction on the wall is a face of the preceding direction,
and the next signs are those of its refinement by $b$. The converse follows
from the definition of $\star$.

A positive type is \emph{balanced} if $\Sigma_{C_x(s)}(\tau)$
has opposition for every $s>0$. This includes the family at
$N_x$ since $C_x(s)=N_x$ for small positive $s$. Only finitely
many tests matter. Indeed $\tau$ is trivial on a sufficiently deep
filtration subgroup and the jumps in a bounded interval are finite.
By \eqref{two-tests} the balance condition of \S\ref{intro:pairs}
amounts to balance of one, or equivalently every, constituent on
$N_x$ of the representation of the stabilizer.

\begin{thm}[Balancing at bounded level]\label{u:balance}
Suppose $\pi$ is a smooth complex representation of $G$ and
$\pi^{B_x(r)}\ne0$ for some $x\in X$ and some $r\ge0$. There exist
a point $z$ and a balanced positive type $\tau_z$ occurring in $\pi$
with $B_z(r)\subseteq\ker\tau_z$. The point $z$ can be taken from
a finite set determined by the building, the filtration and $r$.
\end{thm}

We shall examine the cuts in decreasing order, starting where
every germ survives. The first cut at which opposition fails
still has a convex family. This permits a change of point that
improves the occurrence. We then prove that the quantity being
improved attains its minimum.

\subsection{Propagation and rigidity}
Fix $\tau\in\Irr N$ with $N=N_x$ and a filtration subgroup
$B\subseteq N$ as above. We write $g\cdot\beta$ for transport,
so $(g\cdot\beta)(h)=\beta(g^{-1}hg)$. The restriction of $\tau$
to $B$ is a finite direct sum of isotypic subspaces. Indeed $\tau$
factors through a finite quotient of $N$ by compactness and
smoothness. The classes in this decomposition form one $N$-orbit
$\mathcal O_B$, since the sum over any orbit is $N$-stable. Thus
\[
 (f,a)\in\Sigma_B(\tau)
 \quad\Longleftrightarrow\quad
 \beta^{{}^f B_a}\ne0\ \text{for some }[\beta]\in\mathcal O_B .
\]
This follows by projecting a fixed vector onto the isotypic
subspaces, using $ {}^f B_a\subseteq B$. In particular the
stabilizer of $\mathcal O_B$ in $F_x$ preserves the whole family.

For a given $a$ abbreviate $B_{\pm a}$ to $B_\pm$ and write
$B_{\rm L}=B\cap M_a$, with the same conventions for other groups.
An irreducible representation $\beta$ of $B$ is \emph{neutral}
at $a$ if $E_\pm=\beta^{B_\pm}$ are both nonzero. We use invariant
Hermitian products on the finite-dimensional representations of
compact groups in the proof.

\begin{lem}\label{u:neutral}
For neutral $\beta$, orthogonal projection identifies $E_+$ and
$E_-$ as irreducible $B_{\rm L}$-modules. Their common isomorphism
class determines $\beta$. If both $a$ and $-a$ survive at $B$
for $\tau$ in the reference frame, there is a neutral constituent
$\beta$ of $\tau|_B$. For any such constituent,
\[
 \{[\gamma]\in\mathcal O_B:\gamma^{B_+}\ne0\}
       =(N_+N_{\rm L})\cdot[\beta].
\]
The stabilizer $J=\Stab_N[\beta]$ satisfies
$J=J_+J_{\rm L}J_-=J_-J_{\rm L}J_+$.
\end{lem}
\begin{proof}
Take nonzero $e\in E_+$ and $d\in E_-$. For $b_\pm\in B_\pm$
and $m\in B_{\rm L}$ we have
\[
 \langle\beta(b_-m b_+)e,d\rangle=\langle\beta(m)e,d\rangle .
\]
The right side is nonzero for some $m$, since $B=B_-B_{\rm L}B_+$
by Lemma~\ref{gauss} and the $B$-span of $e$ is all of $\beta$.
If $e$ annihilated $E_-$, so would its $B_{\rm L}$-span since
$E_-$ is stable under that group. The identity rules this out, and
likewise with the signs reversed. Thus the pairing of $E_+$ with
$E_-$ is perfect. For each nonzero
$e$ its $B_{\rm L}$-span has zero annihilator in $E_-$, so it
equals $E_+$. The same holds for $E_-$. The projections intertwine
$B_{\rm L}$ since it normalizes both signed groups. They are
isomorphisms by perfection. Every coefficient of the common
$B_{\rm L}$-module pulls back along $b_-m b_+\mapsto m$ to a
coefficient of $\beta$, by the same identity and perfection.
Uniqueness follows from orthogonality of coefficients of
inequivalent irreducible representations of $B$.

Choose $[\beta_1]\in\mathcal O_B$ with $B_+$-invariants and
$n\in N$ such that $n\cdot\beta_1$ has $B_-$-invariants. In the
decomposition $n=n_-n_0n_+$ with $n_0\in N_{\rm L}$, the factor
$n_+$ normalizes $B_+$ and $n_-n_0$ normalizes $B_-$. It follows
that $n_+\cdot\beta_1$ is neutral.

If $\beta$ is neutral and $g\in(F_x)_-$, the negative fixed space
of $g\cdot\beta$ is $E_-$ with unchanged $B_{\rm L}$-action.
Indeed $g$ normalizes $B_-$ and
$m^{-1}g^{-1}mg\in B\cap U_{-a}$ for $m\in B_{\rm L}$.
Consequently, if $g\cdot\beta$ also has $B_+$-invariants,
then $g$ fixes $[\beta]$ by uniqueness. This observation applies
with the two signs interchanged.

Now write $n=n_+n_0n_-$ in the other order. As $n_+n_0$ normalizes
$B_+$, the class of $n\cdot\beta$ has $B_+$-invariants exactly
when $n_-$ fixes $[\beta]$. The orbit formula follows.
If $n\in J$, then $n_+n_0\cdot\beta$ is equivalent to $\beta$.
Since $n_0\cdot\beta$ is neutral, we deduce from the observation
with signs interchanged that $n_+$ fixes $[n_0\cdot\beta]$.
Hence $n_0$ fixes $[\beta]$ and so does $n_+$. We have thus
proved the first factorization of $J$. The other follows by
interchanging signs.
\end{proof}

Write $[a]$ for the flat determined by $a$, so that
\[
       [a]=\bigcap_{\alpha\in\Phi_a}\ker\alpha\ \subseteq E .
\]
\begin{lem}[Neutrality on a flat and projection]\label{u:wall}
Let $\beta\in\Irr B$ be neutral at $a$.
\begin{enumerate}[label=\textnormal{(\roman*)}]
\item The representation $\beta$ is neutral at every $d\in[a]$.
\item Let $V$ be a finite-dimensional unitary $B$-module isotypic
for $\beta$. Take $v,w\in[a]$ and subspaces
\[
           Y\subseteq V^{B_v},\qquad Z\subseteq V^{B_w}
\]
stable under $B\cap M_v$ and $B\cap M_w$, respectively.
If $Y\ne0$, then $e_{B_w}Y\ne0$. Moreover, writing
$\langle BY\rangle$ for the $B$-span of $Y$, we have
\[
       Y\perp Z\quad\Longleftrightarrow\quad
       \langle BY\rangle\perp\langle BZ\rangle .
\]
\end{enumerate}
\end{lem}
\begin{proof}
(i) Restrict to $[a]$ the root hyperplanes that do not contain $[a]$.
The vector $a$ is in an open chamber of this arrangement. Suppose
we know neutrality in a chamber containing $d$ and let $t$ be
on an adjacent wall, away from the other distinct hyperplanes.
Neutrality at $t$ follows by passage to faces. The roots vanishing
at $t$ and nonzero on $[a]$ restrict to proportional forms, so the
next chamber has the signs of $t\star(-d)$. With
$D=B\cap M_t\cap U_{-d}$, we have by Lemma~\ref{gauss}
\[
 B_{-d}=B_{-t}D,\qquad B_{t\star(-d)}=B_tD .
\]
Project a nonzero $B_{-d}$-fixed vector from $\beta^{B_{-t}}$
to $\beta^{B_t}$. The projection is injective and $D$-equivariant
by Lemma~\ref{u:neutral}, so the image of the vector is a nonzero
fixed vector in the new chamber. We obtain the opposite sign by
replacing $t,d$ by $-t,-d$. The chambers are connected by such
crossings, as one sees by a generic segment between their interiors.
The assertion follows by passage to faces, including the zero
direction.

(ii) Put $E(v)=\beta^{B_v}$ and similarly for the other directions.
First we show that $E(v)$ and $E(w)$ are not orthogonal in $\beta$.
Take $d=v\star w\in[a]$ and $0\ne z\in E(d)\subseteq E(v)$
by (i). No root positive on $w$ vanishes on $d$. Thus, in the
factorization of $B_w$ by the signs of $d$ in Lemma~\ref{gauss},
the middle factor is trivial. Write $h=h_-h_+$ for $h\in B_w$,
with $h_\pm\in B_{\pm d}$. Since $h_+z=z$, we have
$e_{B_{-d}}\beta(h)z=e_{B_{-d}}z$. Averaging over $h$ we obtain
\[
             e_{B_{-d}}e_{B_w}z=e_{B_{-d}}z\ne0
\]
by Lemma~\ref{u:neutral} at $d$. In particular
$\langle z,e_{B_w}z\rangle=\|e_{B_w}z\|^2>0$.

Choose a unitary identification $V=\beta\otimes T$ with trivial
$B$-action on $T$. By Lemma~\ref{u:neutral}, $E(v)$ is irreducible
under $B\cap M_v$. Thus every submodule of $E(v)\otimes T$ for
this group has the form $E(v)\otimes T_Y$ by Schur's lemma and
complete reducibility. In particular
\[
 \begin{aligned}
 Y&=E(v)\otimes T_Y,&\quad \langle BY\rangle&=\beta\otimes T_Y,\\
 Z&=E(w)\otimes T_Z,&\quad \langle BZ\rangle&=\beta\otimes T_Z .
 \end{aligned}
\]
If $Y\ne0$, take $0\ne t\in T_Y$. Then $z\otimes t\in Y$ and
$e_{B_w}(z\otimes t)\ne0$.
Moreover, for $t\in T_Y$ and $t'\in T_Z$ we have
\[
 \langle z\otimes t,(e_{B_w}z)\otimes t'\rangle
       =\|e_{B_w}z\|^2\langle t,t'\rangle .
\]
Hence $Y\perp Z$ forces $T_Y\perp T_Z$, which is precisely
orthogonality of the two $B$-spans. The converse is immediate.
\end{proof}

\smallskip\noindent\emph{Rigidity of the surviving family.}
If $a,-a$ survive at $B$ for $\tau$, a neutral constituent $\beta$
exists by Lemma~\ref{u:neutral}, so all of $[a]$ survives.
Suppose also that $u\in(F_x)_a$ and $(u,-a)$ survives. Then
$u^{-1}\cdot\mathcal O_B$ contains a class with $B_-$-invariants.
As $u$ normalizes $N$, we may write this class as
$[n_-n_0n_+u^{-1}\cdot\beta]$. Removing $n_-n_0$ preserves
the existence of $B_-$-invariants. Since $n_+u^{-1}\in(F_x)_a$,
the remaining representation has the positive fixed space of
$\beta$ with its $B_{\rm L}$-action. By uniqueness it is equivalent
to $\beta$. The two $N$-orbits therefore meet and hence coincide.
Thus $u$ preserves $\Sigma_B(\tau)$. For $B=N$ we further have
$u\in\Stab_{K_x}[\tau]$ since $(F_x)_a=(K_x)_a$.

\begin{lem}[Common flat]\label{u:common}
Assume $\Sigma_B(\tau)$ is convex and has opposition. If $a,b$
survive in a common frame, one can change that frame by an element
of $F_x\cap P_a\cap P_b$ so that every direction in $[a\star b]$
survives there.
\end{lem}
\begin{proof}
Use the given frame as reference and set $c=a\star b$. By convexity
$c$ survives. By opposition and Lemma~\ref{frtransport}
there is $g\in(F_x)_c$ with $(g,-c)$ surviving. Since $g$ fixes
the germ of $c$, both signs survive in frame $g$. By the preceding
lemmas the entire flat $[c]$ survives in this frame, including
$\pm b$ since $\Phi_c=\Phi_a\cap\Phi_b$.

Use Lemma~\ref{gauss} to write $g=u t$ with
$u\in(F_x)_c\cap P_b$ and $t\in(F_x)_c\cap U_{-b}$.
As $U_c\subseteq P_a$, the element $u$ fixes the germs of
both $a$ and $b$. In frame $g$ the change $t^{-1}\in(F_x)_{-b}$
takes $b$ to a surviving germ, namely $(u,b)$ in the original
coordinates. By rigidity in frame $g$ with primary direction $-b$,
we deduce that the whole flat survives in frame $gt^{-1}=u$.
If $b=0$, one may simply take $u=g$.
\end{proof}

\subsection{Convexity at the next jump}
Let $B=B_x(s)\subseteq C=C_x(s)$ at a positive level $s$.
With $\tau\in\Irr N_x$ fixed we abbreviate $\Sigma_H(\tau)$
to $\Sigma_H$.

\begin{prop}\label{u:convex}
If $\Sigma_B$ is convex and has opposition, then $\Sigma_C$
is convex. In particular the first family that fails opposition
is still convex.
\end{prop}
\begin{proof}
Suppose $a,b$ survive at $C$ in one frame. Set $c=a\star b$.
Since $B\subseteq C$, both $a$ and $b$ survive at $B$.
By Lemma~\ref{u:common} we can change frame so that $[c]$
survives at $B$. The change is in $F_x\cap P_a\cap P_b$,
hence also in $P_c$ by the lexicographic order. It therefore
normalizes $C_a,C_b,C_c$. Writing $f$ for the frame change,
replace $\tau$ in the reference coordinates by
$n\mapsto\tau(fnf^{-1})$. The three fixed-vector tests for $C$
are unchanged, even though the class of $\tau$ may have changed.
We retain the notation $\tau$ for this representation.
Take a constituent $\beta$ of $\tau|_B$ neutral at $c$ and
therefore neutral throughout $[c]$. Let $J=\Stab_N[\beta]$ and
let $\rho$ be the representation of $J$ on $\tau[\beta]$, the full
isotypic subspace. This representation is irreducible since
the sum of the translates of a proper nonzero submodule
would be a proper nonzero $N$-submodule.

For $d\in[c]$ we have
\begin{equation}\label{u:block}
      \tau^{C_d}\ne0
       \quad\Longleftrightarrow\quad
      \rho^{J\cap C_d}\ne0.
\end{equation}
Indeed $B_d\subseteq C_d$ and the $B$-isotypic projections
commute with $B_d$. Thus a nonzero $C_d$-fixed vector has a
nonzero component at a $B$-type with $B_d$-invariants. By
Lemma~\ref{u:neutral}, a translate by $N\cap P_d$ has nonzero
component at $\beta$ and is still $C_d$-fixed. Projection
to $\tau[\beta]$ commutes with $J$. Conversely, starting with
a nonzero vector on the right, sum its translates over the
cosets $C_d/(J\cap C_d)$. The sum is $C_d$-fixed. Translates
from distinct cosets lie in distinct $B$-isotypic spaces by
the definition of $J$. Thus the original component survives
in the sum.

We now combine the two tests inside $\rho$. Put
\[
       H=J\cap C\cap M_a\cap U_b,\qquad
       Y=\rho^H\cap\rho^{B_b}.
\]
Since $B\subseteq J$ and $H,B_b\subseteq J\cap C_b$, we have
$Y\ne0$ by \eqref{u:block} for $b$. We shall keep the
$H$-invariance and replace the $B_b$-invariance by
$B_{-a}$-invariance.

First $Y$ is stable under $B\cap M_b$. In fact, for
$m\in B\cap M_b$ and $h\in H$ we have
\[
                  m^{-1}hmh^{-1}\in B\cap U_b=B_b
\]
by normality of $B$ in $N$ and of $U_b$ in $P_b$.
Thus $m^{-1}hm$ fixes $Y$ pointwise, and $m$ normalizes $B_b$.
Now $\rho|_B$ is $\beta$-isotypic, $\beta$ is neutral at $c$,
and $b,-a\in[c]$. By Lemma~\ref{u:wall}(ii) with $v=b$ and
$w=-a$ we have $e_{B_{-a}}Y\ne0$. Since $H\subseteq N\cap M_a$
normalizes $B_{-a}$, this average commutes with $H$. We can
therefore choose
\[
        0\ne y\in e_{B_{-a}}Y\subseteq \rho^H\cap\rho^{B_{-a}}.
\]

Let $P$ denote the probability average in $\rho$ over $J\cap C_a$.
It is nonzero by \eqref{u:block}. By irreducibility some
$J$-translate of $y$ has nonzero $P$-projection. In the
factorization of $J$ in the order positive, zero, negative
for $a$, the first two factors normalize $J\cap C_a$.
Writing such a translate as $\rho(u m l)y$ in that order, we get
$0\ne P\rho(u m l)y=\rho(u m)P\rho(l)y$. In particular
$P\rho(l)y\ne0$ with $l\in J\cap U_{-a}$. For $h\in H$ we have
\[
         l^{-1}hlh^{-1}\in [N,C]\cap U_{-a}\subseteq B_{-a}
\]
by \eqref{comm} and $h\in M_a$. Thus
$\rho(h)\rho(l)y=\rho(l)\rho(l^{-1}hlh^{-1})\rho(h)y=\rho(l)y$.
Since $H\subseteq J\cap M_a$ normalizes $J\cap C_a$, the
nonzero vector $P\rho(l)y$ is still $H$-fixed. Finally,
\[
                     J\cap C_c=(J\cap C_a)H .
\]
Indeed $\beta$ is neutral at $a\in[c]$, so $J$ factors for
$a$ by Lemma~\ref{u:neutral}. For an element of $J\cap C_c$
these factors agree by uniqueness with those in the
decomposition $C_c=C_a(C\cap M_a\cap U_b)$. We have thus
found a nonzero vector fixed by $J\cap C_c$.
The assertion follows from \eqref{u:block}.

At all sufficiently large levels $\tau$ is trivial and the
surviving family consists of all germs. It is convex and has
opposition. At each successive jump $s$ the family just before
the jump is the one for $B_x(s)=C_x(s+\epsilon)$ for sufficiently
small $\epsilon>0$. By the assertion just proved we can propagate
convexity through every jump up to and including the first
failure of opposition. This is a finite induction, since
$C_x(s)=N_x$ for all sufficiently small $s>0$.
\end{proof}

\subsection{Restriction to a pair of opposite germs}
Let $v,-v$ survive in one apartment at a cut at $x$ for which the surviving family is convex.
Put $Z=F_x\cap M_v$. In any frame $m\in Z$ both signs survive,
since $m$ normalizes their signed groups. Consequently
\begin{equation}\label{u:strip}
  (m,b)\text{ survives }
  \quad\Longleftrightarrow\quad (m,(\pm v)\star b)\text{ survives}.
\end{equation}
For the reverse implication add the opposite primary vector to
$\pm v+\epsilon b$ and rescale.

\begin{lem}\label{u:restrict}
Under these assumptions the family has opposition if and only
if for every surviving $(m,b)$ with $m\in Z$ there exists
$w\in Z\cap U_b$ with $(mw,-b)$ surviving.
\end{lem}
\begin{proof}
Suppose first that opposition holds. Apply it in the frame
$m$ to $c=v\star b$, which survives by \eqref{u:strip}.
An opposite has frame $mw'$ and velocity $-c$ with
$w'\in(F_x)_c$. By the factorization of Lemma~\ref{gauss}, write
\[
                 w'=w u,\qquad
          w\in Z\cap U_b,\quad u\in (F_x)_v .
\]
The velocity $v$ still survives in frame $mw'$ since $w'\in P_v$.
Refine $v$ by $-c$ to get the signs of $v\star(-b)$.
The last factor $u$ normalizes that signed group since
$U_v\subseteq U_{v\star(-b)}$ and the filtration group is
normal in $F_x$. Thus
$v\star(-b)$ survives in frame $mw$. Apply \eqref{u:strip}
in this frame.

For the converse, by Lemma~\ref{frtransport} an arbitrary surviving germ has
a presentation $(um,b)$ with $m\in Z$ and $u\in(F_x)_v$.
In this frame $v$ and $b$ survive, hence so does $v\star b$.
In $um=m(m^{-1}um)$ the last factor lies in $(F_x)_v$ and
normalizes the group of this refined sign. Thus $(m,b)$
survives by \eqref{u:strip}. Choose $w\in Z\cap U_b$ as in
the hypothesis. We must now compare the surviving opposite
$(mw,-b)$ with the original germ $(um,b)$.
Put $q=(mw)^{-1}u^{-1}(mw)$. This lies in $(F_x)_v$, so by
Lemma~\ref{gauss} we may write
\[
  q=q_+q_{\le},\qquad q_+\in(F_x)_v\cap U_b,\quad
                       q_{\le}\in(F_x)_v\cap P_{-b}.
\]
It follows that $mw=um(wq_+)q_{\le}$. The factor $q_{\le}$
preserves the negative germ and $wq_+\in(F_x)_b$ preserves
the positive germ. Thus in the frame $um(wq_+)$ the signs
$b,-b$ represent respectively the original germ $(um,b)$ and
the surviving germ $(mw,-b)$.
\end{proof}

\subsection{Transfer under a short move}
Call $y=x+v$ a short move when every strict comparison of an
affine level with zero at $x$ persists at $y$, as in
Lemma~\ref{short}. For $y=x+v$ short, suppose that $\tau_x,\tau_y$ are irreducible
representations of $N_x,N_y$ and that
\begin{equation}\label{u:match}
                    \Hom_{N_x}(\tau_x,\tau_y)\ne0.
\end{equation}
Write $\Sigma_x(s)=\Sigma_{C_x(s)}(\tau_x)$, and similarly
at $y$. Say that $s$ is preserved if every strict comparison of
an affine level at $x$ with $s$ persists at $y$. Equalities need
not persist. For a compact subgroup $P\subseteq N_x$ we have
\[
  \tau_x^P\ne0 \Longrightarrow \tau_y^P\ne0 .
\]
The converse holds if $(F_x)_v$ normalizes $P$. Indeed a
copy of $\tau_x$ in $\tau_y$ and its translates by $(F_x)_v$
span by irreducibility and $N_y=(F_x)_v N_x$, obtained by taking
inverses in \eqref{u:short}. The probability average over $P$
commutes with these translates if $P$ is normalized.

Here $Z=F_x\cap M_v=F_y\cap M_v$. In every common frame $m\in Z$
we obtain
\begin{align}
 (m,(-v)\star b)\in\Sigma_x(s)
   &\Longrightarrow (m,(-v)\star b)\in\Sigma_y(s),\label{u:forward}\\
 (m,v\star b)\in\Sigma_y(s)
   &\Longrightarrow (m,v\star b)\in\Sigma_x(s).\label{u:backward}
\end{align}
Indeed, write $D^\pm={}^m U_{(\pm v)\star b}$. Before conjugation,
$D^+$ uses roots of nonnegative $v$-slope and $D^-$ uses roots of
nonpositive $v$-slope. Since $m$ fixes both points, we have
\[
 C_y(s)\cap D^-\subseteq C_x(s)\cap D^-,
 \qquad C_x(s)\cap D^+\subseteq C_y(s)\cap D^+ .
\]
For the first inclusion use a fixed vector in the copy of
$\tau_x$ in $\tau_y$. For the second apply the converse above
to $P=C_x(s)\cap D^+$, which is normalized by $(F_x)_v$
since $m$ normalizes $U_v$ and $U_v\subseteq U_{v\star b}$.
If $s$ is preserved, the equality we need is
\begin{equation}\label{preservedpositive}
                 C_x(s)\cap U_v=C_y(s)\cap U_v .
\end{equation}
Indeed, on each positive-slope ray every level strictly below $s$
stays below it and every level at or above $s$ stays at or above it.
The common subgroup is normalized by $(F_x)_v$, so survival of $v$
is equivalent at $x$ and $y$. For $U_{-v}$ one only obtains the inclusion
from $y$ to $x$ in general. Equalities at $s$ on those rays can be lost.

\begin{prop}\label{u:transfer}
Assume \eqref{u:match}. Fix any $s>0$ at which both families
are convex. If $\pm v$ survive at $x$ and $v$ survives at $y$,
the families have identical tests in all common frames $m\in Z$.
In particular $\Sigma_x(s)$ has opposition if and only if
$\Sigma_y(s)$ does.
\end{prop}
\begin{proof}
By \eqref{u:forward} also $-v$ survives at $y$. Apply
\eqref{u:strip} on both sides of \eqref{u:forward} and
\eqref{u:backward}. The assertions for opposition now follow
by Lemma~\ref{u:restrict}, since the common groups
$Z\cap U_b$ are the same.
\end{proof}

No preservation of $s$ is needed here. In particular, the
comparison applies at a new level which has separated from
several others.

\subsection{Improving an occurrence}
In proving Theorem~\ref{u:balance} consider only pairs
$(x,\tau_x)$ occurring in $\pi$ for which $B_x(r)$ acts
trivially. At least one exists by compact semisimplicity.
Define
\[
 u_x=\max\bigl(\{0\}\cup\{0<s\le r:
       \Sigma_x(s)\text{ fails opposition}\}\bigr).
\]
For $0<s\le r$, if there is a jump in $[s,r]$ then $C_x(s)$
equals the weak group at the first such jump in increasing
order. Otherwise $C_x(s)=B_x(r)$ acts trivially. There are
only finitely many jumps in this range. Thus the maximum
exists, and a positive $u_x$ is an actual jump. All strictly
earlier families in the decreasing sequence have opposition.
By Proposition~\ref{u:convex} the families at $s>u_x$ are
convex, as is the family at $u_x$ when $u_x>0$.
Set
\[
            n_x(s)=[C_x(s):B_x(s)]\quad(s>0),
                 \qquad n_x(0)=1.
\]
These integers are intrinsic, regardless of the choice of
apartment.

\begin{prop}\label{u:improve}
If $u=u_x>0$, there is another such occurrence with
$u_y\le u$ and $n_y(u)<n_x(u)$.
\end{prop}
\begin{proof}
Choose an unopposed surviving germ at $u$. It has a surviving
opposite at $B_x(u)=C_x(u+\epsilon)$ for sufficiently
small $\epsilon>0$. In a common apartment denote these
germs by $\pm v$ with $v$ positive for our chosen direction.
We use this apartment as reference for the entire move. The two
tests at $B_x(u)$ and the positive test at $C_x(u)$ thus hold
in the same frame. The negative test at $C_x(u)$ fails.
Positive rescaling preserves these tests and the failure of
opposition, since the signs stay the same and we can rescale
the two members of any opposite pair together. Choose the
scale so that $y=x+v$ is a short move preserving $u$ and $r$.
This is possible by local finiteness of the affine levels.
By the root bounds we have
\[
 B_x(r)\subseteq B_y(r)\subseteq C_x(r),\qquad
 B_y(r)=B_x(r)(B_y(r)\cap U_v).
\]
Indeed the new factors arise only from equalities at $r$
with strictly positive slope. The factorization also follows
by taking the negative, Levi and positive factors in $B_y(r)$.
The nonpositive factors belong to $B_x(r)$ and $B_y(r)$
is contained in $C_x(r)\subseteq N_x$, since $r\ge u>0$.
In particular $B_y(r)\cap U_v\subseteq C_x(u)\cap U_v$.
A nonzero vector of $\tau_x$ fixed by $C_x(u)\cap U_v$
is thus fixed by $B_y(r)$.

Choose a copy of $\tau_x$ in $\pi$. Its $N_y$-span is finite
dimensional by compactness and smoothness. Decompose that
span into irreducible $N_y$-summands and take a projection
onto one of them, $\tau_y$, nonzero on the copy of $\tau_x$.
The restriction to $\tau_x$ is injective by $N_x$-equivariance.
Since $B_y(r)$ is normal in $N_y$, we deduce from the nonzero
image of the preceding vector that $B_y(r)$ acts trivially on $\tau_y$.
We have \eqref{u:match}. In particular $v$ survives at $y$
at $u$ by \eqref{preservedpositive} and the embedding of $\tau_x$.

If $s=u_y>u$, both signs survive at
$x$ at $s$ since $C_x(s)\subseteq B_x(u)$, and $v$ survives
at $y$ since $C_y(s)\subseteq C_y(u)$. At $s$ we are before
the first failure at $x$ and exactly at the first failure at
$y$. Both families are therefore convex. By
Proposition~\ref{u:transfer} we would have opposition at $y$,
a contradiction. We do not need preservation of $s$.

Finally
\[
 B_x(u)\subseteq B_y(u)\subseteq C_y(u)\subseteq C_x(u).
\]
The last containment is strict. Indeed
$C_y(u)\cap U_{-v}\subseteq B_x(u)\cap U_{-v}$
by strict decrease of all these root levels, whereas
$C_x(u)\cap U_{-v}$ is strictly larger since the negative
test changes at $u$. In particular the index comparison is strict even if some
candidate jumps are redundant. Explicitly,
\[
 n_x(u)=[C_x(u):C_y(u)]\, n_y(u)\,[B_y(u):B_x(u)]
           >n_y(u).
\]
\end{proof}

\subsection{Specialization and attainment of the minimum}
Conjugacy of maximal $k$-split tori moves every point into
$\mathcal A$. The translations by $X_*(\mathbf S)(\vp)$ have
full lattice image in $E$, since $X_*(\mathbf A)$ is a saturated
sublattice of $X_*(\mathbf S)$. A closed parallelepiped $Q$
for this lattice meets every $G$-orbit. Use the subdivision at
the end of \S\ref{directions} and refine it as follows. Take all
affine levels of \S\ref{norms} meeting $[0,r]$ anywhere on $Q$,
even just at its boundary, together with the constants $0,r$.
Cut by all equalities among these functions and include the
boundary faces of $Q$. The resulting subdivision is finite.

On a relatively open face $L$ of this subdivision, $F_y,N_y$
and $B_y(r)$ are constant. If $\ell$ is a candidate level with
$0<\ell(y)\le r$ on $L$, the pair
\[
           \bigl(C_y(\ell(y)), B_y(\ell(y))\bigr)
\]
is also constant. Indeed the comparison of every contributing
level with $\ell$ is fixed on $L$, including equality. We obtain
the same two subgroups by taking the ordered products for the
weak and strict cuts. In particular we may discard candidates
where the two groups agree, uniformly on $L$.

Fix an occurring representation of this common $N_y$, trivial
on the common $B_y(r)$. At corresponding jumps its tests agree
in every frame $f\in F_y$. By Lemma~\ref{frtransport}, the
opposites to $(f,b)$ at $y$ are precisely the germs represented by
$(fu,-b)$ with $u\in F_y\cap U_b$. This parameter set is constant
on $L$ as well. Hence the first failure, if any, occurs at the
same position in the ordered list of jumps throughout $L$.
Its level $u_y$ is the value of one affine function $u_L$ on
$L$, taken to be zero if there is no failure. We use the same
notation for its extension to $\overline L$.

\begin{lem}[Specialization of one occurrence]\label{u:specialize}
Fix one occurrence on the relatively open face $L$ as above,
and use its affine function $u_L$. For $x\in\overline L$ there is
an occurrence $(x,\tau_x)$
trivial on $B_x(r)$ for which $u_x\le u_L(x)$.
\end{lem}
\begin{proof}
The assertion is immediate for $x\in L$. Otherwise take $y\in L$
arbitrarily close to $x$ and put $v=y-x$. We can arrange
that this move is short and preserves $r$. In particular
$N_x\subseteq N_y$ and $B_x(r)\subseteq B_y(r)$. Hence every
constituent of $\tau_y|_{N_x}$ is an occurrence of the required
level. The assertion follows if $\delta:=u_L(x)=r$,
including the case $r=0$.

Suppose $\delta<r$. Choose one sample in every component of
$(\delta,r)$ after removing the values at $x$ of the finitely
many levels. Let $s_0$ be the smallest sample. Taking $y$
sufficiently close to $x$, we have $u_y<s_0$ and
$C_x(s)=C_y(s)$ at every sample $s$. Every $C_x(t)$
with $\delta<t\le r$ is represented by a sample, using the
interval immediately below $t$ in case of equality with a level.
In particular the sample need not equal $t$, and the argument
also covers a jump exactly at $r$. We choose one such $y$ for
the entire finite set of samples.

We show that both $v$ and $-v$ survive at $y$ at $s_0$.
They survive for $B_y(r)$ since $\tau_y$ is trivial there.
List the jumps of $y$ in $[s_0,r]$ as $t_1>\cdots>t_h$.
If there are none then $C_y(s_0)=B_y(r)$. Otherwise
\[
 B_y(t_1)=B_y(r),\qquad B_y(t_i)=C_y(t_{i-1})\ (2\le i\le h),
 \qquad C_y(s_0)=C_y(t_h).
\]
Thus it suffices to pass from the strict to the weak group at
each $t=t_i$. All candidate levels with value $t$ at $y$ agree
on $L$ and hence at $x$. More explicitly, for any two of these functions
$\ell_1,\ell_2$ with gradients $\alpha_1,\alpha_2$ we have
\[
 \alpha_1(v)=t-\ell_1(x)=t-\ell_2(x)=\alpha_2(v).
\]
Here the finite subdivision includes the constant functions as well.
Thus all candidate levels at this jump have the same slope on $v$.
If the common slope is positive, no root of negative
$v$-slope can contribute at $t$ at $y$, so
$C_y(t)\cap U_{-v}=B_y(t)\cap U_{-v}$. For a negative slope
we obtain the equality for $v$, and for slope zero we obtain both.
Hence at least one sign continues to survive. Since
$t>u_y$ there is opposition, and the opposite to either of
these tangent germs at $y$ is unique by the short move argument
following \eqref{u:short}.
Thus the other sign also survives in the same frame.
The assertion follows by descending through the jumps.

Choose $0\ne w\in\tau_y^{C_y(s_0)\cap U_{-v}}$. In the restriction
to $N_x$, choose an irreducible summand $\tau_x$ with projection
$P$ satisfying $Pw\ne0$. Since $C_y(s_0)=C_x(s_0)\subseteq N_x$,
$Pw$ is fixed by $C_x(s_0)\cap U_{-v}$. To see why the \emph{same}
$\tau_x$ has the positive test, put $H=C_x(s_0)\cap U_v$.
If $e_H\tau_x=0$ for the probability average $e_H$, then
\[
 e_H\tau_y=
 e_H\Span\{\tau_y(u)\tau_x:u\in (F_x)_v\}=0 .
\]
Indeed $N_y=(F_x)_vN_x$ and $(F_x)_v$ normalizes $H$.
This contradicts positive survival at $y$ since
$H=C_y(s_0)\cap U_v$. Thus one irreducible summand works for both
signs, possibly with different fixed vectors. We chose the projection
only for the negative test. By the argument with $e_H$, the positive
test holds in \emph{every} summand. No normality of $N_x$
in $N_y$ is needed. At each sample $s\ge s_0$ we have, for either sign,
\[
 C_y(s)\cap U_{\pm v}=C_x(s)\cap U_{\pm v}
                 \subseteq C_x(s_0)\cap U_{\pm v}.
\]
Thus both signs survive at both points at every sample with
this single choice of $\tau_x$.

If $u_x>\delta$, take a sample $s$ with $C_x(s)=C_x(u_x)$.
Then $\Sigma_x(s)=\Sigma_x(u_x)$ in all frames at $x$, so this
family is convex and fails opposition. At $y$ the family at $s$
is convex and has opposition since $s\ge s_0>u_y$.
The two signs survive at both points and
\eqref{u:match} holds by construction. Thus we obtain a
contradiction by Proposition~\ref{u:transfer}.
\end{proof}

\begin{proof}[Proof of Theorem~\ref{u:balance}]
For any occurrence under consideration, move its point by $G$
to the closed parallelepiped above. The corresponding affine
function $u_L$ attains its minimum on $\overline L$ at a vertex.
By Lemma~\ref{u:specialize} we obtain an occurrence at that
vertex with no larger value. There are finitely many vertices and only
finitely many possible jumps up to $r$ at each, so the global
minimum of $u_x$ is attained. Among \emph{all} occurrences
with that minimum, minimize the positive integer $n_x(u_x)$.
By Proposition~\ref{u:improve} we must then have $u_x=0$.
Returning to the vertices, we obtain the asserted finite set.
\end{proof}

\section{Intertwining at two points}\label{contact}
\subsection{Inertia groups at a point}
Fix $x\in X$ and $\tau\in\Irr N_x$. For a representation
$\sigma\in\Irr K_x$ containing $\tau$, or a representation
$\widetilde\sigma\in\Irr F_x$ containing $\tau$, we use the
corresponding line of the display below.
\begin{equation}\label{pair}
\begin{aligned}
 J_\tau&=\Stab_{K_x}[\tau],& L&=\sigma[\tau],&
 \sigma&\simeq\Ind_{J_\tau}^{K_x}L,\\
 \widetilde J_\tau&=\Stab_{F_x}[\tau],&
 \widetilde L&=\widetilde\sigma[\tau],&
 \widetilde\sigma&\simeq\Ind_{\widetilde J_\tau}^{F_x}\widetilde L .
\end{aligned}
\end{equation}
Both inertia groups contain $N_x$, and
$J_\tau=K_x\cap\widetilde J_\tau$. The inductions have finite
index. Indeed the translates of each indicated space are the
distinct isotypic summands, permuted transitively as in
\S\ref{fixers}. We obtain \eqref{pair} by summing these translates.
If either isotypic space had a proper nonzero submodule under
its inertia group, we would obtain a proper nonzero
subrepresentation by summing the translates of this submodule
over the same cosets. Thus $L$ and $\widetilde L$ are irreducible
under their respective groups.

\subsection{Comparison along a segment}

For distinct $x,y$ choose coordinates on one apartment containing both
points. In this common frame write $v=y-x$. The signs $+$ and $-$
refer to $v$ and $-v$ at \emph{both} points. Thus, for example,
$N_{z,\pm}=N_z\cap U_{\pm v}$ for $z=x,y$. A change of frame by
$h\in F_x\cap F_y$ replaces $U_{\pm v},M_v$ by their conjugates
under $h$. The subgroups $H_z$ specified below stay fixed when
we take their intersections with these conjugates. We do not
assume that $h$ stabilizes either $[\tau_x]$ or $[\tau_y]$.

At each point $z$ take a balanced positive type $\tau_z$ on $N_z$.
The choices of $(H_z,R_z)$ at the two points are independent
and satisfy
\[
 (H_z,R_z)\in\big\{(N_z,\tau_z),\ (J_{\tau_z},L_z),\
                    (\widetilde J_{\tau_z},\widetilde L_z)\big\}.
\]
Here the last two choices use the corresponding stabilizer
representations in \eqref{pair}. In all cases
$N_z\subseteq H_z\subseteq F_z$ and $R_z|_{N_z}$ is a direct
sum of copies of $\tau_z$. We say that a direction survives at
the final level at $z$ if it belongs to $\Sigma_{N_z}(\tau_z)$.

For the comparison we may use invariant Hermitian products.
If both groups are full inertia groups, then $\Gamma_G$ is
contained in $H_x\cap H_y\cap M_v$. If the characters on $\Gamma_G$
differ, the intertwining spaces vanish both on the group intersection
and on the Levi intersection. If the characters agree, twist both
representations by one character of $G$ killing the action of
$\Gamma_G$ as in
\S\ref{fixers}. If only one group is a full inertia group, the
intersection is compact, so a twist on that side alone is trivial
on the intersection. The twists leave all signed fixed spaces
unchanged. After twisting, the required inner products exist by
compactness of the relevant groups or their quotients by
$\Gamma_G$.

\begin{prop}[Intertwining at distinct points]\label{contactprop}
Suppose that $T$ is a nonzero element of
$\Hom_{H_x\cap H_y}(R_y,R_x)$. In every common frame the direction
$v$ survives at the final level at $x$ and
$-v$ at the final level at $y$. There is a common frame in which
both signs survive at both points and
\[
             0\ne T(R_y^{N_{y,+}})
                    \subseteq R_x^{H_x\cap U_v}.
\]
\end{prop}
\begin{proof}
Fix an arbitrary common frame. By the root bounds in
Lemma~\ref{segmentfix} we have
\begin{equation}\label{cross12}
 F_y\cap U_{-v}\subseteq N_x,\qquad
 F_x\cap U_v\subseteq N_y,\qquad
 C_x(s)\cap U_v\subseteq B_y(s)\cap U_v\quad(s>0).
\end{equation}
The same bounds hold with $(x,y,v)$ replaced by $(y,x,-v)$.

\smallskip\noindent\emph{Descent through the positive levels.}
Choose $S>0$ with $B_z(S)$ in the kernel of $\tau_z$ for both $z$.
All germs survive there. Run through the jumps of the two filtrations
in $(0,S]$ in decreasing order, treating a common jump once. At a cut
$s$ the groups just considered are $B_x(s),B_y(s)$, and the next
ones are $C_x(s),C_y(s)$. They coincide at an endpoint where $s$
is not a jump. We prove that survival of $v$ at $x$ and $-v$ at $y$
persists at each step.

Suppose these germs survive at the strict cut. Since $B_y(s)$ is a
weak group at a slightly larger depth, we can apply balance
at that depth. By Lemma~\ref{frtransport} we may then choose
$t\in F_y\cap U_{-v}$ such that
\[
          E=R_y^{{}^t(B_y(s)\cap U_v)}\ne0 .
\]
This choice of $t$ only specifies a subgroup of $N_y$. The resulting
space satisfies
\begin{equation}\label{span12}
              R_y=\Span\, R_y(N_y\cap U_{-v})E .
\end{equation}
In fact $E$ meets every irreducible $N_y$-summand nontrivially by
isotypy, so its $N_y$-span contains every summand. Conjugate the
decomposition of Lemma~\ref{gauss} by $t$. As $t$ normalizes
$N_y$ and $U_{-v}$, we obtain
\[
 N_y=(N_y\cap U_{-v})\,{}^t(N_y\cap M_v)\,{}^t(N_y\cap U_v).
\]
The two rightmost factors normalize $ {}^t(B_y(s)\cap U_v)$,
since $B_y(s)$ is normal in $F_y$ and $M_vU_v$ normalizes $U_v$.
Hence they preserve $E$, and \eqref{span12} follows. We do not
apply $R_y$ to $t$, which need not belong to $H_y$.

Now $N_y\cap U_{-v}\subseteq H_x\cap H_y$ by \eqref{cross12}.
By the intertwining property and \eqref{span12} we have $T(E)\ne0$.
Moreover $t\in N_x$ and
\[
  {}^t(C_x(s)\cap U_v)
       \subseteq N_x\cap{}^t(B_y(s)\cap U_v)
       \subseteq H_x\cap H_y .
\]
Consequently the leftmost group fixes $T(E)$. By applying
$R_x(t^{-1})$ to a nonzero vector in this image, we obtain a nonzero
vector fixed by $C_x(s)\cap U_v$, as needed for $\tau_x$.
The adjoint $T^*$ is a nonzero intertwiner in the reverse direction.
By the same argument applied to $T^*$ with the endpoints exchanged,
$-v$ survives for $\tau_y$ at $C_y(s)$. This completes the induction.
The first assertion follows since at the smallest positive depths
the weak groups are $N_x,N_y$.

\smallskip\noindent\emph{Simultaneous choice of opposites.}
At the final level choose $t\in F_y\cap U_{-v}$ as above with
$E=R_y^{{}^t N_{y,+}}\ne0$. At $x$ choose $u\in F_x\cap U_v$
with $R_x^{{}^u N_{x,-}}\ne0$. Both choices are possible by balance.
By \eqref{cross12}, $t\in N_x$ and $u\in N_y$, so both elements
fix the two points.

Change the frame by $tu$. At $x$, the element $u$ normalizes
$N_{x,+}$ and supplies the negative test, and conjugation by
$t\in N_x$ preserves both tests. At $y$, first use $t$ to
supply the positive test while preserving $N_{y,-}$. Both tests
persist here as well since $tu=(tut^{-1})t$ with $tut^{-1}\in N_y$.
Since $u$ normalizes $N_{y,+}$, the new positive fixed space at
$y$ is exactly $E$. By \eqref{span12} at this level we again
have $T(E)\ne0$. In the original coordinates the target subgroup is
\[
 H_x\cap{}^{tu}U_v={}^t(H_x\cap U_v)\subseteq{}^t N_{y,+}.
\]
The equality uses $t\in H_x$ and $u\in U_v$. The inclusion follows
from \eqref{cross12}. Thus this subgroup fixes $T(E)$, and the
image assertion follows for the given $T$.
\end{proof}

The calculation also applies to an intertwiner between
representations of point stabilizers. Take a nonzero
$T_0$ between $\sigma_y$ and $\sigma_x$ on $K_x\cap K_y$.
Choose isotypic projections $p_x,p_y$ in \eqref{pair} such that
$p_xT_0p_y\ne0$. For $h\in J_{\tau_x}\cap J_{\tau_y}$ one has
\[
  \sigma_x(h)p_xT_0p_y=p_x\sigma_x(h)T_0p_y
                    =p_xT_0p_y\sigma_y(h).
\]
Hence the restriction of $p_xT_0$ to $L_y$ is an intertwiner
as in Proposition~\ref{contactprop} whenever the pairs are
balanced. The assertion for full stabilizers follows from the
same calculation with the second line of \eqref{pair}. We use only
the equivariance of each projection under its own inertia group.

\section{Opposite averaging}\label{averaging}

Let $\tau$ be balanced at $x$ and put $N=N_x$. Until
\S\ref{leviformula}, write $(I,L)$ for either inertia group and its isotypic space
in \eqref{pair}. In the full case we temporarily twist the
representation as in \S\ref{fixers} so that it admits an invariant
Hermitian product. All averages are taken over compact subgroups
of $I$ and are unaffected by the twist.
Our aim is to prove that averaging over $I\cap U_{-b}$ is injective
on $L^{I\cap U_b}$ whenever both signs survive in the chosen frame.
We work with the subgroups themselves. Even if a change of
frame realizes the required relative position on the space of
germs, we may still need to correct it by an element of $N$.

For a finite reductive group, averaging between the invariants
of opposite unipotent radicals is an isomorphism by the theorem
of Howlett and Lehrer \cite[Theorem~2.4]{HL}. Indeed, for
opposite parabolics with radicals $U,V$ in a finite reductive
group $H$, take the regular module of their common Levi in
the intertwining map of \cite[Example~2.10]{CMO}. The resulting
isomorphism $\C[H]e_U\to\C[H]e_V$ is right multiplication
by $e_V$. Applying $\Hom_H(-,W)$ we obtain the isomorphism
$e_U:W^V\to W^U$. In our situation the two subgroups lie
in $I$, and we have no such reductive description. The proof
below works directly on the isotypic space $L$.

\subsection{Signed subgroups}
In frame $f\in F_x$ put
\[
 \begin{aligned}
 I_f(b)&= I\cap{}^f U_b,&
 I_f(a,b)&=I_f(b)\cap{}^f M_a,\\
 N_f(b)&=N\cap{}^f U_b,&
 E_f(b)&=\tau^{N_f(b)} .
 \end{aligned}
\]
We omit $f$ in the identity frame. To work in frame $f$, we
replace $I$ by $f^{-1}If$ and pull back all representations
by $h\mapsto fhf^{-1}$. This is legitimate since $F_x$
normalizes both $N$ and $K_x$. We never require an operator
on $L$ implementing $f$.

Call $b$ admissible in frame $f$ if $E_f(b)$ and $E_f(-b)$
are nonzero. By Lemma~\ref{u:wall} every velocity in the
flat $[b]$ is then admissible. We use the full arrangement of
relative roots on each flat and allow $b=0$.

\begin{lem}\label{op}
The following hold in a fixed frame.
\begin{enumerate}[label=\textnormal{(\alph*)}]
\item If $a,b$ are admissible then so is $a\star b$.
\item Let $a$ be admissible. If $u\in F_x\cap U_a$ and
$\tau^{u N(-a)u^{-1}}\ne0$, then $u\in I$.
If $lmu\in I$ with factors in $F_x$ belonging respectively
to $U_{-a},M_a,U_a$, then all three factors are in $I$.
\item For $a$ admissible the elements of $I(b)$ factor in
either order by the three signs of $a$, with factors still
in $I(b)$. In particular,
\begin{equation}\label{avglex}
 I(a\star b)=I(a,b) I(a),\qquad I(a,b)\text{ normalizes } I(a).
\end{equation}
For $a$ admissible one also has
\begin{equation}\label{segment}
 \left[\ \alpha(b)>0\ \Longrightarrow\
        \alpha(a)>0\ \text{or}\ \alpha(c)>0\quad(\alpha\in\Phi)\ \right]
 \ \Longrightarrow\quad I(b)\subseteq I(c)I(a).
\end{equation}
\end{enumerate}
\end{lem}
\begin{proof}
For (a) apply convexity at $N$ to $a,b$ and to $-a,-b$.
This convexity holds by Proposition~\ref{u:convex} and
balance at all preceding cuts.
For (b) the first assertion is the rigidity argument at $N$
following Lemma~\ref{u:wall}. In the second assertion transport the
negative test by $(lmu)^{-1}$. Since $l$ and $m$ normalize
$N(-a)$, we obtain the negative test conjugated by $u^{-1}$,
so $u\in I$. By transporting the positive test by $lmu$ we
similarly obtain $l\in I$, hence also $m\in I$.

For (c) use Lemma~\ref{gauss} inside $F_x\cap U_b$ and apply (b).
For \eqref{avglex} apply this factorization to $I(a\star b)$.
There are no negative $a$-factors. The zero and positive
$a$-parts belong to $I(a,b)$ and $I(a)$ respectively, and
$M_a$ normalizes $U_a$.
For \eqref{segment} write an element of $I(b)$ as $lmu$ in order
of negative, zero and positive $a$-sign. Every root factor occurring
in $lm$ has $\alpha(b)>0$ and $\alpha(a)\le0$, hence $\alpha(c)>0$.
Thus $lm\in I(c)$ and $u\in I(a)$.
\end{proof}

\subsection{Comparison inside the isotypic space}
For an admissible $b$ write $A=I(b)$ and $N_b^0=N\cap M_b$.
Write $\langle NY\rangle$ for the $N$-span of a subspace $Y$ of $L$.
The group $N_b^0$ normalizes $A$. For any $N_b^0$-stable
$Y\subseteq L^A$ we have
\begin{equation}\label{avg:saturation}
       Y=\langle NY\rangle^{N(b)} .
\end{equation}
Indeed, write $L|_N=\tau\otimes T$ with multiplicity space $T$.
Since $N(b)\subseteq A$, we have $Y\subseteq E(b)\otimes T$.
As in the proof of Lemma~\ref{u:wall}(ii) with $B=N$, we get
$Y=E(b)\otimes T_Y$ and $\langle NY\rangle=\tau\otimes T_Y$.
We use the orthogonality assertion of that lemma to compare two
such spaces.

\begin{lem}[Removing the correction in the isotypic space]\label{avg:correct}
Suppose $Y\subseteq L^A$ is $N^0_b$-stable and $g\in I$.
Assume that $k'\in F_x\cap M_b$, that $b,c$ are admissible
in frame $k'$, and that
\[
                     {}^{g k'}U_c=U_b .
\]
If $e_A gY=0$, then $e_A g\langle NY\rangle=0$.
\end{lem}
\begin{proof}
Put $Z=g^{-1}L^A$. In frame $k'$ we have
\[
     I_{k'}(b)=A,\qquad
     I_{k'}(c)=I\cap g^{-1}U_b g=g^{-1}Ag,\qquad
     Z=L^{I_{k'}(c)} .
\]
The first equality uses $k'\in M_b$ and the second uses $g\in I$.
In particular $Y\subseteq L^{N_{k'}(b)}$ and
$Z\subseteq L^{N_{k'}(c)}$. The first space $Y$ is stable under
$N\cap{}^{k'}M_b=N_b^0$ by assumption. The second space $Z$
is stable under $N\cap{}^{k'}M_c$ because this group lies in $I$
and normalizes $ {}^{k'}U_c$, hence also $I_{k'}(c)$.

By Lemma~\ref{op}(a), $b\star c$ is admissible in frame $k'$.
Both $b$ and $c$ belong to $[b\star c]$. We may therefore apply
Lemma~\ref{u:wall}(ii) in this frame with $B=N$. More precisely,
we pull back both $L|_N$ and $\tau$ by $n\mapsto k'n(k')^{-1}$.
The first is still isotypic for the second and the $N$-spans of
$Y,Z$ are unchanged, since $k'$ normalizes $N$.
Since $g$ is unitary and $e_A$ is the orthogonal projection
onto $L^A$, we obtain
\[
 \begin{aligned}
 e_A gY=0
   &\ \Longleftrightarrow\ Y\perp Z
      \ \Longleftrightarrow\ \langle NY\rangle\perp\langle NZ\rangle\\
   &\ \Longrightarrow\ \langle NY\rangle\perp g^{-1}L^A
      \ \Longleftrightarrow\ e_A g\langle NY\rangle=0 .
 \end{aligned}
\]
In particular $e_A n gY=0$ for every $n\in N$, since
$g^{-1}ng\in N$. No commutation of $e_A$ with $n$ is required.
\end{proof}

\subsection{Relative position at one wall}
For $b$ admissible in frame $f$ let $\cD_f(b)$ be the collection
of groups
\[
 D=I_{fk'}(b,d),\qquad k'\in F_x\cap M_b ,
\]
where $d$ is admissible in frame $fk'$ and satisfies
$\alpha(d)\ne0$ for some $\alpha\in\Phi_b$. If $c$ has the same ties as $b$, then
$M_c=M_b$ and $I_{fk'}(c)=I_f(c)$.
Indeed $k'$ belongs to $M_c$ and normalizes $U_c$ as well as
$U_{-c}$, whether or not it normalizes $I$. By
Lemma~\ref{u:wall} we have admissibility of $c$ in frame $f$,
hence also in frame $fk'$. Thus $\cD_f(c)=\cD_f(b)$, and each
$D$ normalizes $I_f(c)$ since $D\subseteq I\cap{}^f M_c$.

\begin{lem}[Relative position at one wall]\label{position}
Work in the identity frame. Let $a$ lie in the relative interior
of a wall of the chamber of $b$ in $[b]$, with $b$ admissible.
Thus $b$ refines $a$ and $[a]$ has codimension one in $[b]$.
Put $A=I(b)$ and $W=I(a,-b)$.
For $w\in W\smallsetminus N$ there exist $t\in A$,
$n\in N$, $k'\in F_x\cap M_b$ and a velocity $c$ such that
$b,c$ are admissible in frame $k'$ and, for $g=nwt\in I$,
\[
                    {}^{g k'}U_c=U_b .
\]
Moreover,
\[
       {}^g W\subseteq A \quad\text{or}\quad
       {}^g D\subseteq A\quad\text{for some }D\in\cD_1(b).
\]
\end{lem}
\begin{proof}
Write $\xi_b$ for the germ of $b$. Both $\xi_b$ and
$w^{-1}\xi_b$ survive because $w\in I$. Choose a common apartment
for these germs. By the apartment fixer property choose $p_0\in F_x$
carrying the original apartment to it and fixing a short segment of
$b$ pointwise. Write $c$ for the coordinate vector of the second germ
in this frame. Thus $p_0\xi_b=\xi_b$ and $wp_0\xi_c=\xi_b$.
By Proposition~\ref{u:convex} and balance, the family at $N$ is
convex and has opposition. Apply Lemma~\ref{u:common} in frame $p_0$
to $b,c$. Its right adjustment preserves both germs. We obtain a
frame $p$ with
\[
           p\xi_b=\xi_b,\qquad wp\xi_c=\xi_b,
\]
in which $b,c$ are both admissible, since both belong to $[b\star c]$
together with their negatives. Apply Lemma~\ref{frlift} to $p$ and
write
\[
           p=l t k',\qquad l\in N,\quad t\in F_x\cap U_b,
                          \quad k'\in F_x\cap M_b .
\]
From the negative test in frame $p$ we deduce the negative test
conjugated by $t$, since $l\in N$ and $k'$ normalizes $N(-b)$.
Thus $t\in A$ by Lemma~\ref{op}(b). Removing $lt\in I$
preserves the two admissibilities, now in frame $k'$.
Since $wp=(wlw^{-1})wtk'$ and $wlw^{-1}\in N$, we have
$wtk'\xi_c=wp\xi_c=\xi_b$. By Lemma~\ref{frtransport} we
can choose $n\in N$ such that $ {}^{nwtk'}U_c=U_b$.
Now $g=nwt\in I$, so
\[
       {}^g I_{k'}(c)={}^g I\cap{}^{gk'}U_c=I\cap U_b=A .
\]
The factor $n$ corrects the actual unipotent subgroup, which
is not determined by the germ alone. In particular the
calculation uses no assumption that $k'$ normalizes $I$.

If $c$ separates a tie of $b$, take $D=I_{k'}(b,c)$.
It lies in $\cD_1(b)$ and in $I_{k'}(c)$, so $ {}^g D\subseteq A$.

Otherwise $c\in[b]$, and we use the relative Weyl group.
Since $b$ refines $a$, we deduce from Lemma~\ref{frlift} that $p$
fixes the germ of $a$. So does $w$ since $w\in F_x\cap M_a$. Thus $wp$
takes the germs $a,c$ to $a,b$ respectively. Both the original
apartment and its image under $wp$ contain the resulting two short
segments. Identify them by an apartment change fixing both segments
pointwise (Lemma~\ref{common}). By composing this change with $wp$
we obtain a normalizer element fixing $x$. Its linear part $d$
belongs to the relative Weyl group and satisfies
\[
                         da=a,\qquad dc=b.
\]
The stabilizer of $a$ fixes $[a]$ pointwise, as it is generated by
reflections in the roots of $\Phi_a$. Hence $c,b$ have the same
orthogonal projection on $[a]$ and equal lengths. Since $c\in[b]$,
we may write
$b=b_0+b_1$, $c=b_0+c_1$ with $b_0$ their common projection onto
$[a]$. Both $b_1,c_1$ lie on the line $[b]\cap[a]^\perp$
and have the same nonzero length. Here we used the single-wall
hypothesis $\dim[b]-\dim[a]=1$. Thus either $c=b$ or
\[
                    c=2\operatorname{pr}_{[a]}(b)-b .
\]
In the first case $w$ would preserve the germ of $b$. From its
membership in $U_{-b}$ we would deduce $w\in N$ by Lemma~\ref{frlift}
and uniqueness of the big cell factors, a contradiction.
In the second case
$\alpha(c)=-\alpha(b)$ for every $\alpha\in\Phi_a$, so
$U_{-b}\cap M_a=U_c\cap M_a$. Since $c\in[b]$ we have
$k'\in M_b\subseteq M_c\cap M_a$, and $k'$ normalizes $U_c$.
Thus $W\subseteq I_{k'}(c)\cap M_a$ and $ {}^g W\subseteq A$.
\end{proof}

\subsection{Injectivity}

\begin{prop}[Averaging between chambers of a flat]\label{iso}
For admissible $b,c$ in frame $f$ with the same ties the map
\[
           e_{I_f(c)}\colon L^{I_f(b)}\longrightarrow L^{I_f(c)}
\]
is an isomorphism.
\end{prop}
\begin{proof}
We prove injectivity simultaneously for all frames, by
lexicographic induction on two nonnegative integers. The first
is the number $|\Phi_b|$ of roots vanishing at $b$.
The second is the number of distinct hyperplanes in the
restricted arrangement on $[b]=[c]$ separating the two chambers.
In this count we omit the roots vanishing on the whole
flat and count proportional nonzero restrictions only once.
Use coordinates in frame $f$ and put
\[
             A=I(b),\qquad C=I(c),\qquad
             Y=\ker(e_C|_{L^A}).
\]
Since $M_b=M_c$, the group $N^0_b$ is contained in $I$
and normalizes both $A$ and $C$. Its action preserves $L^A$
and commutes with $e_C$, so $Y$ is $N^0_b$-stable.
We use the whole kernel here to ensure that \eqref{avg:saturation}
and the stability hypothesis of Lemma~\ref{avg:correct} apply.
If there are no separating hyperplanes, $A=C$ and $Y=0$.
Assume henceforth that the chambers are distinct.

For every $D\in\cD_1(b)$ we have $e_D Y=0$. Indeed,
write $D=I_{k'}(b,d)$ as above. Since $k'$ preserves the
Levi $M_b=M_c$ and its two indicated radicals, both velocities remain
admissible in frame $k'$ and their groups are still $A,C$.
By Lemma~\ref{op}(a), $b\star d,c\star d$ are admissible
in this frame. Each of their tie sets is the intersection of
the original tie set with that of $d$, strictly smaller by
the definition of $\cD_1(b)$. Their groups are $DA,DC$ by
\eqref{avglex}. Thus for $y\in Y$ we have
\[
            e_D y\in L^{DA},\qquad
            e_{DC}e_D y=e_D e_C y=0,
\]
because $D$ normalizes $A$ and $C$. Apply the induction
hypothesis in frame $k'$ to the map from $L^{DA}$ to $L^{DC}$.
The number of separating hyperplanes for this new pair is
irrelevant because its first induction parameter is smaller.
We conclude $e_Dy=0$. If there are no such $D$, this step
imposes no condition.

Move $b,c$ slightly within their chambers in $[b]$ so the
segment between them avoids the intersections of any two
distinct hyperplanes of the restricted arrangement. These
intersections have codimension at least two. This preserves the
orders, ties, groups and the collection $\cD_1(b)$. If the
flat is a line, the sole crossing is at zero. Let $a$ be the
first crossing and
$b'$ a point immediately beyond it. Both lie in $[b]$ and
are admissible by Lemma~\ref{u:wall}. Put $B=I(b')$.
Every root positive at $b'$ is positive at $b$ or
at $c$ by linearity along the segment. Hence
$B\subseteq CA$ by \eqref{segment}.
For $h\in B$, write $h=h_C h_A$ with $h_C\in C$, $h_A\in A$.
For $y\in Y$ we have $e_C h y=e_C y=0$, so $e_C e_B y=0$
by averaging. We have $\Phi_{b'}=\Phi_b=\Phi_c$. Since a segment crosses
each separating hyperplane exactly once, the pair $b',c$ has
one fewer separating hyperplane. By the second induction
$e_C$ is injective on $L^B$, whence $e_B Y=0$.

Set $W=I(a,-b)$ as in Lemma~\ref{position}.
The root signs on the two sides are those of $a\star b$ and
$a\star(-b)$, respectively. Thus $I(a)\subseteq A$, $B=W I(a)$
and $W$ normalizes $I(a)$. Consequently
$e_B y=e_W e_{I(a)}y=e_W y=0$ for $y\in Y$.
For any $w\in W\smallsetminus N$
choose $g=nwt$ as in Lemma~\ref{position}. Write $Q=W$ or
$Q=D\in\cD_1(b)$ according to the conclusion of the lemma.
In either case $ {}^g Q\subseteq A$ and $e_QY=0$, whence
\[
                    e_A gY=e_A g e_QY=0 .
\]
For clarity, denote by $c_w$ the velocity from Lemma~\ref{position}.
It can differ from the endpoint $c$ of the segment. Both $b,c_w$
are admissible in frame $k'$ and $ {}^{gk'}U_{c_w}=U_b$. By
Lemma~\ref{avg:correct} we have $e_Ag\langle NY\rangle=0$.
Since $t$ fixes $Y$ pointwise and $g$ normalizes $N$, we obtain
for every $y\in Y$
\[
         e_A w y=e_A n^{-1}g y
                =e_A g(g^{-1}n^{-1}g)y=0 .
\]
This removes the correction for each $w\in W\smallsetminus N$.

Only the open subgroup $W\cap N$ can therefore contribute to
the following integral, with probability measure on $W$.
For any $y\in Y$,
\[
 \begin{aligned}
  0&=\langle e_A e_W y,y\rangle
    =\int_W \langle e_A w y,y\rangle\,dw\\
   &=[W:W\cap N]^{-1}\|e_{W\cap N}y\|^2 .
 \end{aligned}
\]
Here $e_Ay=y$. As $W\cap N\subseteq N(-b)$, we have
$e_{N(-b)}e_{W\cap N}=e_{N(-b)}$, so $e_{N(-b)}y=0$.
But $y$ is $N(b)$-fixed. By Lemma~\ref{u:neutral} applied to each
copy of $\tau$ we obtain $y=0$. Indeed,
$\left.e_{N(-b)}\right|_{L^{N(b)}}$ is the tensor product of
the injective opposite projection on $E(b)$ with $\id_T$.
The induction is complete.
Surjectivity follows by interchanging $b,c$ and using finite dimensionality.
\end{proof}

\begin{cor}\label{aver}
If both signs of $b$ survive in frame $f$ at $N$, then
averaging over $I_f(-b)$ is injective on $L^{I_f(b)}$.
\end{cor}
\begin{proof}
Apply Proposition~\ref{iso} to $b,-b$.
\end{proof}

\subsection{An exact intertwining formula}\label{leviformula}
Return to distinct points $x,y$ and any choice of $(H_z,R_z)$
at each end as in \S\ref{contact}. Call a common frame \emph{adapted}
if both signs of $v=y-x$ survive at the final level at both ends.
Set
\[
 D=H_x\cap H_y,\quad D_0=D\cap M_v,\qquad
 D_-=H_y\cap U_{-v},\quad D_+=H_x\cap U_v .
\]

\begin{thm}[Intertwining and Levi fixed spaces]\label{levihom}
If there is no adapted frame then $\Hom_D(R_y,R_x)=0$.
In any adapted frame one has an isomorphism
\begin{equation}\label{levidim}
 \Hom_D(R_y,R_x)\simeq
             \Hom_{D_0}\bigl(R_y^{D_-},R_x^{D_+}\bigr).
\end{equation}
For two positive types, i.e.\ $H_x=N_x$ and $H_y=N_y$,
we have $D_0=N_x\cap M_v=N_y\cap M_v$ in every common frame.
For these types in an adapted frame, the two modules on the
right are nonzero and irreducible, and the dimension in
\eqref{levidim} is one if they are isomorphic and zero otherwise.
\end{thm}
\begin{proof}
If no adapted frame exists, the assertion follows from
Proposition~\ref{contactprop}. Fix an adapted frame. In the case of two full
inertia groups with different characters on $\Gamma_G$, both
sides of \eqref{levidim} vanish since $\Gamma_G\subseteq D_0$.
In all other cases use the invariant products of \S\ref{contact}. By \eqref{cross12} we have
\[
 N_{y,-}\subseteq D_-\subseteq N_{x,-},\qquad
 N_{x,+}\subseteq D_+\subseteq N_{y,+}.
\]
Thus $D_-,D_+\subseteq D$ and, more precisely,
$D\cap U_{\pm v}=D_\pm$. Every element of $D$ fixes the segment
from $x$ to $y$. By Lemma~\ref{segmentfix} we can therefore factor
each such element uniquely by the two signs and the Levi in
the common fixer. At $z=x,y$ all
three factors belong to $H_z$, by Lemma~\ref{op}(b) for either inertia group
and by uniqueness in Lemma~\ref{gauss} for $N_z$. We obtain
\[
                             D=D_-D_0D_+ .
\]
As $D_0$ lies in $M_v$ and in each $H_z$, it normalizes $D_\pm$
and $N_{z,\pm}$.

Write $E_z^\pm=R_z^{N_{z,\pm}}$. By Lemma~\ref{u:neutral} applied
to every copy of $\tau_z$, we may identify $E_z^+$ with $E_z^-$
by projection. Moreover
\[
       R_y=\Span\, R_y(D_-)E_y^+,\qquad
       R_x=\Span\, R_x(D_+)E_x^- .
\]
Indeed, by \eqref{span12} with $t=1$ at the final level, the
first identity holds even for the smaller subgroup $N_{y,-}$.
The second follows by reversing the endpoints. Let $p_-$ denote
the projection in $R_y$ onto $R_y^{D_-}$.
Since $N_{y,-}\subseteq D_-$, we have $p_-=p_-e_{N_{y,-}}$
and $R_y^{D_-}\subseteq E_y^-$. Thus
\[
 p_-(E_y^+)=p_-e_{N_{y,-}}(E_y^+)
            =p_-(E_y^-)=R_y^{D_-}.
\]
The middle equality uses opposite projection on the positive
type. It does not require $D_-$ to preserve $E_y^+$.

Let $A\in\Hom_D(R_y,R_x)$. Since $D_+\subseteq N_{y,+}$,
we have $AE_y^+\subseteq R_x^{D_+}\subseteq E_x^+$. For $e\in E_y^+$
with $p_-e=0$ we have, since $D_-\subseteq N_{x,-}$,
\[
           e_{N_{x,-}}Ae=e_{N_{x,-}}e_{D_-}Ae
                         =e_{N_{x,-}}Ap_-e=0 .
\]
Projection is injective on $E_x^+$, so $Ae=0$. There is therefore
a unique map $T\colon R_y^{D_-}\to R_x^{D_+}$ with
\[
                        Ae=Tp_-e\qquad(e\in E_y^+).
\]
It intertwines $D_0$ because $E_y^+$ is stable under $D_0$ and $p_-$
commutes with this group. The injectivity of $A\mapsto T$
follows from the first spanning identity.

Conversely, let $T$ belong to the right side of \eqref{levidim}.
By the first spanning identity we can prescribe the inverse by
\[
 A\Bigl(\sum_i R_y(h_i)e_i\Bigr)=\sum_i R_x(h_i)Tp_-e_i
                \qquad(h_i\in D,\ e_i\in E_y^+).
\]
To check independence of the expression on the left, test the
right side against $R_x(d)\xi$ with $d\in D$, $\xi\in E_x^-$.
For each summand write $d^{-1}h_i=lmu$ with $l\in D_-$,
$m\in D_0$ and $u\in D_+$. The element $u$ fixes $e_i$ and
$Tp_-e_i$, while $l$ fixes $\xi$ since $D_-\subseteq N_{x,-}$.
Using $p_-R_y(l)=p_-$ and $D_0$-equivariance, we have
\[
 \begin{aligned}
 \langle R_x(h_i)Tp_-e_i,R_x(d)\xi\rangle
   &=\langle R_x(m)Tp_-e_i,\xi\rangle\\
   &=\langle T p_- R_y(d^{-1}h_i)e_i,\xi\rangle .
 \end{aligned}
\]
If $\sum_i R_y(h_i)e_i=0$, the sum of these coefficients is
zero for every $d,\xi$. By the second spanning identity the
proposed image is zero. Hence $A$ is well defined and linear.
Replacing every $h_i$ by $h h_i$ proves $D$-equivariance.
Taking $h_i=1$ for a single summand recovers $Ae=Tp_-e$ on
$E_y^+$. Since $p_-(E_y^+)=R_y^{D_-}$, this is the inverse
of the map already constructed.

For two positive types the root levels in the Levi have zero slope
along $v$ and the centralizer factor is constant. Thus the intersections
of $N_x,N_y$ with $M_v$ coincide. The dimension statement follows
from Lemma~\ref{u:neutral} and Schur's lemma.
\end{proof}

\begin{cor}\label{positivehom}
For balanced positive types at distinct points $x,y$ and
$v=y-x$, the formula
\[
 \Hom_{N_x\cap N_y}(\tau_y,\tau_x)
  \simeq\Hom_{N_x\cap M_v}
          \bigl(\tau_y^{N_{y,-}},\tau_x^{N_{x,+}}\bigr)
\]
holds in every common frame.
\end{cor}
\begin{proof}
If either fixed space vanishes, both sides vanish by
Proposition~\ref{contactprop}. Otherwise, by choosing opposites
simultaneously as in the proof of that proposition, we obtain
an adapted frame $tu$, where $t\in F_y\cap U_{-v}$ and
$u\in F_x\cap U_v$. Apply Theorem~\ref{levihom} there and pull
the Levi action back by $tu$.

At $x$, conjugation by $t\in N_x$ is implemented by $\tau_x(t)$.
The element $u$ normalizes $N_{x,+}$ and for $m\in N_x\cap M_v$
we have $umu^{-1}m^{-1}\in N_{x,+}$, by normality of $N_x$ in
$F_x$ and of $U_v$ in $P_v$. Thus $u$ leaves the Levi action on
the positive fixed space unchanged. At $y$ write $tu=(tut^{-1})t$
with $tut^{-1}\in N_y$. By the same argument for $t$ and $N_{y,-}$
we recover the original Levi action on the negative fixed space.
The formula in the initial frame follows.
\end{proof}

\begin{cor}[Translation in a rational direction]\label{long}
Let $(I,L)$ denote either inertia group and its space as in
\eqref{pair}, with $\tau$ balanced at $x$.
Let $v\ne0$ be a rational vector in an apartment through $x$ such that
both $v$ and $-v$ survive for $\tau$ at $N_x$. Suppose $m$ is a positive
integer and $\lambda\in X_*(\mathbf S)$ has image $mv$ in $E$. Put
$s_m=\lambda(\vp)$, so that $s_mx=x-mv$. There exists
\[
 A_m\in\Hom_{I\cap{}^{s_m}I}({}^{s_m}L,L)
 \quad\text{such that}\quad
 \im A_m\supseteq L^{I_-},
 \qquad I_\pm=I\cap U_{\pm v}.
\]
\end{cor}
\begin{proof}
The Levi $M_v$ is
$Z_{\mathbf G}(\lambda)(k)$. Indeed the centralizer contains
$Z_{\mathbf G}(\mathbf S)$ and the roots of the centralizer are
exactly those satisfying
$\langle\alpha,\lambda\rangle=m\alpha(v)=0$. Thus $s_m$ centralizes
$M_v$ and normalizes both $U_v$ and $U_{-v}$.

At $y=s_mx$ take the transport of the data at $x$ by $s_m$.
The given apartment is adapted since both signs survive and translation
preserves the root signs. For the ordered pair $(x,y)$ the positive
direction is $-mv$. Consequently the right hand side of
\eqref{levidim} identifies with
\[
 \Hom_{I\cap M_v}\bigl(L^{I_+},L^{I_-}\bigr).
\]
Here the Levi intersection at the two points is the same since
$s_m$ centralizes $M_v$. By Proposition~\ref{iso}, averaging
over $I_-$ is an isomorphism between the displayed fixed spaces.
It is equivariant for $I\cap M_v$, which normalizes the two groups
of averaging.

Take the inverse image of this isomorphism under \eqref{levidim}.
In the notation of the proof of Theorem~\ref{levihom}, the restriction
of this intertwiner to $E_y^+$ is the composite of the surjection
$p_-\colon E_y^+\to L^{I_+}$ and the given isomorphism.
Its image therefore contains the entire space $L^{I_-}$.
In particular the intertwiner is nonzero if $L^{I_+}\ne0$.
\end{proof}

\section{Relative apartments and neutral lifts}\label{apartment}
Let $M$ be the group of points of a proper $k$-Levi $\mathbf M$.
Write $\mathbf A_M$ for its maximal split central torus. Choose
$\mathbf S\subset\mathbf M$ maximal $k$-split. It is also maximal
in $\mathbf G$. With $X_*(\mathbf T)_\R=X_*(\mathbf T)\otimes_\Z\R$,
we use the vector spaces
\[
  \aM=X_*(\mathbf A_M)_\R/X_*(\mathbf A)_\R\subset E,\qquad
  E_M=E/\aM .
\]
Here and below the notation for $E$ is that of \S\ref{norms}.
The nonzero restrictions to $\aM$ of the roots of $\mathbf S$
define a finite hyperplane arrangement. A regular $v\in\aM$ avoids
all these hyperplanes. Since $Z_{\mathbf G}(\mathbf A_M)=\mathbf M$,
we have $M_v=M$. Write $U(v)=U_v$. The parabolics with Levi $M$
are the $P(v)=M U(v)$ for the chambers of this arrangement.
Indeed a rational parabolic with specified rational Levi is defined
by a cocharacter in the split center of the Levi, strictly positive
on its radical. Conversely one can choose an integral representative
of any chamber after positive rescaling. This is the usual description
by simple relative roots. For arbitrary $v$ put
$S(v)=S\cap U_v$ and $S[v]=S\cap M_v$ for a subgroup $S$.
For regular $v$ put $S_M=S\cap M$.

\subsection{Fixers and depths on the relative apartment}
Choose a natural $M$-equivariant embedding of enlarged buildings
as in \cite[\S2.1.1]{AD}. On the apartments of $\mathbf S$ its
linear part is the identity on $X_*(\mathbf S)_\R$. Indeed, by
equivariance it respects all translations by elements of
$X_*(\mathbf S)(\vp)$, and their vectors span this space.
The image in $X$ of the
fiber over a point $\bar x$ of the reduced $M$-apartment is
an affine space
\[
                   \mathcal L=x+\aM .
\]
Superscripts on groups at points specify the ambient group.
For all $y\in\mathcal L$ one has
\begin{equation}\label{levicut}
 \begin{aligned}
 K_y^G\cap M&=K_{\bar x}^M,&
 N_y^G\cap M&=N_{\bar x}^M=:N_M,\\
 C_y^G(s)\cap M&=C_{\bar x}^M(s),&
 B_y^G(s)\cap M&=B_{\bar x}^M(s).
 \end{aligned}
\end{equation}
For the first identity choose an enlarged lift $\tilde y$ from
the $M$-apartment over $\bar x$. An element of $M$ fixes its
image in the enlarged $G$-building precisely when it fixes
$\tilde y$, by equivariance and injectivity. Thus we have
$K_y^G\cap M=K_{\bar x}^M$, even though the two reduced fixers
need not satisfy the analogous equality. For the other identities
we use compatibility with a rational Levi, as in
\cite[\S4.3, p.~107]{MP} and
\cite[\S2.1.1 and Proposition~2.2.1(c)]{AD}. Concretely, in the
ordered products of \S\ref{norms} over the maximal unramified
extension, use a common maximal split torus containing $\mathbf S$
and its torus centralizer. The roots in $M$ have the same root
groups and affine valuations for a compatible embedding. The same torus cut is used on both sides. Indeed the
centralizer of the maximal $K$-split torus in $\mathbf G$ already
lies in $\mathbf M$, and the parahoric of this torus is intrinsic
\cite[\S2.1.2 and Proposition~2.2.1(c)]{AD}. The valuation
on its splitting field is normalized on $k$ on both sides. Order the factors by sign
on $v$. The middle block is the Levi filtration. By uniqueness
in the big cell it coincides with the intersection. We obtain the
weak identity by taking fixed points and the strict identity by
taking unions. Translation in $\aM$ has slope zero on the entire middle
block. This argument uses no splitting-field descent for a wildly
ramified torus.

For later use put $Z=F_y^G\cap M$. One has
\begin{equation}\label{leviframes}
 K_{\bar x}^M\subseteq Z\subseteq F_{\bar x}^M,\qquad
 Z\cap U_b=F_{\bar x}^M\cap M\cap U_b
                     \quad (b\in E).
\end{equation}
Indeed, for $m\in Z$, $m\tilde y$ and $\tilde y$ differ in
the enlarged $G$-building by a vector of $X_*(\mathbf A)_\R$.
The compatible embedding is affine in these directions and
$X_*(\mathbf A)_\R\subset X_*(\mathbf A_M)_\R$. Thus the two
points have the same reduced $M$-image, so $m\in F_{\bar x}^M$.
Conversely an element of $F_{\bar x}^M$ in the unipotent radical
$M\cap U_b$ has zero $M$-translation and belongs to $K_{\bar x}^M$.

It is enough to use frames in $K_{\bar x}^M$
to test all germs and their opposites in $M$. To see this,
factor an element of $F_{\bar x}^M$ by the pointwise fixer formula
used in Lemma~\ref{segmentfix}, now for a singleton in $M$.
The two unipotent factors are in $K_{\bar x}^M$ and the remaining
normalizer preserves the reference apartment and fixes $\bar x$.
It can be absorbed into the coordinate vector by its linear action.
Every vector of $E_M$ lifts to $b\in E$ and $M\cap U_b$ depends
only on its image in $E_M$. This explains the use of $Z$ without
identifying the two full reduced fixers.

\subsection{Compact groups and averaging}
Fix any compact group $N_M\subseteq J_M^0\subseteq K_{\bar x}^M$
and put $S_y=N_y J_M^0$. This includes $S_y=N_y$. Then $S_y$ is
compact open, $S_y\cap M=J_M^0$, and for every $u\in\aM$, including
a face,
\begin{equation}\label{Sdecomp}
 S_y=S_y(-u)S_y[u]S_y(u),\qquad S_y(\pm u)=N_y(\pm u).
\end{equation}
Indeed $J_M^0$ is in $M_u$ and normalizes $N_y$ and its signed
factors. Use Lemma~\ref{gauss} and uniqueness in the big cell.
Either order of the signs is allowed.

We recall the two-average construction of parahoric induction
\cite{Dat,CMO}. Let a profinite group $S$ have unique products
$S=S_-S_0S_+=S_+S_0S_-$ with closed factors, where $S_0$
normalizes both signs. Call $\delta\in\Irr S$ neutral when
$\delta^{S_+}$ and $\delta^{S_-}$ are both nonzero.

\begin{lem}\label{neutral}
For each $\xi\in\Irr S_0$ there is a unique neutral
$\delta\in\Irr S$ up to isomorphism with
$\delta^{S_+}\simeq\xi$. Opposite averaging identifies the two
fixed spaces as irreducible $S_0$-modules. In every smooth
$S$-module $Y$ we have
\begin{equation}\label{one}
            e_{S_+}e_{S_-}Y[\xi]=(Y[\delta])^{S_+}.
\end{equation}
\end{lem}
\begin{proof}
For irreducibility, the assertion on averaging and uniqueness
we use the first assertion of Lemma~\ref{u:neutral}. Its proof by
matrix coefficients uses only the factorization of $S$ and
normalization by $S_0$.

For existence, extend a nonzero matrix coefficient $c$ of $\xi$
to $S$ by the rule $c(s_-ms_+)=c(m)$. The product map is a
homeomorphism by compactness. The extension is locally constant
and therefore factors through a finite quotient. Decompose it
into irreducible coefficient spaces in that quotient. The
projections commute with both regular actions. In particular
each component is left $S_-$-invariant and right $S_+$-invariant.
By writing each component as a sum of coefficients and averaging
on both sides, we obtain a sum of terms of the form
\[
  \langle\delta(s)e_{S_+}v,e_{S_-}w\rangle .
\]
Thus every nonzero component belongs to a neutral representation.
For $s\in S_0$ we can further project the second vector onto
$\delta^{S_+}$ without changing the pairing, so this restriction
is a sum of coefficients of the irreducible $S_0$-module
$\delta^{S_+}$. Their sum recovers the original nonzero coefficient
$c$ on $S_0$. By orthogonality on $S_0$, at least one such
module is isomorphic to $\xi$. This calculation needs no
factorization of Haar measure in the three coordinates.
Finally, on an irreducible summand of $Y$ the product of the
averages vanishes unless both signs occur. On a neutral summand
both projections commute with $S_0$ and the map between fixed
spaces is onto. Hence \eqref{one} follows by direct sum.
\end{proof}

\begin{prop}[Independence of the chamber]\label{gallery}
Let $y\in\mathcal L$ and $S=S_y$ as in \S\ref{apartment}, allowing
$S=N_y$. For $\xi\in\Irr(S\cap M)$ the neutral lift $\delta$ to
$S$ is independent of the regular relative velocity $v$. In
particular, $\delta^{S(v)}\simeq\xi$ for every such $v$.
\end{prop}
\begin{proof}
We apply the wall argument of Lemma~\ref{u:wall}, keeping track
of the $S\cap M$-action. The factorizations of \S\ref{apartment}
hold at the faces as well as in the chambers. For adjacent
chambers with velocities $v,v'$ take $u$ in their common open
face of codimension one and put $R=S[u]$, $D'=R\cap U(-v)$.
The factorizations used in that lemma read
$S(-v)=S(-u)D'$ and $S(v')=S(u)D'$. Indeed the restricted
roots that change sign are exactly those vanishing on the open
face, and each occurs with the opposite sign in the adjacent
chamber. The lift at $v$ is
neutral at $u$ by inclusion. By Lemma~\ref{neutral} the
$R$-isomorphism $\delta^{S(-u)}\simeq\delta^{S(u)}$ restricts
on $D'$-invariants to an $S\cap M$-isomorphism
$\delta^{S(-v)}\simeq\delta^{S(v')}$. By reversing both signs
we deduce neutrality at $v'$. The assertion follows by uniqueness
and connectedness of the chamber graph in $\aM$.
\end{proof}

\subsection{Balance in a Levi and its neutral lift}
\begin{prop}\label{balance}
At any $y\in\mathcal L$, let $\tau\in\Irr N_y$ be the neutral
lift of $\xi\in\Irr N_M$. Then $\tau$ is balanced at $y$ in $G$
if and only if $\xi$ is balanced at $\bar x$ in $M$.
\end{prop}
\begin{proof}
Fix a regular relative $v$, $N=N_y$, $C=C_y(s)$ for $s>0$,
$N_\pm=N(\pm v)$, $C_+=C(v)$, and $Z=F_y^G\cap M$.
For $m\in Z$ and $b\in E$ put $D=C\cap M\cap{}^m U_b$.
We first prove the exact equivalence
\begin{equation}\label{exact_test}
 \tau^{C\cap{}^m U_{v\star b}}\ne0
        \quad\Longleftrightarrow\quad \xi^D\ne0 .
\end{equation}
By Lemma~\ref{gauss} and normalization by $m$ the group on the
left is $C_+D$. The implication from right to left follows
by taking a nonzero $D$-fixed vector in $\tau^{N_+}\simeq\xi$.
Conversely, let $0\ne w\in\tau^{C_+D}$.
Since $\tau$ is irreducible and $\tau^{N_-}\ne0$,
$e_{N_-}\tau(n)w\ne0$ for some $n\in N$. Write $n=n_-n_0n_+$.
The first factor disappears on averaging, and the second commutes
with the average and is invertible. Hence
\[
                   0\ne e_{N_-}\tau(n_+)w .
\]
For $d\in D$, the commutator $n_+^{-1}dn_+d^{-1}$ belongs to
$C$ by normality and to $U_v$ since $d\in M$. Thus $\tau(n_+)w$
is $D$-fixed. Explicitly,
\[
 \tau(d)\tau(n_+)w
   =\tau(n_+)\tau(n_+^{-1}dn_+d^{-1})\tau(d)w
   =\tau(n_+)w .
\]
As $D$ normalizes $N_-$, the nonzero projection in
$\tau^{N_-}\simeq\xi$ is $D$-fixed as well. Thus
\eqref{exact_test} holds without a balance hypothesis.

Descend through the positive jumps, starting where $\tau$ is trivial
on the cut. Assume opposition for $\tau$ at all larger cuts.
Convexity at $C$ follows from Proposition~\ref{u:convex}.
Both signs of $v$ survive at $N$ by neutrality. Thus by
\eqref{u:strip}, for $m\in Z$ the germ $(m,b)$ survives if and
only if $(m,v\star b)$ survives. By Lemma~\ref{u:restrict},
opposition at $C$ is equivalent to the following condition.
For each such surviving $(m,b)$ there exists $w\in Z\cap U_b$
such that $(mw,-b)$ survives. By
\eqref{levicut}, \eqref{leviframes} and \eqref{exact_test} this
is exactly the opposition test at $C_{\bar x}^M(s)$ for $\xi$.
Explicitly, if $\bar b$ denotes the image of $b$ in $E_M$,
the group tested on the right of \eqref{exact_test} is
$C_{\bar x}^M(s)\cap{}^m U^M_{\bar b}$. The allowed changes
$w$ for an opposite are exactly $F_{\bar x}^M\cap U^M_{\bar b}$.
By the frame assertion following \eqref{leviframes} we test all
Levi germs, even when $Z$ is a proper subgroup of $F_{\bar x}^M$.
When $\bar b=0$, both tests on the Levi are automatic. Thus if
the Levi representation is balanced we can continue the induction. Conversely,
if $\tau$ is balanced, we deduce Levi balance by applying the
equivalence at every cut. This includes a depth at which the
Levi filtration jumps, since by \eqref{levicut} every such
positive jump is also a jump in $G$. The descent is justified by local
finiteness of jumps and constancy of the groups at sufficiently
small positive depth.
\end{proof}

\section{Wall crossing and Jacquet modules}\label{wall}
Let $\lambda_M^0\in\Irr J_M^0$, with $J_M^0$ as above. Assume that
each constituent of $\lambda_M^0|_{N_M}$ is balanced. At this
stage there is no type assumption on $\lambda_M^0$.

\subsection{The two sides of an affine wall}
In $\mathcal L$ take the locally finite arrangement
\begin{equation}\label{affine}
        \ell(y)=0,\qquad d\ell|_{\aM}\ne0 ,
\end{equation}
using all candidate affine levels from \S\ref{norms}. For regular
$v$ consider $y(t)=y_0+tv$, and put $U^\pm=U(\pm v)$.
Write $P=MU^+$. Along this line the wall times are locally finite,
and simultaneous crossings are allowed. For $t$ off the walls and $Y$ any smooth
$G$-module set
\[
 Y_0=Y[\lambda_M^0],\qquad
 \E_t^\pm(Y)=e_{N_{y(t)}(\pm v)}e_{N_{y(t)}(\mp v)}Y_0 .
\]
The two averages preserve $Y_0$ since $J_M^0$ normalizes both
groups. At a wall point $y$ put
\[
 N=N_y,\quad A=N(v),\quad D'=N(-v),\qquad
 B=K_y(v),\quad Q'=K_y(-v).
\]
The ordered pair of signed groups on the two adjacent intervals is
\begin{equation}\label{transition}
                (A,Q')\quad\longrightarrow\quad (B,D').
\end{equation}
Indeed, for a sufficiently short move in direction $v$ all strict
inequalities with zero persist. The levels of positive slope equal
to zero enter the strict group, while those of negative slope stay
out. Thus on the right the positive factor is the weak fixer factor
at $y$ and the negative factor is the strict factor there. Reverse
the signs for the left interval. This is the root calculation of
Lemma~\ref{short} and holds on both gradients of a multipliable ray.
The weak fixer factor is unchanged on passing from $F_y$ to $K_y$.
The same formulas apply at any starting point $y$, including one
lying off the walls, in which case $B=A$ and $Q'=D'$.

\begin{lem}[Reduction to inertia]\label{inertia}
Let $\xi\in\Irr N_M$ and let $\tau$ be its neutral lift to $N$.
Write $J_\tau=\Stab_{K_y}[\tau]$, $I_+=J_\tau\cap B$,
$I_-=J_\tau\cap Q'$ and $V_\tau=Y[\tau]$. Without any balance
assumption there are isomorphisms
\begin{align*}
 V_\tau^{I_-}&\ \xrightarrow[\sim]{e_A}\
                         e_Ae_{Q'}Y[\xi],\\
 V_\tau^{I_+}&\ \xrightarrow[\sim]{e_B}\
                         e_Be_{D'}Y[\xi].
\end{align*}
Under these identifications the map $e_B$ from the first image
to the second is
\begin{equation}\label{testop}
      e_{I_+}:V_\tau^{I_-}\longrightarrow V_\tau^{I_+}.
\end{equation}
\end{lem}
\begin{proof}
Write $p_\tau$ for the $N$-isotypic projector. We will use
\[
 e_{Q'}Y[\xi]=Y[\xi]\cap Y^{Q'},\qquad
 e_B Y[\xi]=Y[\xi]\cap Y^{B}.
\]
Indeed $N_M$ normalizes $Q'$ and $B$, so their averages commute
with the $N_M$-action and hence preserve $Y[\xi]$. This argument
does not assert that every element of $Q'$ or $B$ preserves
$Y[\xi]$.

For $w\in Y[\xi]\cap Y^{Q'}$ we have $e_Aw=e_Ap_\tau w$. Indeed $w$ is
$D'$-fixed, so $e_Aw\in V_\tau$ by \eqref{one}, and $p_\tau$
commutes with $e_A$. Also $p_\tau w$ is $I_-$-fixed since $I_-$
commutes with $p_\tau$. Conversely, take $z\in V_\tau^{I_-}$.
As $D'\subseteq I_-$, we have $z\in Y[\xi]$ by
Lemma~\ref{neutral}. Since $N_M$ normalizes $Q'$, we have
$e_{Q'}z\in Y[\xi]\cap Y^{Q'}$. For $q\in Q'$ we have $qz\in Y[{}^q\tau]$, since $Q'$
normalizes $N$. Exactly the coset $I_-$ in $Q'/I_-$ preserves
the class of $\tau$. The index is finite since $J_\tau$ contains
the open subgroup $N$. Thus
\begin{equation}\label{no_cancel}
       p_\tau e_{Q'}z=[Q':I_-]^{-1}z .
\end{equation}
In particular $e_Ae_{Q'}z=[Q':I_-]^{-1}e_Az$. Hence the two
images in the first line coincide. Injectivity follows from
Lemma~\ref{neutral} on each copy of $\tau$.

For the second line we have by \eqref{one}
\[
  e_Be_{D'}Y[\xi]=e_Be_Ae_{D'}Y[\xi]
                 =e_B V_\tau^A=e_B V_\tau^{I_+}.
\]
In the last equality $I_+$ preserves $V_\tau$, $A\subseteq I_+$
and $e_B=e_Be_{I_+}$. In particular
$e_{I_+}V_\tau^A=V_\tau^{I_+}$.
On $V_\tau^{I_+}$ we have $p_\tau e_B=[B:I_+]^{-1}\id$
as in \eqref{no_cancel}, so injectivity follows. Finally
$e_Be_Az=e_Bz=e_Be_{I_+}z$ for $z\in V_\tau^{I_-}$, as
asserted in \eqref{testop}.
\end{proof}

\begin{prop}\label{crossing}
Under the balance assumption on $\lambda_M^0|_{N_M}$ the map
\[
             e_B:e_Ae_{Q'}Y_0\longrightarrow e_Be_{D'}Y_0
\]
is an isomorphism. In the reverse direction $e_{Q'}$ is an
isomorphism between the corresponding minus spaces.
\end{prop}
\begin{proof}
First replace $Y_0$ by $Y[\xi]$ for any constituent $\xi$ of
$\lambda_M^0|_{N_M}$. Its lift $\tau$ is balanced by
Proposition~\ref{balance} and both signs of $v$ survive at $N$.
By Proposition~\ref{iso} for the compact inertia group,
\eqref{testop} is an isomorphism
on each irreducible $K_y$-summand, since $-v,v$ have the same
ties. More explicitly, $Y|_{K_y}$ is a direct sum of irreducibles
by compactness of the enlarged fixer. The $\tau$-isotypic subspace
on each summand is either zero or the space $L$ of \eqref{pair}.
The two inertia averages preserve this decomposition. Each
summand has only finitely many $N$-types, and each vector in $Y$
has only finitely many components in the algebraic direct sum.
Thus the direct sum of the inverses is defined on the entire
target. The comparison with the crossing map is the square
\[
\begin{array}{ccc}
 V_\tau^{I_-}&\xrightarrow{\ e_{I_+}\ }&V_\tau^{I_+}\\
 {\scriptstyle e_A}\downarrow\ \cong &&\cong\ \downarrow{\scriptstyle e_B}\\
 e_Ae_{Q'}Y[\xi]&\xrightarrow{\ e_B\ }&e_Be_{D'}Y[\xi].
\end{array}
\]
Here the vertical arrows are isomorphisms by Lemma~\ref{inertia},
and the upper arrow is an isomorphism by the preceding argument.
Explicitly, on $V_\tau^{I_-}$ both composites are $e_B$, since
$A,I_+\subseteq B$. The index in \eqref{no_cancel} enters only
when we project back to the isotypic space.
Thus the bottom arrow is an isomorphism although its target
need not lie in $V_\tau$. We used no central character for $Y$.

The sum $Y_*=\bigoplus_\xi Y[\xi]$ over the distinct constituents
is stable under $J_M^0$. Each average commutes with $J_M^0$ and
therefore with $N_M$. By taking the direct sum of the preceding
isomorphisms we obtain a $J_M^0$-isomorphism between the two
images formed from $Y_*$. The $\lambda_M^0$-isotypic projector
commutes with all four averages and has image $Y_0$ on $Y_*$.
The assertion on $Y_0$ follows by applying this projector.
For the minus spaces we reverse the direction of the line.
\end{proof}

\subsection{Passage to the Jacquet module}
\begin{cor}\label{jac}
For every $t$ off the walls of \eqref{affine} the Jacquet
projections induce natural isomorphisms
\[
          \E_t^\pm(Y)\ \xrightarrow{\ \sim\ }\
                      (Y_{U^\pm})[\lambda_M^0].
\]
\end{cor}
\begin{proof}
As $t\to+\infty$, the groups $N_{y(t)}(v)$ increase to $U^+$
and the groups $N_{y(t)}(-v)$ shrink to the identity by the affine
root bounds. On each contributing positive root the bound tends to
$-\infty$, and on each negative root it tends to $+\infty$.
Both the exhaustion and the neighborhood assertion follow from
the ordered products, even after taking rational points. Put
$A_t=N_{y(t)}(v)$ and $D_t=N_{y(t)}(-v)$.
For two times $t<t'$ off the walls the intervening list of
crossings is finite. Since $A_t\subseteq A_{t'}$, the composite
in Proposition~\ref{crossing} is
\[
   e_{A_{t'}}:\E_t^+(Y)\xrightarrow{\ \sim\ }\E_{t'}^+(Y).
\]
It preserves $j_P$ because $A_{t'}\subset U^+$. If $w$ in the
source maps to zero in $Y_{U^+}$, write it as
$\sum_{i=1}^n(\pi_Y(u_i)y_i-y_i)$ with $u_i\in U^+$.
Choose $t'$ so large that all $u_i$ belong to $A_{t'}$.
By right invariance of the probability measure we have
$e_{A_{t'}}w=0$. Hence $w=0$ by injectivity.

For surjectivity take $\bar y\in (Y_{U^+})[\lambda_M^0]$
and choose any lift in $Y$. Apply the $\lambda_M^0$-isotypic
projector for $J_M^0$ to this lift. Since $j_P$ is
$J_M^0$-equivariant, the resulting vector $y'\in Y_0$ still
maps to $\bar y$. Choose $t'$ off the walls so large that
$D_{t'}$ fixes $y'$, using smoothness. Then
$e_{A_{t'}}y'=e_{A_{t'}}e_{D_{t'}}y'\in\E_{t'}^+(Y)$
represents the prescribed Jacquet class. We pull this vector back
to $\E_t^+(Y)$ by Proposition~\ref{crossing}, since all crossing
maps preserve that class. The assertion for the minus sign
follows by reversing the line. Naturality follows from averaging
and projection to coinvariants.
\end{proof}

\section{Exhaustion and conjugacy}\label{cusp}
We now prove Theorem~\ref{exhaustion}. The comparison on a ray
from \S\ref{wall} will be used with an irreducible representation
of the positive filtration subgroup of a Levi. It requires no
prior construction of a type in that Levi.

\subsection{Terminality of a supercuspidal occurrence}

\begin{lem}[Terminality from the first interval]\label{terminallem}
Let $Y$ be a smooth $G$-module containing a balanced
$(x,\sigma)$ with $\sigma\in\Irr K_x$. If this pair is not
terminal, then $r_PY\ne0$ for some proper parabolic $P$.
\end{lem}
\begin{proof}
Choose a frame and a nonzero reduced velocity $v$ such that
$0\ne z\in\sigma^B$, where $B=K_x\cap U_v$. Regard $\sigma$
as a submodule of $Y|_{K_x}$. Choose $\tau\in\Irr N_x$ for
which $w=p_\tau z\ne0$. Let $I_+=\Stab_{K_x}[\tau]\cap B$.
Then $w\in Y[\tau]^{I_+}$ because $I_+$ preserves the isotypic
projection. In particular $v$ survives at $N_x$. By balance
and Lemma~\ref{frtransport}, we can choose a surviving opposite
represented by $(u,-v)$ with $u\in B$.

\smallskip\noindent\emph{Which groups change.}
Keep the representation $\tau$, the isotypic projector and the
vector $w$ in the original module $Y$. Change the apartment to
$u\mathcal A$ and denote the transported vector by $v'=u_*v$.
In this apartment the groups are
\[
 M'={}^uM_v,\qquad U'_+={}^uU_v=U_v,\qquad
 U'_-={}^uU_{-v},\qquad P'=M'U'_+=P_v .
\]
Thus $B$ and $I_+$ are unchanged. The two groups
$N'_\pm=N_x\cap U'_\pm$ now both have nonzero invariants in
$\tau$. We have used no action of $u$ on $\tau$.

The parabolic is proper since $v$ is nonzero in the reduced
apartment. The vector $v'$ is regular in $\mathfrak a_{M'}^G$.
Indeed the roots of $M'$ are exactly those vanishing on $v'$,
and their common kernel is $\mathfrak a_{M'}^G$, by the description
of the split center. Use the enlarged $M'$-apartment through the
chosen lift of $x$ and denote its reduced $M'$-point by $\bar x$.
The module
\[
       \xi=\tau^{N'_+}\simeq\tau^{N'_-}
       \quad\text{on }\ N_{M'}=N_x\cap M'
\]
is irreducible by Lemma~\ref{neutral}. By uniqueness in the
same lemma, $\tau$ is its neutral lift. By the reverse direction of
Proposition~\ref{balance}, $\xi$ is balanced. Thus the results of
\S\ref{wall} apply with $J_{M'}^0=N_{M'}$, $\lambda_{M'}^0=\xi$,
independently of any type construction for $M'$.

\smallskip\noindent\emph{Starting the ray.}
For all small $t>0$ the two signed groups at $x+tv'$ are
$(B,N'_-)$ by \eqref{transition}. By Lemma~\ref{inertia} at $x$
we have
\[
       e_B w\in e_Be_{N'_-}Y[\xi]=\E_t^+(Y),\qquad
       p_\tau e_Bw=[B:I_+]^{-1}w\ne0 .
\]
In particular the larger average is nonzero. We use $e_Bw$
in the first interval, since $w$ itself need not be $B$-fixed. We can now apply
Corollary~\ref{jac} at $t>0$ in this first interval, even if $x$
itself lies on several walls.
Since $B\subseteq U'_+$, we deduce that
$0\ne j_{P'}(e_Bw)=j_{P'}(w)$.
\end{proof}

In particular, if a balanced $(x,\widetilde\sigma)$ occurs in
an irreducible supercuspidal $\pi$, each constituent of
$\widetilde\sigma|_{K_x}$ is balanced by \eqref{two-tests} and
terminal by Lemma~\ref{terminallem}. Hence $(x,\widetilde\sigma)$
is terminal.

\subsection{Terminality and admissibility}
Here we allow any irreducible representation of the full
stabilizer. We use the action of $G$ on compact induction by
left translation and the right equivariance of sections.

\begin{prop}[Admissibility and displacement]\label{sum}
Let $P=\cI_{F_x}^G\widetilde\sigma$ for $\widetilde\sigma\in\Irr F_x$. The following
conditions are equivalent.
\begin{enumerate}[label=\textnormal{(\roman*)}]
\item The pair $(x,\widetilde\sigma)$ is terminal.
\item $P$ is admissible.
\item $P$ is a finite direct sum of irreducible supercuspidal
representations.
\end{enumerate}
Under these conditions, if $B_y(r)$ acts trivially on a representation
$\widetilde\sigma_y$ of $F_y$, then
\begin{equation}\label{displ}
 \Hom_{F_x\cap F_y}(\widetilde\sigma_y,\widetilde\sigma)\ne0
 \quad\Longrightarrow\quad \dist(x,y)\le c_G r ,
\end{equation}
where $c_G$ depends only on the relative root system and the metric.
\end{prop}
\begin{proof}
Assume (i). In an apartment containing $x,y$ choose a simple system
$\Delta$ of the indivisible relative roots with $v=y-x$ dominant.
The roots span $E^*$, since the common kernel of the roots before
passing to $E$ consists of the directions of the split center. Write
$a_\alpha$ for the vectors of the basis dual to $\Delta$. If
$\alpha(v)>r$ for some $\alpha\in\Delta$, each relative root $\beta$
positive on $a_\alpha$ has coefficient at least one at $\alpha$ in
its simple root expansion, with all other coefficients nonnegative.
This holds also for the doubles of indivisible roots. Hence
$\beta(v)\ge\alpha(v)>r$. Every affine level nonnegative at $x$ on
these rays is strictly greater than $r$ at $y$. By the root
product decompositions of \S\ref{norms} we have
\[
 F_x\cap U_{a_\alpha}\subseteq B_y(r).
\]
The image of an intertwiner in \eqref{displ} would be fixed by
$F_x\cap U_{a_\alpha}$ and would therefore be zero. Thus, if the
intertwiner is nonzero, we have $\alpha(v)\le r$ for every
$\alpha\in\Delta$. Expanding $v$ in the dual basis, we obtain
\eqref{displ} with $c_G=\sum_{\alpha\in\Delta}\|a_\alpha\|$.
By Weyl invariance this constant is independent of the chamber.

Realize $P$ as the space of sections satisfying
$f(gk)=\widetilde\sigma(k)^{-1}f(g)$ for $k\in F_x$, with finite support
modulo $F_x$ and the action by left translation. For $f\in P^{B_z(r)}$
the value $f(g)$ is fixed by $F_x\cap B_{g^{-1}z}(r)$. By the
preceding root comparison with $y=g^{-1}z$, we have
$\dist(gx,z)\le c_G r$ whenever $f(g)\ne0$. By Lemma~\ref{common}
there are only finitely many such $gx$, each determining one coset
$gF_x$. Consequently $P^{B_z(r)}$ is finite dimensional. The groups
$B_z(r)$ form a neighborhood basis as $r$ increases, proving (ii).

For the converse suppose $0\ne w\in\widetilde\sigma^{F_x\cap U_a}$ for
$a\ne0$. The root signs, including the zero signs, cut out a relatively
open rational cone. We may therefore replace $a$ by the image of a
cocharacter in the same cone. Choose $r$ with $B_x(r)\subseteq\ker\widetilde\sigma$.
For every positive integer $m$ let $s_m$ be the translation by $-ma$
obtained from this cocharacter, and put $y_m=s_m^{-1}x=x+ma$.
Factor an element of $F_x\cap B_{y_m}(r)$ inside $B_{y_m}(r)$ in the
order $U_{-a},M_a,U_a$ by Lemma~\ref{gauss}. The first two factors
belong to $B_x(r)$ since their levels have nonpositive slope along
$a$. The last factor thus belongs to $F_x\cap U_a$. All three fix
$w$. It follows that
\[
 f_m(b s_m k)=\widetilde\sigma(k)^{-1}w
 \qquad(b\in B_x(r),\ k\in F_x)
\]
is well defined, as $F_x\cap s_m^{-1}B_x(r)s_m=F_x\cap B_{y_m}(r)$.
Extending by zero, we obtain $f_m\in P^{B_x(r)}$. The double
cosets are disjoint for distinct $m$, since $\dist(x,s_mx)=m\|a\|$
is constant on each double coset. This contradicts (ii).

To deduce (iii) from (ii), first twist $\widetilde\sigma$ by the
restriction of a character of $G$ killing its $\Gamma_G$-action,
as in \S\ref{fixers}. Compact induction commutes with the twist,
which preserves admissibility and supercuspidality. We can
therefore assume that $\widetilde\sigma$ has an invariant inner
product, by compactness of $F_x/\Gamma_G$. We equip $P$ with
the invariant inner product obtained by summing the inner products
of the section values over $G/F_x$. Every invariant subspace $P_1$
has an invariant algebraic complement $P_1^\perp$.
Indeed, for $w\in P$, choose a compact open $H$ fixing $w$ and
project $w$ onto $P_1^H$ inside the finite-dimensional space
$P^H$. The remainder is orthogonal to every $u\in P_1$ since
its pairing with $u$ equals its pairing with the average of $u$ over
$H$. This argument applies to each summand as well. The copy of
$\widetilde\sigma$ supported on $F_x$ generates $P$. By projecting
this copy onto the nonzero summands of any direct sum decomposition,
we obtain linearly independent maps in
$\Hom_{F_x}(\widetilde\sigma,P)$. This space is finite dimensional
by (ii), since the images lie in $P^{B_x(t)}$ for any $t$ with
$B_x(t)\subseteq\ker\widetilde\sigma$. Thus the process of splitting
reducible summands terminates in a finite decomposition into
irreducibles.

Every smooth functional on $P$ is fixed by some compact open $H$,
hence factors through averaging onto $P^H$. On this finite-dimensional
space it is represented by a vector, which by the same averaging
represents the functional on $P$. For two vectors supported on cosets
with representatives $a_i$ and $b_j$, their matrix coefficient is
supported on the finite union of the sets $b_j F_x a_i^{-1}$.
These are compact modulo the center since $F_x$ is.
A smooth functional on any irreducible summand extends to $P$ by
equivariant projection. By the coefficient criterion of \S\ref{norms}
we conclude that all summands are supercuspidal. Finally, (ii)
follows from (iii) since irreducible supercuspidals are admissible.
\end{proof}

\subsection{Separation and the inertia groups}
For $\sigma\in\Irr K_x$ choose $\tau$ and $L$ as in
\eqref{pair}. Terminality of $(x,\sigma)$ is equivalent to
\begin{equation}\label{lasttest}
    L^{J_\tau\cap{}^fU_v}=0
             \qquad(f\in F_x,\quad 0\ne v\in E).
\end{equation}

Indeed, put $H=K_x\cap{}^fU_v$. A nonzero $H$-fixed vector of
$\sigma$ projects nontrivially onto some summand $\sigma(k)L$.
Its projection is fixed by $H\cap{}^kJ_\tau$, the stabilizer in
$H$ of that summand. Applying $\sigma(k^{-1})$, we obtain a
nonzero vector in $L$ fixed by $J_\tau\cap{}^{k^{-1}f}U_v$.
Conversely, for $0\ne w\in L^{H\cap J_\tau}$ the sum
\[
 \sum_{h\in H/(H\cap J_\tau)}\sigma(h)w
\]
is $H$-invariant and has projection $w$ onto $L$, since the cosets
index distinct summands. We have thus proved the equivalence.
The same argument applies to the second line of \eqref{pair}
with $F_x,\widetilde J_\tau,\widetilde L$ in place of $K_x,J_\tau,L$.

\begin{lem}[Separation]\label{sep}
Let $(x,\sigma)$ be balanced and terminal and $(y,\sigma')$
balanced, with $\sigma\in\Irr K_x$ and $\sigma'\in\Irr K_y$.
Then
\[
 \Hom_{K_x\cap{}^gK_y}({}^g\sigma',\sigma)\ne0
                  \quad\Longrightarrow\quad gy=x .
\]
The same conclusion holds for the full stabilizers with
$\widetilde\sigma\in\Irr F_x$ and
$\widetilde\sigma'\in\Irr F_y$ under the same two hypotheses.
\end{lem}
\begin{proof}
Transport the second pair by $g$ and suppose $gy\ne x$.
As at the end of \S\ref{contact}, choose a nonzero block between
the corresponding isotypic spaces for the positive filtration
subgroups. Apply Proposition~\ref{contactprop} directly to this block.
In the common frame obtained there, with $v=gy-x$, we have
\[
 0\ne T(R_{gy}^{N_{gy,+}})\subseteq R_x^{H_x\cap U_v}.
\]
Here $(H_x,R_x)$ is $(J_\tau,L)$ or
$(\widetilde J_\tau,\widetilde L)$ according to the choice of
stabilizer. Since $v\ne0$, this contradicts \eqref{lasttest}
in that frame. Only the image assertion of
Proposition~\ref{contactprop} is needed for separation.
\end{proof}

\subsection{Irreducibility and conjugacy}
\begin{prop}\label{terminal}
For a balanced $(x,\widetilde\sigma)$ the following are equivalent.
\begin{enumerate}[label=\textnormal{(\roman*)}]
\item The pair is terminal.
\item $\cI_{F_x}^G\widetilde\sigma$ is irreducible.
\item $\cI_{F_x}^G\widetilde\sigma$ is irreducible and supercuspidal.
\end{enumerate}
For a cuspidal pair $I_G(\widetilde\sigma)=F_x$ and
$I_G(\widetilde L)=\widetilde J_\tau$. The compact inductions of
two cuspidal pairs are isomorphic precisely when the pairs are conjugate.
\end{prop}
\begin{proof}
We first record the double coset calculation. Let $H,H'$ be full
stabilizers or their full inertia groups. They are open, contain
$\Gamma_G$, and are compact modulo $\Gamma_G$. Let $\delta,\delta'$
be irreducible smooth representations of these groups, respectively.
They are finite dimensional by the argument of \S\ref{fixers}.
We have
\begin{equation}\label{mackey}
 \Hom_G(\cI_{H'}^G\delta',\cI_H^G\delta)
 \simeq\bigoplus_{g\in H\backslash G/H'}
       \Hom_{H\cap{}^gH'}({}^g\delta',\delta).
\end{equation}
By reciprocity the left side consists of $H'$-maps $j$ from
$\delta'$ into $\cI_H^G\delta$. The images of a basis meet only
finitely many double cosets $H'g^{-1}H$. On such a coset we
obtain a map $A$ in the indicated summand by evaluating at
$g^{-1}$. Conversely, we recover this component by the formula
\[
 j(w)(h'g^{-1}h)=\delta(h)^{-1}A\delta'(h'^{-1})w .
\]
Independence of the factorization follows from equivariance of $A$.
The support on one double coset is compact modulo $H$, since
$H'\cap{}^{g^{-1}}H$ is open in $H'$ and contains $\Gamma_G$.

If $V=\cI_H^G\delta$ is irreducible, then $I_G(\delta)=H$ by
\eqref{mackey} and Schur's lemma. Conversely, if $I_G(\delta)=H$,
we deduce from the same formula that $\delta$ occurs in $V|_H$
with multiplicity one. To prove irreducibility, twist so that
$\Gamma_G$ acts trivially on $\delta$. By centrality it then acts
trivially on $V$.
The twist preserves intertwining and does not change the
irreducibility question. The group $H/\Gamma_G$ is compact, so
the $\delta$-isotypic projector preserves every $H$-submodule
of $V$. Its image is
the copy of $\delta$ supported on $H$. In a nonzero $G$-submodule
translate a section to have nonzero value at $1$. Its projection
has the same value at $1$ by $H$-equivariance of evaluation.
The $H$-span of the projected section is the entire copy
of $\delta$, since $\delta$ is irreducible. The translates of this copy span all
sections of finite support modulo $H$. Thus the submodule is $V$. The assertion follows upon untwisting.

Assume (i). By Lemma~\ref{sep} we have
$I_G(\widetilde\sigma)\subseteq F_x$, hence equality. Now (iii)
follows from the criterion just proved and Proposition~\ref{sum}.
Clearly (ii) follows from (iii). Assuming (ii), we deduce (i)
from the admissibility of irreducibles and Proposition~\ref{sum}.
By induction in stages applied to \eqref{pair} we have
\[
 \cI_{F_x}^G\widetilde\sigma
       \simeq\cI_{\widetilde J_\tau}^G\widetilde L.
\]
Thus $I_G(\widetilde L)=\widetilde J_\tau$ by the same criterion.

If two cuspidal pairs induce isomorphic representations, we obtain
a nonzero intertwiner by \eqref{mackey}. By Lemma~\ref{sep} we have
$gy=x$. Hence $ {}^g F_y=F_x$, and by irreducibility
$ {}^g\widetilde\sigma'\simeq\widetilde\sigma$. Conversely, for
conjugate inducing data we identify the compact inductions by
translation of sections.
\end{proof}

\begin{proof}[Proof of Theorem~\ref{exhaustion}]
Let $\pi$ be irreducible and supercuspidal. By smoothness it
admits a bound $r\ge0$ with $\pi^{B_y(r)}\ne0$ at some $y$.
By Theorem~\ref{u:balance}, for any such bound we can choose a
balanced $\tau$ occurring in $\pi$ at $x\in X_r$ and trivial on
$B_x(r)$. We use the finite set of vertices in the proof of that
theorem, which was chosen independently of $\pi$.
The $F_x$-span of a copy of $\tau$ is finite dimensional and
semisimple. Indeed $\Gamma_G$ acts by a character on $\pi$, and
after a twist the assertion follows from smoothness and compactness
of $F_x/\Gamma_G$. Since $B_x(r)$ is normal in $F_x$, the
entire span is fixed by $B_x(r)$.

Choose an irreducible $F_x$-summand $\widetilde\sigma$ such
that the corresponding projection is nonzero on the chosen
copy of $\tau$. The restriction of the projection to that copy
is an injective $N_x$-map by irreducibility. Thus
$\widetilde\sigma$ contains $\tau$ and is balanced.
By Lemma~\ref{terminallem} and \eqref{two-tests}, this pair
and every other balanced pair occurring in $\pi$ are terminal.
For any such pair we obtain by reciprocity a nonzero map
$\cI_{F_x}^G\widetilde\sigma\to\pi$. It is an isomorphism by
Proposition~\ref{terminal}. We have thus proved exhaustion with
the asserted bound. The converse, both intertwining assertions
and uniqueness up to conjugacy follow from the same proposition.
\end{proof}

\subsection{Depth and finite tests}\label{finite}
Use the convention
\[
 \operatorname{depth}(\pi)=
       \inf\{r\ge0:\pi^{B_y(r)}\ne0\text{ for some }y\in X\}.
\]

\begin{cor}[Depth and the auxiliary constituent]\label{depth}
For the pair of Theorem~\ref{exhaustion} inducing $\pi$ one has
\[
 \operatorname{depth}(\pi)
   =\min\{r\ge0:B_x(r)\subseteq\ker\widetilde\sigma\}.
\]
All tuples $(x,\widetilde\sigma,\tau,\widetilde J_\tau,\widetilde L)$ arising in this construction
for the same $\pi$ are conjugate under $G$, up to isomorphism of
the representations.
\end{cor}
\begin{proof}
Whenever $\pi^{B_y(r)}\ne0$, we have
$B_x(r)\subseteq\ker\widetilde\sigma$ by the bounded-level
assertion and conjugacy. The reverse implication with $y=x$
follows from the copy of $\widetilde\sigma$ in $\pi$. The infimum
over all points and bounds is thus the infimum at $x$. It is a
minimum since the jumps at $x$ are locally finite and $B_x(r)$
uses the strict cutoff. After conjugating the pairs, we see by
Clifford theory that their $N_x$-constituents lie in one $F_x$-orbit.
A conjugating element carries along the stabilizers and the full
isotypic spaces.
\end{proof}

Fix a smooth character $\omega$ of $Z(G)$ and a bound $r\ge0$.
Choose one point in each $G$-orbit meeting the finite list $X_r$.
At a point $x$ for which $\omega$ is nontrivial on
$Z(G)\cap B_x(r)$ there are no pairs with the required central
character and level. At every other point choose the same
unramified twist making $\omega$ trivial on $\Gamma_G$. The twisted
central character descends to the image of $Z(G)$ in the finite
group
\[
                        F_x/(\Gamma_G B_x(r)).
\]
Use the irreducible representations of this group with that
central character. We recover the stabilizer representations in
question by inflating and undoing the twist.

For a constituent $\tau$, we need only test the weak groups
at the positive jumps up to $r$. Between jumps the test is
the same as at the next jump, and beyond the last jump up to
$r$ the deeper groups act trivially. In one apartment there
are only finitely many relative root sign patterns. For a
representative $a$ and a frame $f\in F_x$, the opposites
of $(f,a)$ are precisely $(fu,-a)$ with $u\in F_x\cap U_a$
by Lemma~\ref{frtransport}. All invariant
spaces are determined by the images of $f$, $u$ and the signed
subgroups in the finite group just displayed. The same applies
to terminality. By Theorem~\ref{exhaustion} and
Corollary~\ref{depth}, once these subgroup images are available,
we can use the two tests to classify in finitely many steps the
irreducible supercuspidal representations with the prescribed
central character and depth bound.

\section{Types for Bernstein components}\label{type}
We turn to Theorem~\ref{main}. The essential step is to pass from
the representation of the full stabilizer in
Theorem~\ref{exhaustion} to a compact open type, while keeping
the balance condition needed for the wall comparison.

\subsection{The supercuspidal case}
\begin{prop}\label{cusptype}
Let $\rho$ be an irreducible supercuspidal representation of $G$
and let $(x,\widetilde\sigma)$ be its cuspidal pair. For every
irreducible constituent $\eta$ of $\widetilde\sigma|_{K_x}$ the
pair $(x,\eta)$ is balanced and terminal, and $(K_x,\eta)$ is a
$[G,\rho]_G$-type.
\end{prop}
\begin{proof}
The first two assertions follow from \eqref{two-tests}.

Every unramified twist of $\rho$ contains $\eta$. Conversely,
if $\pi\in\Irr G$ contains $\eta$, we may compose a projection
$\widetilde\sigma|_{K_x}\twoheadrightarrow\eta$ with an embedding
of $\eta$ into $\pi|_{K_x}$. Thus
\[
              V=\Hom_{K_x}(\widetilde\sigma,\pi)\ne0 .
\]
This space is finite dimensional by admissibility
\cite[Theorem~2.5]{BZ}, since images lie in the invariants of
the compact open kernel of $\widetilde\sigma|_{K_x}$. By normality of $K_x$ in $F_x$ the action
\[
              h\cdot f=\pi(h) f\widetilde\sigma(h)^{-1}
                    \quad(h\in F_x)
\]
factors through $F_x/K_x$. This is an abelian lattice by
\eqref{central}. A common eigenvector exists by taking successive
invariant eigenspaces for a finite set of generators. Its character
extends via $\nu_G$ to an unramified character $\chi$ of $G$.
For the resulting eigenmap $0\ne f\in V$ the equality
$\pi(h)f=\chi(h)f\widetilde\sigma(h)$ holds for every $h\in F_x$.
In particular the twist here is by $\chi$, since
$h\cdot f=\chi(h) f$. Consequently
\[
  \Hom_{F_x}(\widetilde\sigma\otimes\chi,\pi)\ne0,\qquad
  \pi\simeq\rho\otimes\chi
\]
by reciprocity and Theorem~\ref{exhaustion}. This argument
requires neither a cyclic translation group nor an extension
of the individual compact constituent to its inertia group.
\end{proof}

\subsection{The type on a relative apartment}

If $M=G$, Theorem~\ref{main} follows from Proposition~\ref{cusptype}
with $J=J_M=K_x$ and $\lambda=\lambda_M=\eta$. Here both
radicals are trivial, $j_G$ is the identity, and we verify the
cover condition using the Hecke unit at $1$. Assume henceforth
$M\ne G$. Apply Proposition~\ref{cusptype} inside $M$ to choose
a reduced point $\bar x$ and a type
\[
       J_M^0=K_{\bar x}^M,\qquad \lambda_M^0\in\Irr J_M^0
              \quad\text{for }[M,\rho]_M
\]
with balanced $N_M$-constituents. Take a relative apartment
$\mathcal L$ above it as in \S\ref{apartment} and choose
$x_*\in\mathcal L$ off the walls of \eqref{affine}. Such points
exist since the arrangement is locally finite and contains only
proper hyperplanes. For each regular $v$ take $y_0=x_*$ in
\S\ref{wall}.

Put
\[
               H=N_{x_*},\qquad K=H J_M^0.
\]
Let $\Lambda\in\Irr K$ be the neutral lift of $\lambda_M^0$.
By Proposition~\ref{gallery} we can use this same representation
for every parabolic with Levi $M$. For $P=MU(v)$ choose a
$J_M^0$-isomorphism $\lambda_M^0\simeq\Lambda^{K(v)}$. By
\eqref{one} and Corollary~\ref{jac} we have
\begin{equation}\label{concrete}
      (Y[\Lambda])^{K(v)}
          =\E_0^+(Y)
          \ \xrightarrow[\sim]{j_P}\ (r_PY)[\lambda_M^0].
\end{equation}
By evaluation $Y[\Lambda]\simeq\Lambda\otimes\Hom_K(\Lambda,Y)$.
Taking $K(v)$-invariants in the evaluation isomorphism, we
identify the left side of \eqref{concrete} with
$\lambda_M^0\otimes\Hom_K(\Lambda,Y)$ as a $J_M^0$-module.
The group $J_M^0$ normalizes $K(v)$ and acts trivially on the
multiplicity factor. Applying $\Hom_{J_M^0}(\lambda_M^0,-)$
to \eqref{concrete} and using Schur's lemma, we obtain an
isomorphism natural in $Y$,
\begin{equation}\label{multiplicity}
        \Hom_K(\Lambda,Y)\ \simeq\
            \Hom_{J_M^0}(\lambda_M^0,r_PY).
\end{equation}
It sends a map to its restriction to $\Lambda^{K(v)}$ followed
by $j_P$, using the chosen identification.

\subsection{Detection of the Bernstein component}
\begin{prop}\label{criterion}
The pair $(K,\Lambda)$ is an $\spt$-type.
\end{prop}
\begin{proof}
Suppose $\pi\in\Irr G$ has inertial support $\spt$. By
\cite[Theorem~2.5]{BZ}, $\pi$ embeds in the normalized induction
of an irreducible supercuspidal representation. By uniqueness of
cuspidal support \cite[Theorem~2.9]{BZ}, the inducing pair is
conjugate to $(M,\rho\otimes\chi)$ for an unramified $\chi$.
Transporting the parabolic along with this pair, we obtain
an embedding
\[
              \pi\ \longrightarrow\ i_P^G(\rho\otimes\chi)
\]
for some $P$ with Levi $M$ and some unramified character $\chi$
of $M$. See also \cite[Theorem~2.5]{MP} on varying the parabolic.
By adjunction we have a nonzero map $r_P\pi\to\rho\otimes\chi$,
which is onto by irreducibility of its target. By exactness of compact isotypic
projection and \eqref{multiplicity} we deduce that $\Lambda$
occurs in $\pi$. We need \eqref{multiplicity} for every chamber
because the parabolic in the embedding may depend on $\pi$.

Conversely, if $\Lambda$ occurs in $\pi$, fix any $P$ with Levi $M$.
Then $r_P\pi$ contains $\lambda_M^0$ by \eqref{multiplicity}. The $M$-submodule generated
by one such copy has an irreducible quotient, since it is finitely
generated. The copy survives in the quotient since it generates the
submodule, and maps injectively there by irreducibility over
$J_M^0$. By the Levi type property, the quotient is therefore
isomorphic to $\rho\otimes\chi$ for an unramified $\chi$. At this stage we have a supercuspidal
\emph{subquotient} of $r_P\pi$. To pass to a quotient of the
whole Jacquet module, note that $\pi$ is admissible by
\cite[Theorem~2.5]{BZ} and hence $r_P\pi$ is admissible by
\cite[Proposition~2.3(e)]{BZ}. By \cite[Theorem~2.4(b)]{BZ}
applied in $M$, we have a surjection
$r_P\pi\twoheadrightarrow\rho\otimes\chi$. Its adjoint is
nonzero, hence injective by irreducibility of $\pi$. Thus
$\pi$ has inertial support $\spt$.
\end{proof}

\section{Factorization by restricted root rays}\label{rays}
Keep $K=H J_M^0$, $H=N_{x_*}$ and put $K_M=K\cap M=J_M^0$.
A ray $\alpha$ denotes a positive proportionality class of
nonzero restrictions of roots to $\aM$. Write $\alpha(v)>0$
if its members are positive at $v$. Opposite rays are distinct.
For a regular $v$ with $\alpha(v)>0$ take $u\in\ker\alpha$
on no other distinct hyperplane in $\aM$, using $u=0$ in
dimension one. Define
\[
           U_\alpha=M_u\cap U_v,\qquad S_\alpha=S\cap U_\alpha .
\]
Here the index is a ray in the restricted arrangement. This
notation groups together all ordinary root groups whose restrictions
belong to that ray. Indeed order the ordinary root factors in $U_v$
by their signs on $u$. By uniqueness in the big cell, only the
factors with zero sign remain in the intersection. This description
is independent of $u,v$ and includes all possible multiples. Also
$M$ normalizes $U_\alpha$, since $M\subseteq M_u$ and $M=M_v$.

Choose $\epsilon>0$ so small that $G_{x_*,\epsilon}=H$.
For integers $a\ge1$ put $H^a=G_{x_*,a\epsilon}$. These
subgroups are open normal in $K$, form a neighborhood basis
at the identity, and satisfy
\begin{equation}\label{depthbound}
         [H,H^a]\subseteq H^{a+1}
\end{equation}
by the addition of depths in the Moy--Prasad commutator bound.
Here $H^a$ denotes a filtration subgroup, not a subgroup of powers.

\begin{lem}\label{products}
For $S=K$ or $H^a$ and any regular $v$ we have unique products
\begin{equation}\label{rayproduct}
 S=S(-v) S_M S(v),\qquad S(v)=\prod_{\alpha(v)>0} S_\alpha ,
\end{equation}
where the rays may be taken in any prescribed order. Moreover
$K(v)=H(v)$.
\end{lem}
\begin{proof}
For $H^a$ order the ordinary root factors from \S\ref{norms}
first by sign on $v$, then in the prescribed order of the
restricted rays on each side. Each block equals $H^a\cap U_\alpha$.
In fact the whole block lies there, and for an element in the
intersection we can separate the signs on the preceding $u$
inside $H^a(v)$ by Lemma~\ref{gauss}. The factors with nonzero
$u$-sign must be trivial by uniqueness. The remaining factors
are exactly the chosen block and can be taken in the prescribed
internal order. This also handles a nonreduced ordinary root
system because the entire indivisible root factor stays in
one block. For $K$ use \eqref{Sdecomp} and $K(v)=H(v)$.
\end{proof}

\section{Simultaneous Clifford descent}\label{descent}
We change at most one factor of \eqref{rayproduct} at each step.
The same subgroup at the end of the descent works in all
chambers. We make no assertion of uniqueness for different
choices during descent.

\begin{lem}\label{descend}
Suppose $K=H K_M$ with a decreasing neighborhood basis
$H=H^1\supseteq H^2\supseteq\cdots$ of open normal subgroups
of the compact group $K$. Assume $[H,H^a]\subseteq H^{a+1}$
and the conclusions of Lemma~\ref{products}, for the restricted
root subgroups of \S\ref{rays} with $K_M=K\cap M$. Let $\Lambda\in\Irr K$
and $\eta\in\Irr K_M$ satisfy $\Lambda^{K(v)}\simeq\eta$ for
every regular $v$. There exist an open subgroup $J\subseteq K$
with \eqref{rayproduct} for every regular $v$ and a representation
$\lambda\in\Irr J$ trivial on all $J_\alpha$ such that
\begin{equation}\label{induction}
 \Ind_J^K\lambda\simeq\Lambda,\qquad
 \lambda_M=\lambda|_{J_M}\in\Irr J_M,\qquad
 \Ind_{J_M}^{K_M}\lambda_M\simeq\eta .
\end{equation}
\end{lem}
\begin{proof}
Throughout, the ray subgroups $U_\alpha$ are normalized by
$M$ and every $H^a$ has the stated ordered products. These hypotheses
will be retained in the induction. We argue by induction on $\dim\Lambda$. If all $K_\alpha$ act
trivially, take $J=K$ and $\lambda=\Lambda$. Otherwise choose
$a$ maximal such that some ray subgroup of $C=H^a$ acts
nontrivially. This is possible by smoothness. Put $R=H^{a+1}$.
By \eqref{rayproduct}, $\Lambda(R)=\Lambda(R_M)$.
All $K_\beta=H_\beta$ centralize this image under $\Lambda$,
since $[H_\beta,R_M]\subseteq R_\beta$ by normality of $R$
and normalization of $U_\beta$ by $M$.

Let $Z$ be the center of the finite group $\Lambda(R)$. In each of the two cases below we construct a nonzero
proper subspace $L'$ whose distinct $K$-translates form a direct
sum. By irreducibility their sum is $\Lambda$. Put
$K'=\Stab_K(L')$ and denote its representation on $L'$ by
$\Lambda'$. Since $K'$ contains $\ker\Lambda$, it is open.
The translates are indexed by $K/K'$, so their direct sum
realizes $\Ind_{K'}^K\Lambda'\simeq\Lambda$. A nonzero proper
$K'$-submodule of $L'$ would lead, by the same direct sum, to a
nonzero proper $K$-submodule of $\Lambda$. Thus $\Lambda'$ is
irreducible.

\smallskip\noindent
\emph{The case of a nonscalar action of $Z$.}
Choose an occurring character of $Z$ and let $L'$ be its entire
isotypic subspace. This space is nonzero and proper because $Z$
is finite abelian and acts nonscalarly. Since $K$ normalizes $Z$
through $\Lambda$, the translates are the distinct character
spaces. All ray groups lie in $K'$, so in \eqref{rayproduct}
only $K_M$ changes, to $K'_M=K'\cap M$. In particular $K_M$
is transitive on the character spaces.

Each $\Lambda^{K(v)}$ decomposes over these spaces because
$K(v)$ commutes with $Z$ in the representation. Its intersection
with $L'$ is nonzero by $K_M$-transitivity, and affords a common
$K'_M$-module $\eta'$ for all $v$. Indeed, for each $z\in Z$
choose $m_z\in R_M$ mapping to $z$. In every identification
$\Lambda^{K(v)}\simeq\eta$ the action of $z$ is $\eta(m_z)$.
The action is independent of the lift $m_z$ since two lifts
act identically on all of $\Lambda$. Thus for every $v$ we
select the same character space in $\eta$. Its stabilizer in
$K_M$ is exactly $K'_M$, since an element moving $L'$ moves its
nonzero intersection with $\Lambda^{K(v)}$ to a distinct
summand.
From the direct sum of its translates we obtain
$\eta\simeq\Ind_{K'_M}^{K_M}\eta'$, so $\eta'$ is irreducible.

\smallskip\noindent
\emph{The case of a scalar action of $Z$.}
Choose $\alpha$ with $\Lambda(C_\alpha)\ne1$ and put
$L'=\Lambda^{C_\alpha}$. This space is proper and contains
$\Lambda^{K(v)}$ for $\alpha(v)>0$. For $h\in H$ and
$c\in C_\alpha$ we have $\Lambda([c,h])\in Z$.
Indeed $[c,h]\in R$ and both $c$ and $hch^{-1}$ centralize
$\Lambda(R)$ in the representation, by normality of $R$.
Write $\Lambda([c,h])=\chi_h(c)\id$. Then
\[
  \Lambda(h)^{-1}\Lambda(c)\Lambda(h)=\chi_h(c)\Lambda(c).
\]
In particular $\Lambda(c)\Lambda(h)w=\chi_h(c)\Lambda(h)w$
for $w\in L'$. As $L'\ne0$, the scalar function $\chi_h$ is
a character of $C_\alpha$. Conversely, if $w'$ transforms by
$\chi_h$, we deduce from the displayed identity that
$\Lambda(h)^{-1}w'$ is fixed by $C_\alpha$. Thus
$\Lambda(h)L'$ is the entire $\chi_h$-space. Since $K_M$
normalizes $C_\alpha$ and $K=H K_M$, distinct translates of
$L'$ are spaces for distinct characters and form a direct sum.

For $\beta\ne-\alpha$ take a regular $u$ with
$\alpha(u),\beta(u)>0$. The two open half-spaces meet, and
we can avoid the other hyperplanes. Then
$[H_\beta,C_\alpha]\subseteq R(u)$ acts trivially.
Hence $H_\beta$ preserves the $C_\alpha$-fixed space. Thus
$K'$ contains $K_M$ and every $K_\beta$ except possibly
$K_{-\alpha}$. In any ordered product \eqref{rayproduct} belonging
to $K'$, the remaining factor must therefore lie in $K'$ as well.
In particular $K'$ already has both ordered decompositions for
the application of Lemma~\ref{neutral} below.

Fix $v$ with $\alpha(v)>0$. We have $K'(v)=K(v)$, hence
$(\Lambda')^{K'(v)}=\Lambda^{K(v)}$. For a $K$-invariant inner product
the orthogonal projection onto $L'$ commutes with $K'$, so it
takes $\Lambda^{K(-v)}$ into $(\Lambda')^{K'(-v)}$. Its
restriction to $\Lambda^{K(-v)}$ is nonzero by the perfect
pairing with $\Lambda^{K(v)}\subseteq L'$ in
Lemma~\ref{neutral}. Thus $\Lambda'$ is neutral for this pair
of opposite subgroups of $K'$. By the same lemma applied to
$K'$ and $K'_M=K_M$ we obtain $\eta$ on both sides. Every opposite pair of chambers has a
member with $\alpha(v)>0$. Thus we may take $\eta'=\eta$.

\smallskip
In both cases replace $H^j$ by $H^j\cap K'$ and put $H'=H\cap K'$.
In either case, in every order of \eqref{rayproduct} all but
at most one of the factor subgroups are contained in $K'$.
The possible exception is the middle subgroup in the first
case or the $-\alpha$ ray in the second. If a product belongs
to $H^j\cap K'$, we see by multiplying by the inverses of the
prefix and the suffix that the exceptional factor itself belongs
to $K'$. Thus the ordered products hold at every new level,
with the same uniqueness.
Since $K'(\pm v)=K'\cap K(\pm v)=K'\cap H(\pm v)=H'(\pm v)$
and $K'_M$ normalizes $H'$, we have $K'=H'K'_M$.
Normality and the commutator bounds persist under intersection.
In either case $\dim\Lambda'<\dim\Lambda$. For the base case,
if all the rays act trivially then $\Lambda^{K(v)}=\Lambda$,
so the restriction to $K_M$ is already $\eta$. In particular
this holds in dimension one since each ray is contained in some
$K(v)$ with nonzero fixed space. We now apply induction to
$\Lambda'$ and $\eta'$ in the nontrivial cases and deduce
\eqref{induction} by transitivity of induction.
\end{proof}

\section{The common cover}\label{end}
\begin{proof}[Proof of Theorem~\ref{main}]
The case $M=G$ was settled in \S\ref{type}. For $M\ne G$,
apply Lemmas~\ref{products} and~\ref{descend} to the pair
of \S\ref{type}, with $K_M=J_M^0$ and $\eta=\lambda_M^0$.
By \eqref{induction} and Frobenius reciprocity, $(J_M,\lambda_M)$
detects the same irreducibles of $M$ as $(J_M^0,\lambda_M^0)$,
and $(J,\lambda)$ detects the same irreducibles of $G$ as
$(K,\Lambda)$. The two type assertions follow from the Levi
construction and Proposition~\ref{criterion}.

Fix any $P=MU(v)$ with $v$ regular. Put $J_\pm=J(\pm v)$
and $K_+=K(v)$. We have $J=J_-J_MJ_+=J_+J_MJ_-$ and
$\lambda$ is trivial on $J_\pm$. It remains to verify the
positive Hecke algebra condition of \cite[\S\S7--8]{BKcover}.

\smallskip\noindent
\emph{The Jacquet projection.}
Let $\iota\colon\lambda\to\Lambda$ be the inclusion of the
identity coset summand in \eqref{induction}. The component of
$e_{K_+}\iota$ in this summand is $[K_+:J_+]^{-1}\iota$,
since $J_+$ acts trivially and elements of $K_+\setminus J_+$
move the summand to a different coset. Thus $e_{K_+}\iota$
is a nonzero $J_M$-map into $\Lambda^{K_+}\simeq\lambda_M^0$.
Fix the isomorphism
$\gamma_P:\lambda_M^0\to\Lambda^{K_+}$ used in
\eqref{multiplicity} and put
\[
       q_P=\gamma_P^{-1}e_{K_+}\iota:
       \lambda_M\longrightarrow\lambda_M^0 .
\]
This is a nonzero $J_M$-map. Its adjoint
$\Ind_{J_M}^{K_M}\lambda_M\to\lambda_M^0$ is an isomorphism
by \eqref{induction} and irreducibility. Hence in the square
\[
\begin{array}{ccc}
 \Hom_K(\Lambda,Y)&\xrightarrow{\ F\mapsto j_P F\gamma_P\ }&
      \Hom_{K_M}(\lambda_M^0,r_PY)\\
 {\scriptstyle -\circ\iota}\downarrow\ \cong &&
                    \cong\ \downarrow{\scriptstyle -\circ q_P}\\
 \Hom_J(\lambda,Y)&\xrightarrow{\ f\mapsto j_P f\ }&
      \Hom_{J_M}(\lambda_M,r_PY)
\end{array}
\]
both vertical maps are isomorphisms by Frobenius reciprocity.
For commutativity, use $K_+\subseteq U(v)$ to compute
\[
      j_P F\gamma_P q_P
       =j_P F e_{K_+}\iota
       =j_P e_{K_+}F\iota=j_P F\iota .
\]
By \eqref{multiplicity} the top map is an isomorphism. We deduce
the natural isomorphism
\begin{equation}\label{jacgoal}
 \Hom_J(\lambda,Y)\xrightarrow{\ \sim\ }
 \Hom_{J_M}(\lambda_M,r_PY),\qquad f\longmapsto j_P f .
\end{equation}
This holds for every smooth $Y$ and every parabolic with Levi
$M$. The bottom map is independent of the choice of $\gamma_P$.

\smallskip\noindent
\emph{A strongly positive element.}
Take $\gamma\in X_*(\mathbf A_M)$ whose image is in the
chosen chamber, and $z=\gamma(\vp)^b$ for a large positive
integer $b$. On $U(v)$ conjugation by $\gamma(\vp)$ contracts
compacta to the identity. To see the uniformity, use a faithful
linear representation with a weight basis for $\gamma$.
Every possibly nonzero matrix entry of $u-1$ for $u\in U(v)$
has strictly positive weight difference, so the entries are
multiplied by positive powers of $\vp$. On $U(-v)$ the same
holds for the inverse. Since $J_\pm$ are compact open in their
respective radicals we obtain
\[
 zJ_+z^{-1}\subseteq J_+,\qquad z^{-1}J_-z\subseteq J_- .
\]
The powers of $z$ contract compact subsets of $U(v)$ uniformly,
as do those of $z^{-1}$ on $U(-v)$. Thus $z$ is strongly positive.

On $\Hom_J(\lambda,Y)$ consider
\[
 T_z(f)=e_{J_+}\pi_Y(z)f .
\]
On the full space of linear maps use the action
$j\cdot f=\pi_Y(j)f\lambda(j)^{-1}$. The map $\pi_Y(z)f$
is fixed by $J_M$ by centrality and by $J_-$ since
$z^{-1}J_-z\subseteq J_-$ and $\lambda$ is trivial on $J_-$.
Its $J$-average equals its $J_+$-average. Indeed, since $J_+$
acts transitively on $J/(J_MJ_-)$, we obtain the same invariant
probability measure there from either group. The latter average
is $T_z(f)$ since $\lambda$ is trivial on $J_+$. Thus $T_z(f)$ is
$J$-equivariant.
Under \eqref{jacgoal} the operator is postcomposition with
$\delta_P(z)^{1/2}\pi_{r_PY}(z)$, since $j_P$ removes the average.
This operator is invertible, and the construction is natural in $Y$.

By compact Frobenius reciprocity the functor on the left of
\eqref{jacgoal} is represented by $X=\cI_J^G\lambda$.
By the Yoneda lemma, since the operator is natural and invertible
for every $Y$, we deduce that $T_z$ acts by precomposition with
an automorphism $A_z$ of $X$.
In the model of right $J$-equivariant functions with left
translation, write $i\colon\lambda\to X$ for the identity
coset inclusion. Then $A_z i=e_{J_+}\pi_X(z)i$ is supported
in $JzJ$. For clarity use the Hecke convention
\[
             \Phi_A(g)w=(A\,i(w))(g^{-1}).
\]
The covariance is $\Phi_A(jgk)=\lambda(j)\Phi_A(g)\lambda(k)$.
With $\operatorname{vol}(J)=1$ we realize the endomorphism
algebra by convolution. Indeed, by writing a section as a finite
sum of translates of $i$, we obtain for endomorphisms $A,D$
\[
 \Phi_{AD}(g)=\sum_{b\in G/J}\Phi_A(gb)\Phi_D(b^{-1}).
\]
Conversely such a compactly supported covariant function defines
a $J$-map on $i$ and hence a unique endomorphism by reciprocity.
In particular $\Phi_{A_z}$ is a unit. The inversion in the
definition of $\Phi$ matters for its support. In probability
measure on $J_+$ we obtain
\[
\begin{aligned}
 \Phi_{A_z}(z^{-1})w
   &=\int_{J_+}i(w)(z^{-1}u^{-1}z)\,du\\
   &=[J_+:zJ_+z^{-1}]^{-1}w .
\end{aligned}
\]
Indeed $z^{-1}u^{-1}z$ belongs to $U(v)$ and lies in $J$ exactly
when $u\in zJ_+z^{-1}$. On this set the integrand is $w$ by
triviality of $\lambda$ on $J_+$. From this calculation, covariance
and the support of $A_z i$, we deduce that
$\operatorname{supp}\Phi_{A_z}=Jz^{-1}J$.

Apply the same argument to the opposite parabolic and $z^{-1}$,
which is strongly positive for that parabolic. We obtain a unit
supported on $JzJ$, with value $[J_-:z^{-1}J_-z]^{-1}\id_\lambda$
at $z$. Rescale to obtain value $\id_\lambda$. We do not need
the two units to be inverses. For the convention using
$\lambda^\vee$, the map $\Phi(g)\mapsto{}^t\Phi(g^{-1})$
is an algebra anti-isomorphism by the convolution formula and
unimodularity. Use it on the unit supported on $Jz^{-1}J$ and
normalize at $z$.

To check the precise positive transfer in
\cite[Theorem~7.2(i) and \S8]{BKcover}, let $\phi_z$ be the
Levi function supported on $J_M z J_M$ with value the identity
at $z$. Its positive transfer is nonzero and supported on
$JzJ$. The space of covariant functions supported there has
dimension one. Indeed each such function is determined by its
value at $z$, and this value commutes with the action of $J_M$
since $z\in Z(M)$. By irreducibility of $\lambda_M$ it is
scalar, and we have just constructed a nonzero function.
The same reasoning applies to the dual convention. Thus the
positive transfer of $\phi_z$ is a nonzero multiple of the
unit above and is invertible. This verifies the cover condition
for every $P$ with the same pair.
\end{proof}

\begin{cor}[The block and its generator]\label{progen}
For the pair $(J,\lambda)$ of Theorem~\ref{main}, the compact
induction $X_\spt=\cI_J^G\lambda$ is a compact projective generator
of the Bernstein block $\mathcal R^\spt(G)$. In particular
\[
  \mathcal R^\spt(G)\simeq
         \operatorname{Mod}\!-\!\operatorname{End}_G(X_\spt)
\]
where the right hand side denotes right modules.
\end{cor}
\begin{proof}
By reciprocity, $\Hom_G(X_\spt,-)=\Hom_J(\lambda,-)$ is exact
by compact averaging
and commutes with arbitrary direct sums by finite dimensionality.
The inducing copy generates $X_\spt$. Any nonzero projection
of $X_\spt$ to a different Bernstein block would be finitely generated
and have an irreducible quotient there. That quotient would contain
$\lambda$, contrary to \eqref{detect}. Hence $X_\spt$ is in the
specified block by Bernstein decomposition \cite{BD}.

Every nonzero object in this block contains a nonzero cyclic
submodule. Take a simple quotient of the cyclic submodule. By
the type property and reciprocity we have a nonzero map from
$X_\spt$ to this quotient. By projectivity we can lift it to a
nonzero map into the submodule. Thus the Hom functor detects
nonzero objects. In particular the sum of the images of maps from
$X_\spt$ to any object is that object, by applying exactness to
the quotient by this sum. We have thus proved generation. The
equivalence follows by applying the Hom functor to presentations
by sums of the generator. For the inverse functor we tensor with
$X_\spt$ over the endomorphism algebra of the generator. When
$M$ is proper, we also
have $X_\spt\simeq\cI_K^G\Lambda$ by \eqref{induction} and induction
in stages. Thus the passage to the common cover preserves the generator.
\end{proof}


\begin{thebibliography}{99}
\bibitem{Adl} J. D. Adler,
\emph{Refined anisotropic $K$-types and supercuspidal representations},
\href{https://doi.org/10.2140/pjm.1998.185.1}{Pacific J. Math. 185 (1998), 1--32}.
\bibitem{AD} J. D. Adler and S. DeBacker,
\href{https://websites.umich.edu/~smdbackr/MATH/algebra.pdf}
{\emph{Some applications of Bruhat--Tits theory to harmonic analysis
on the Lie algebra of a reductive $p$-adic group}},
\S2.1.1 and Proposition~2.2.1.
\bibitem{BD} J. Bernstein, written by P. Deligne,
\emph{Le centre de Bernstein}, in \emph{Repr\'esentations des groupes
r\'eductifs sur un corps local}, Travaux en Cours, Hermann, 1984, 1--32.
\bibitem{BZ} I. N. Bernstein and A. V. Zelevinsky,
\emph{Induced representations of reductive $\mathfrak p$-adic groups. I},
\href{https://doi.org/10.24033/asens.1333}{Ann. Sci. \'Ecole Norm. Sup.
(4) 10 (1977), 441--472}.
\bibitem{BT} F. Bruhat and J. Tits, \emph{Groupes r\'eductifs sur un corps local.
I. Donn\'ees radicielles valu\'ees}, Publ. Math. IHES 41 (1972), 5--251.
\bibitem{BK} C. J. Bushnell and P. C. Kutzko,
\emph{The admissible dual of $\GL(N)$ via compact open subgroups},
Annals of Mathematics Studies 129, Princeton University Press, 1993.
\bibitem{BKcover} C. J. Bushnell and P. C. Kutzko,
\emph{Smooth representations of reductive $p$-adic groups:
structure theory via types}, Proc. London Math. Soc. (3) 77
(1998), 582--634.
\bibitem{BKsemi} C. J. Bushnell and P. C. Kutzko,
\emph{Semisimple types in $\GL_n$},
\href{https://doi.org/10.1023/A:1001773929735}{Compos. Math. 119 (1999), 53--97}.
\bibitem{CMO} T. Crisp, E. Meir and U. Onn,
\emph{A variant of Harish-Chandra functors},
\href{https://doi.org/10.1017/S1474748017000305}{J. Inst. Math. Jussieu 18 (2019), 993--1049}.
\bibitem{Dat} J.-F. Dat,
\emph{Finitude pour les repr\'esentations lisses de groupes $p$-adiques},
J. Inst. Math. Jussieu 8 (2009), 261--333.
\bibitem{FM} J. Fintzen, \emph{On the Moy--Prasad filtration},
\href{https://arxiv.org/abs/1511.00726}{arXiv:1511.00726},
\S\S2.2--2.4.
\bibitem{FC} J. Fintzen,
\emph{On the construction of tame supercuspidal representations},
\href{https://doi.org/10.1112/S0010437X21007636}{Compos. Math. 157 (2021), 2733--2746}.
\bibitem{FT} J. Fintzen, \emph{Types for tame $p$-adic groups},
\href{https://doi.org/10.4007/annals.2021.193.1.4}{Ann. of Math. (2) 193 (2021), 303--346}.
\bibitem{FS} J. Fintzen and D. Schwein,
\emph{Construction of tame supercuspidal representations in arbitrary
residue characteristic},
\href{https://arxiv.org/abs/2501.18553}{arXiv:2501.18553}.
\bibitem{HL} R. B. Howlett and G. I. Lehrer,
\emph{On Harish-Chandra induction and restriction for modules of Levi subgroups},
\href{https://doi.org/10.1006/jabr.1994.1104}{J. Algebra 165 (1994), 172--183}.
\bibitem{HM} R. Howe and A. Moy,
\emph{Minimal $K$-types for $\GL_n$ over a $p$-adic field},
\href{https://www.numdam.org/item/AST_1989__171-172__257_0/}{Ast\'erisque 171--172 (1989), 257--273}.
\bibitem{KP} T. Kaletha and G. Prasad, \emph{Bruhat--Tits Theory. A New Approach},
Cambridge University Press, 2023.
\bibitem{Kim} J.-L. Kim,
\emph{Supercuspidal representations: An exhaustion theorem},
\href{https://doi.org/10.1090/S0894-0347-06-00544-3}{J. Amer. Math. Soc. 20 (2007), 273--320}.
\bibitem{KY} J.-L. Kim and J.-K. Yu,
\emph{Construction of tame types}, in \emph{Representation Theory,
Number Theory, and Invariant Theory}, Progress in Mathematics 323,
Birkh\"auser, 2017, \href{https://doi.org/10.1007/978-3-319-59728-7_12}{337--357}.
\bibitem{MS} R. Meyer and M. Solleveld,
\emph{Characters and growth of admissible representations of reductive $p$-adic groups},
\href{https://arxiv.org/abs/0908.1489}{arXiv:0908.1489}.
\bibitem{MiS} M. Miyauchi and S. Stevens,
\emph{Semisimple types for $p$-adic classical groups},
\href{https://doi.org/10.1007/s00208-013-0953-y}{Math. Ann. 358 (2014), 257--288}.
\bibitem{Mor} L. Morris, \emph{Level zero $G$-types},
\href{https://doi.org/10.1023/A:1001019027614}{Compos. Math. 118 (1999), 135--157}.
\bibitem{MP94} A. Moy and G. Prasad, \emph{Unrefined minimal $K$-types for $p$-adic groups},
Invent. Math. 116 (1994), 393--408.
\bibitem{MP} A. Moy and G. Prasad, \emph{Jacquet functors and unrefined minimal $K$-types},
Comment. Math. Helv. 71 (1996), 98--121.
\bibitem{RY} M. Reeder and J.-K. Yu,
\emph{Epipelagic representations and invariant theory},
\href{https://doi.org/10.1090/S0894-0347-2013-00780-8}{J. Amer. Math. Soc. 27 (2014), 437--477}.
\bibitem{Ren} D. Renard, \emph{Repr\'esentations des groupes r\'eductifs
$p$-adiques}, Cours Sp\'ecialis\'es 17, SMF, 2010.
\bibitem{SS} V. S\'echerre and S. Stevens,
\emph{Smooth representations of $\GL_m(D)$ VI. Semisimple types},
\href{https://doi.org/10.1093/imrn/rnr122}{Int. Math. Res. Not. IMRN (2012), no.~13, 2994--3039}.
\bibitem{Ste} S. Stevens, \emph{The supercuspidal representations
of $p$-adic classical groups}, Invent. Math. 172 (2008), 289--352,
\href{https://arxiv.org/abs/math/0607622}{arXiv:math/0607622}.
\bibitem{Vig} M.-F. Vign\'eras,
\href{https://perso.imj-prg.fr/wp-content/uploads/vigneras-pub/sheaves.pdf}
{\emph{Cohomology of sheaves on the building and $R$-representations}},
\S1.
\bibitem{Yu} J.-K. Yu, \emph{Construction of tame supercuspidal representations},
J. Amer. Math. Soc. 14 (2001), 579--622.
\end{thebibliography}
\end{document}